\documentclass[11pt,reqno]{amsart}
\usepackage{amsmath,amssymb,latexsym,esint,cite,mathrsfs, mathtools}
\usepackage{verbatim}
\usepackage[nointegrals]{wasysym}
\usepackage[left=2cm,right=2cm,top=2.5cm,bottom=2.5cm]{geometry}
\usepackage{tikz,enumitem,graphicx, subfig, microtype, color}
\usepackage{epic,eepic}

\usepackage[colorlinks=true,urlcolor=blue, citecolor=red,linkcolor=blue,
linktocpage,pdfpagelabels, bookmarksnumbered,bookmarksopen]{hyperref}
\usepackage[hyperpageref]{backref}
\usepackage[english]{babel}
\usepackage{appendix}

\usepackage{pgfplots}
\usepackage{pgfplotstable}
\pgfplotsset{compat=1.15}

\newcommand{\ind}{\mathbf 1}

\newtheorem{thm}{Theorem}[section]
\newtheorem{lemma}[thm]{Lemma}
\newtheorem{cor}[thm]{Corollary}
\newtheorem{Prop}[thm]{Proposition}

\newcommand{\R}{\mathbb{R}}

\theoremstyle{remark}

\theoremstyle{definition}

\numberwithin{equation}{section}

\DeclareMathOperator{\spn}{span}

\allowdisplaybreaks[1]
\begin{document}

\title[Non-degeneracy for the critical Hartree type Lane--Emden system]{Non-degeneracy for the critical Hartree type\\ Lane--Emden system}

\author[Q. Lu]{Qikai Lu}
\address{\noindent Qikai Lu  
	\newline School of Mathematical Sciences, Zhejiang Normal University,
	\newline Jinhua 321004, Zhejiang, People's Republic of China.}
\email{luqikai@zjnu.edu.cn}

\author[M. Yang]{Minbo Yang}
\address{\noindent Minbo Yang  
	\newline School of Mathematical Sciences, Zhejiang Normal University,
	\newline Jinhua 321004, Zhejiang, People's Republic of China.}
\email{mbyang@zjnu.edu.cn}


\begin{abstract}
 We prove the non-degeneracy for the critical Hartree type Lane--Emden system
 \begin{equation*}
  \begin{cases}
   \displaystyle -\Delta U=
   \left(\int_{\R^N}\frac{V(y)^p}{|x-y|^{N-\alpha}}\,dy\right)V^{p-1}
   &\text{in }\R^N,\\[7pt]
   \displaystyle -\Delta V=
   \left(\int_{\R^N}\frac{U(y)^q}{|x-y|^{N-\beta}}\,dy\right)U^{q-1}
   &\text{in }\R^N,\\[5pt]
   U,V\geq0 &\text{in }\R^N,
  \end{cases}
 \end{equation*}
 where $N\geq3$, $0<\alpha,\beta<N$ and~$p,q>1$ such that~$\frac{N+\alpha}{p}+\frac{N+\beta}{q}=2(N-2)$. At any nontrivial nonnegative distributional solution with at least one finite interaction integral, the kernel of the linearized system in the natural homogeneous Sobolev spaces is spanned by the derivatives with respect to translation and dilation. For positive classical solutions both integrals are finite. Our result is the nonlocal counterpart of Frank, Kim and Pistoia~\cite{FKP} for ground states of the critical Lane--Emden system.
\end{abstract}
\maketitle

\section{Introduction and main result}\label{intro}

We consider the critical Hartree type Lane--Emden system
\begin{equation}\label{sys}
 \begin{cases}
 \displaystyle -\Delta U=
 \left(\int_{\R^N}\frac{V(y)^p}{|x-y|^{N-\alpha}}\,dy\right)V^{p-1}
 &\text{in }\R^N,\\[7pt]
 \displaystyle -\Delta V=
 \left(\int_{\R^N}\frac{U(y)^q}{|x-y|^{N-\beta}}\,dy\right)U^{q-1}
 &\text{in }\R^N,\\[5pt]
 U,V\geq0 &\text{in }\R^N,
 \end{cases}
\end{equation}
where~$N\geq3$, $0<\alpha,\beta<N$, $p,q>1$ and $(p,q)$ belongs to the \textit{critical hyperbola}
\begin{equation}\label{crit}
 \frac{N+\alpha}{p}+\frac{N+\beta}{q}=2(N-2)\,.
\end{equation}
For every~$(p,q)$ on~\eqref{crit}, Le and Yang~\cite[Theorem~1.1]{LeYang} constructed a positive classical solution of~\eqref{sys} with finite energy. Both components are bounded, radial and strictly decreasing in~$|x|$.

Translations and dilations of a smooth positive solution of~\eqref{sys} with finite energy give rise to~$N+1$ solutions of the linearized system. Do these exhaust the kernel for every pair~$(p,q)$ on~\eqref{crit}? For~$\alpha=\beta$, Ye and Yang~\cite[Remark~1.7]{YY} raised this question for unequal powers.

When~$\alpha\ne\beta$ and~$p=q$, the two components have different scaling exponents. In fact, by~\eqref{scale}, these exponents coincide on~\eqref{crit} precisely at the conformal point
\begin{equation*}
 (p_0,q_0)=\left(\frac{N+\alpha}{N-2},\frac{N+\beta}{N-2}\right).
\end{equation*}
Since~\eqref{crit} reads~$p_0/p+q_0/q=2$, we have
\begin{equation*}
 (p,q)\ne(p_0,q_0)\quad\Longrightarrow\quad
 (p-p_0)(q-q_0)<0\,.
\end{equation*}
Thus away from the conformal point one power exceeds its conformal exponent and the other lies below it. The equations for the sum and difference of the perturbations remain coupled.

We prove that the translations and the common dilation span the kernel at every nontrivial nonnegative distributional solution with at least one finite interaction integral. For positive classical solutions this finiteness follows from the pointwise finiteness of the potentials. The kernel is unchanged if the perturbations are only required to decay in absolute mean over expanding balls.

For the critical Lane--Emden system
\begin{equation*}
 \begin{cases}
  \displaystyle -\Delta U=V^{p}
  &\text{in }\R^N,\\[7pt]
  \displaystyle -\Delta V=U^{q}
  &\text{in }\R^N,\\[5pt]
  U,V>0 &\text{in }\R^N,
 \end{cases}
\end{equation*}
where~$N\geq3$ and~$p,q>0$ satisfy~$\frac{1}{p+1}+\frac{1}{q+1}=\frac{N-2}{N}$, the two components of a ground state can have different rates of decay~\cite[Theorem~2]{HV}. Kim and Pistoia~\cite[Theorem~1.1]{KP} proved non-degeneracy near the diagonal and, for~$N\ge5$, near the point where one power equals one. Frank, Kim and Pistoia~\cite[Theorem~1 and Corollary~3]{FKP} proved non-degeneracy on the entire critical hyperbola in the natural homogeneous Sobolev spaces and for weak solutions of the linearized system vanishing at infinity. In~\eqref{sys}, a perturbation supported outside a ball can change the potential at every point inside the ball. This is the main difficulty in the comparison of radial solutions of the linearized system.

For~$\alpha=\beta$ and~$p=q$, setting~$U=V$ in~\eqref{sys} gives
\begin{equation*}
 -\Delta U=\left(\int_{\R^N}\frac{U(y)^p}{|x-y|^{N-\alpha}}\,dy\right)U^{p-1},
 \qquad p=\frac{N+\alpha}{N-2}.
\end{equation*}
For every~$0<\alpha<N$, Le~\cite[Theorem~2 and p.~9]{LeScalar} classified the positive classical solutions without assuming finite energy. Up to translation, they are of the form~$U(x)=C\bigl(\rho/(1+\rho^2|x|^2)\bigr)^{(N-2)/2}$, $\rho>0$. This also follows from~\cite[Theorem~1.2]{Le} by taking equal orders and~$U=V$. The function~$U^p$ is an optimizer of the sharp diagonal Hardy--Littlewood--Sobolev inequality~\cite[Theorem~3.1]{Lieb}.

Du and Yang~\cite{DY} proved non-degeneracy of the scalar bubble in~$\dot H^1(\R^N)$ for~$N=3,4$ and~$\alpha$ close to zero. Giacomoni, Wei and Yang~\cite{GWY} considered the limit~$\alpha\uparrow N$. In dimension six with~$\alpha=2$, the Newton potential satisfies a second local equation. Gao, Moroz, Yang and Zhao~\cite[Lemma~2.6]{GMYZ} attribute the characterization of the~$\dot H^1$ kernel to Yang and Zhao~\cite{YZ} and outline a proof using this reduction. Li, Tang and Xu~\cite{LTX} determined the kernel in~$L^2(\R^6)$ by spherical harmonic decomposition and a Perron--Frobenius argument for the modes of positive degree.

For all~$0<\alpha<N$, Li, Liu, Tang and Xu~\cite[Definition~1.3 and Theorem~1.4]{LLTX} characterized the kernel among bounded perturbations vanishing at infinity by stereographic projection and the Funk--Hecke formula. When~$N-\alpha\le4$, or equivalently~$p\ge2$, they obtained the corresponding result in~$\dot H^1(\R^N)$ by Moser iteration~\cite{LLTXd}. For~$(-\Delta)^\sigma$ in place of~$-\Delta$, Deng, Luo, Yang and Zhang~\cite{DLYZ} treated~$0<\sigma<1$ and Yang, Ye and Zhang~\cite{YYZ} treated~$\sigma=2$, in both cases with~$N>2\sigma$ and~$(N+\alpha)/(N-2\sigma)\ge2$.

Non-degeneracy also enters quantitative stability estimates. For~$N-\alpha\le4$, Deng, Tian, Yang and Zhao~\cite{DTYZ} controlled the squared~$\dot H^1$ distance to the optimizers by the deficit in the nonlocal Sobolev inequality. In a restricted range of dimensions and exponents, Piccione, Yang and Zhao~\cite{PYZ} estimated the distance to a family of sums of weakly interacting bubbles in terms of the residual in the Euler--Lagrange equation for functions close to that family.

\subsection*{Symmetries and powers below two}

For the Choquard equation
\begin{equation*}
 -\Delta u+u=(I_\alpha*u^p)u^{p-1}\qquad\text{in }\R^N,\qquad I_\alpha(x)=|x|^{\alpha-N},
\end{equation*}
the mass term fixes the scale. Non-degeneracy means that the translation derivatives span the kernel of the real linearized equation.

For~$p=\alpha=2$, Lenzmann~\cite[Theorem~4]{Lenzmann} and Wei and Winter~\cite{WW} proved ground state non-degeneracy for~$N=3$. Krieger, Lenzmann and Rapha\"el~\cite{KLR} proved radial non-degeneracy for~$N=4$, and Chen~\cite{Chen} determined the full kernel for~$3\le N\le5$. For the logarithmic interaction in dimension two, see~\cite{BCVS}. Xiang~\cite{Xiang} treated~$N=3$, $\alpha=2$ and~$p$ slightly above two. Seok~\cite[Theorem~1.5 and Remark~1.6]{Seok} proved ground state non-degeneracy for~$\alpha$ near zero when~$N=3$ and~$2\le p<3$, and near~$N$ when~$N\ge3$ and~$2<p<2N/(N-2)$.

When~$p<2$, the factor~$u^{p-2}$ grows as~$u\to0$. If also~$(N+\alpha)/N<p<(N+\alpha)/(N-2)$, Moroz and Van Schaftingen~\cite[Theorem~4]{MVS} showed that a positive ground state satisfies
\begin{equation*}
 0<\lim_{|x|\to\infty}|x|^{N-\alpha}u(x)^{2-p}<\infty .
\end{equation*}
For the fractional Laplacian and small Riesz orders, the non-degeneracy result of Deng, Peng and Yang~\cite[Theorem~1.1 and Remark~1.2]{DPY} includes powers below two. For~$-\Delta$ and~$\alpha=2$, Xia, Zhang and Zhang~\cite{XZZ} treated the full admissible range.

In~\eqref{sys} both powers can be below two. Indeed, the point~$p=q=\frac{2N+\alpha+\beta}{2(N-2)}$ on~\eqref{crit} has this property whenever~$\alpha+\beta<2(N-4)$. We estimate the two linearized sources by testing them against the profiles themselves.

\subsection*{Coupling and the critical hyperbola}

The position of the second component in the nonlinearity affects the linearization. For example, the cross term in the first equation of Gao, Liu, Moroz and Yang~\cite{GLMY} is~$(|\cdot|^{-4}*V^2)U$. In dimensions~$N\ge5$ they classified positive classical solutions of finite Dirichlet energy in the absence of external potentials when the cross-interaction coefficient exceeds both positive self-interaction coefficients. In dimension six, Ye, Gao, R\u{a}dulescu and Yang~\cite[Lemma~2.1]{YGRY} proved non-degeneracy of the limiting bubble for this coupling. For a system with a local power in one equation and a Hartree term in the other, Lu and Yang~\cite{LY} established the existence of positive ground states on the corresponding critical hyperbola.

In~\eqref{sys} the right-hand side of the first equation depends only on~$V$ and that of the second only on~$U$. For~$\alpha=\beta$ and~$p=q$, Wang and Yang~\cite{WY} proved radial symmetry for positive solutions in~$L^{2N/(N-2)}\times L^{2N/(N-2)}$ when~$N-\alpha\le4$. Le~\cite[Theorem~1.2]{Le} classified positive classical solutions at~$(p_0,q_0)$ for arbitrary Riesz orders. For equal orders the two components are identical bubbles. At this synchronized bubble, Ye and Yang~\cite[Theorem~1.3]{YY} showed by stereographic projection that each component of a kernel element lies in the span of the translation and dilation derivatives when~$N\ge5$ and~$\alpha<N-5+6/(N-2)$. Le and Yang~\cite[Theorem~1.4]{LeYang} proved that the common translations and dilation span the kernel in~$\dot H^1(\R^N)\times\dot H^1(\R^N)$ at~$(p_0,q_0)$ for all~$0<\alpha,\beta<N$.

For a common Riesz order~$\alpha$ and~$(-\Delta)^m$ with~$N>2m$, Zhang and Zhang~\cite[Theorems~1.1 and~1.3]{ZZHartree} obtained an integral formulation and classified positive solutions at the conformal powers. For~$m=1$, their bounds~$p,q\le(N+\alpha)/(N-2)$ meet~\eqref{crit} with~$\alpha=\beta$ only at~$p=q$. Zhang~\cite[Theorem~1.1]{ZhangH} derived an integral formulation for a weighted system with two Riesz orders on the punctured space.

In the local Lane--Emden system one can recover~$V$ pointwise from~$-\Delta U$. The convolution in~\eqref{sys} precludes this reduction. Le and Yang~\cite[Section~3]{LeYang} maximized the Newton interaction of two nonnegative radial sources under constraints dual to the two Hartree energies. Optimizing over each source in turn gives a radially nonincreasing maximizing sequence. A dilation prevents vanishing, and a superadditivity estimate rules out splitting. The Newton potentials of a maximizing pair solve~\eqref{sys} up to constant factors.

For~$p,q\ge2$, Le and Yang~\cite[Theorem~1.2]{LeYang} also proved radial symmetry up to translation for every positive classical solution of finite energy. In the discussion following Conjecture~1.5 in~\cite{LeYang}, they asked about symmetry when one power is below two, non-degeneracy away from~$(p_0,q_0)$ and the removal of the finite-energy assumption. We address these questions here. Global uniqueness up to translation and dilation is a separate question.

For a common order~$\alpha=\beta$, nonexistence has been studied in the subcritical region
\begin{equation*}
 \frac1p+\frac1q>\frac{2(N-2)}{N+\alpha}\,.
\end{equation*}
Li and Lei~\cite[Theorems~1.2 and~1.3]{LiLei} treated the Newton case~$\alpha=2$. Under their weighted integrability condition~(1.13), they excluded radial positive classical solutions and positive classical solutions satisfying their condition~(1.14). For~$0<\alpha<N$, Du, Li and Yang~\cite[Corollary~1.8]{DLY} proved radial nonexistence when~$(p-1)(q-1)\ge1$. In parts of this region they also removed the symmetry assumption~\cite[Theorems~1.3 and~1.5]{DLY}. Guo, Niu, Tang and Wang~\cite[Theorem~1.1]{GNTW} proved nonexistence throughout the subcritical region for a common order. Their Remark~1.2 announces a classification on the corresponding critical hyperbola.

\subsection*{The radial obstruction}

The main difficulty on~\eqref{crit} is to rule out a second radial solution of the linearized system. The two components of the dilation change sign. Following the idea of integrating radial variations in the scalar problem~\cite[Section~3]{GTV}, we consider weighted integrals of the two linearized sources over balls. For the dilation these integrals are strictly positive. To compare them with the integrals for an arbitrary radial solution, we must show that the equations for the integrated sources preserve positivity.

For Riesz orders in~$[2,N)$, Xia, Zhang and Zhang~\cite[Lemma~5.3]{XZZ} used a determinant inequality for the radial Riesz kernel in the scalar problem. For~$0<\beta<2$, some minors of order two of the radial kernel of~$I_\beta$ are negative. If~$\beta\le1$, its angular integral diverges on the diagonal. The same assertions hold for~$I_\alpha$ with~$\alpha$ in place of~$\beta$.

In each equation of~\eqref{sys} the Riesz potential is followed by a Newton potential. Newton's formula introduces a weighted average of a truncated Riesz quotient over balls. We show that the quotient on the boundary of each ball is bounded above by this average. The comparison applies separately to~$I_\alpha$ and~$I_\beta$, even when both orders are below two. To obtain compactness it suffices that one Newton source be integrable. The choice of this source depends on the relative sizes of~$(N+\alpha)/p$ and~$(N+\beta)/q$.

A further difficulty arises in passing to positive classical solutions without a finite-energy assumption. Guo, Hu, Peng and Yuan~\cite[Theorems~1.1 and~2.5]{GHPY} used non-degeneracy to obtain local isolation in the classification of solutions of the local system. For~\eqref{sys}, the limit of normalized differences is initially known to decay only in absolute mean. We therefore characterize the linearized kernel under this decay assumption before proving finiteness of the interaction integrals.

\subsection{The linearized problem}

We normalize the Riesz kernels and the fundamental solution of~$-\Delta$ by
\begin{equation*}
 I_\gamma(x)=\frac1{|x|^{N-\gamma}}\quad(0<\gamma<N),\qquad
 \Gamma(x)=\frac1{(N-2)|\mathbb S^{N-1}|\,|x|^{N-2}}\,.
\end{equation*}
Thus~$I_2=(N-2)|\mathbb S^{N-1}|\Gamma$. We write the potentials and the two sources as
\begin{equation*}
 W=I_\alpha*V^p,\quad Z=I_\beta*U^q,\qquad
 f_U=WV^{p-1},\quad f_V=ZU^{q-1}.
\end{equation*}
A nonnegative distributional solution of~\eqref{sys} is a pair~$U,V\in L^1_{\rm loc}(\R^N)$ with~$U,V\ge0$ such that~$W,Z$ are finite almost everywhere, $f_U,f_V\in L^1_{\rm loc}(\R^N)$ and both equations hold in~$\mathcal D'(\R^N)$.

For~$\rho>0$, $m>1$ and~$k\in\R$, a change of variables gives
\begin{equation}\label{interaction}
 \iint_{\R^N\times\R^N}\frac{|\rho^k w(\rho x)|^m|\rho^k w(\rho y)|^m}{|x-y|^{N-\alpha}}\,dx\,dy
 =\rho^{2mk-N-\alpha}
 \iint_{\R^N\times\R^N}\frac{|w(x)|^m |w(y)|^m}{|x-y|^{N-\alpha}}\,dx\,dy .
\end{equation}
The same identity holds with~$\beta$ in place of~$\alpha$. Taking~$(w,m,k)=(V,p,b)$ for~$I_\alpha$ and~$(w,m,k)=(U,q,a)$ for~$I_\beta$ gives the factors~$\rho^{2pb-N-\alpha}$ and~$\rho^{2qa-N-\beta}$, respectively. Under~$(U,V)\mapsto(\rho^a U(\rho\,\cdot),\rho^b V(\rho\,\cdot))$, the integral~$\int\nabla U\cdot\nabla V$ scales by~$\rho^{a+b+2-N}$. Invariance of the three integrals determines~$a,b$. With~$c_\alpha,c_\beta$ denoting the scaling exponents of~$W,Z$, respectively, we have
\begin{equation}\label{scale}
 a=\frac{N+\beta}{2q},\quad b=\frac{N+\alpha}{2p},\quad a+b=N-2,\qquad
 c_\alpha=\frac{N-\alpha}{2},\quad c_\beta=\frac{N-\beta}{2}\,.
\end{equation}
The relation~$a+b=N-2$ is equivalent to~\eqref{crit}. Since~$pb=N-c_\alpha$ and~$qa=N-c_\beta$, we also have
\begin{equation*}
 c_\alpha+(p-1)b=a+2,\qquad c_\beta+(q-1)a=b+2\,.
\end{equation*}
Indeed, the two potentials transform according to
\begin{equation*}
 \begin{aligned}
 [I_\alpha*(\rho^b V(\rho\,\cdot))^p](x)
 &=\rho^{pb-\alpha}W(\rho x)=\rho^{c_\alpha}W(\rho x),\\
 [I_\beta*(\rho^a U(\rho\,\cdot))^q](x)
 &=\rho^{qa-\beta}Z(\rho x)=\rho^{c_\beta}Z(\rho x)\,.
 \end{aligned}
\end{equation*}
Thus, for $\rho>0$ and $\xi\in\R^N$, the pair
\begin{equation*}
 \big(\rho^a U(\rho(x-\xi)),\ \rho^b V(\rho(x-\xi))\big)
\end{equation*}
solves~\eqref{sys} whenever~$(U,V)$ does. The dilation preserves the norm in~$L^t\times L^s$, where
\begin{equation}\label{ts}
 t=\frac Na=\frac{2Nq}{N+\beta},\qquad s=\frac Nb=\frac{2Np}{N+\alpha}\,.
\end{equation}

Unless otherwise indicated, all function spaces are over~$\R^N$. Primes on exponents denote H\"older conjugates.

At a positive solution~$(U,V)$, write~$\eta,\zeta$ for the variations of~$W,Z$ induced by~$(\phi,\psi)$. The linearized equations are
\begin{equation}\label{lin}
\begin{aligned}
 -\Delta\phi&=(p-1)WV^{p-2}\psi+V^{p-1}\eta=:P\psi,
 &\quad \eta&=pI_\alpha*(V^{p-1}\psi),\\
 -\Delta\psi&=(q-1)ZU^{q-2}\phi+U^{q-1}\zeta=:Q\phi,
 & \zeta&=qI_\beta*(U^{q-1}\phi).
\end{aligned}
\end{equation}
At a synchronized bubble with~$\alpha=\beta$ and~$p=q$ we have~$P=Q$, and hence
\begin{equation*}
 -\Delta(\phi+\psi)=P(\phi+\psi),\qquad
 -\Delta(\phi-\psi)=-P(\phi-\psi).
\end{equation*}
The first equation is the scalar linearized equation. For two distinct orders, even at~$(p_0,q_0)$, the terms in~$\eta$ and~$\zeta$ involve different Riesz kernels and this reduction is no longer available.

For a nontrivial solution of finite interaction energy, Lemma~\ref{reg} provides smooth, strictly positive representatives. Hence~$V^{p-2}$ and~$U^{q-2}$ are bounded on compact sets even if one or both powers are below two. Lemma~\ref{signed} identifies the sources in~\eqref{lin} as directional derivatives in~$L^1_{\rm loc}$, without any assumption of twice Fr\'echet differentiability of the energy.

\subsection{Non-degeneracy}

\begin{thm}\label{main}
Let~$N\ge3$, $0<\alpha,\beta<N$ and let~$p,q>1$ satisfy~\eqref{crit}. Suppose that~$(U,V)\not\equiv(0,0)$ is a nonnegative distributional solution of~\eqref{sys} and that
\begin{equation}\label{one}
 \iint_{\R^N\times\R^N}\frac{V(x)^p V(y)^p}{|x-y|^{N-\alpha}}\,dx\,dy<\infty
 \quad\text{or}\quad
 \iint_{\R^N\times\R^N}\frac{U(x)^q U(y)^q}{|x-y|^{N-\beta}}\,dx\,dy<\infty .
\end{equation}
Then~$U$ and~$V$ have smooth representatives that are radial about a common center. With this center as the origin, the space of real distributional solutions~$(\phi,\psi)\in L^t\times L^s$ of~\eqref{lin} is
\begin{equation}\label{modes}
 \spn\big\{(aU+x\cdot\nabla U,\,bV+x\cdot\nabla V)\big\}
 \oplus\spn\big\{(\partial_j U,\partial_j V):1\le j\le N\big\}.
\end{equation}
The same kernel is obtained in
\begin{equation}\label{space}
 \dot W^{2,s'}(\R^N)\times\dot W^{2,t'}(\R^N)
 =
 \dot W^{2,\frac{2Np}{2Np-N-\alpha}}(\R^N)
 \times\dot W^{2,\frac{2Nq}{2Nq-N-\beta}}(\R^N).
\end{equation}
In either space the kernel has dimension~$N+1$.
\end{thm}

We impose no symmetry on~$(\phi,\psi)$. The dilation spans the radial kernel, the translations span the kernel in degree one, and all higher modes vanish. By Proposition~\ref{energy}, either~$U\in L^t$ or~$V\in L^s$ suffices for~\eqref{one}. The solution constructed by Le and Yang~\cite[Theorem~1.1]{LeYang} belongs to~$L^t\times L^s$ and is therefore non-degenerate. The same conclusion holds for every positive ground state.

For positive classical solutions, both interaction integrals are automatically finite.

\begin{cor}\label{ae-classical}
Let~$N\ge3$, $0<\alpha,\beta<N$ and~$p,q>1$ satisfy~\eqref{crit}. Let~$(U,V)$ be a positive~$C^2$ solution of~\eqref{sys} in~$\R^N$ with~$W(x),Z(x)<\infty$ for every~$x\in\R^N$. Then
\begin{equation*}
 \int_{\R^N} WV^p\,dx=\int_{\R^N} ZU^q\,dx<\infty,
 \qquad (U,V)\in L^t\times L^s\,.
\end{equation*}
The two components are radial about a common center. With this center as the origin, the kernel of~\eqref{lin} in both~$L^t\times L^s$ and~\eqref{space} is the~$(N+1)$-dimensional space~\eqref{modes}.
\end{cor}

We first prove Theorem~\ref{main} under~\eqref{one}. In Appendix~\ref{autoenergy} we derive~\eqref{one} for classical solutions with a radial component. Appendix~\ref{ae-all} removes the symmetry assumption. The proof of the following linear result uses only the finite-energy theorem and precedes both appendices.

We next consider the analogue of~\cite[Corollary~3]{FKP}. To avoid any a priori integrability assumption at infinity on the sources of~$\eta$ and~$\zeta$, we first truncate them. We say that a real pair~$\phi,\psi\in L^1_{\rm loc}(\R^N)$ solves~\eqref{lin} weakly if
\begin{equation*}
 -\Delta\phi=\lim_{R\to\infty}P(\ind_{B_R}\psi),\qquad
 -\Delta\psi=\lim_{R\to\infty}Q(\ind_{B_R}\phi)
 \quad\text{in }\mathcal D'(\R^N).
\end{equation*}
Here~$B_R$ is the ball of radius~$R$ centered at the origin. Each truncated source is locally integrable, since the profiles are positive and smooth and~$I_\alpha,I_\beta\in L^1_{\rm loc}$. This formulation includes the usual weak solutions for which the integrals defining~$\eta,\zeta$ converge absolutely almost everywhere. Indeed, absolute convergence at a single point controls the tails uniformly on compact sets by comparison of the kernels. Under the decay assumption below we recover absolute convergence almost everywhere and convergence of both truncated sources in~$L^1_{\rm loc}$.

\begin{cor}\label{vanish}
Let~$(U,V)$ be as in Theorem~\ref{main}. The space of weak solutions of~\eqref{lin} satisfying
\begin{equation*}
 \lim_{R\to\infty}\big(\|\phi\|_{L^\infty(B_R^c)}
                  +\|\psi\|_{L^\infty(B_R^c)}\big)=0
\end{equation*}
is precisely the~$(N+1)$-dimensional space~\eqref{modes}. The same conclusion holds under the weaker assumption
\begin{equation}\label{absmean}
 \lim_{R\to\infty}\frac1{|B_R|}\int_{B_R}(|\phi|+|\psi|)\,dx=0.
\end{equation}
In either case~$(\phi,\psi)$ belongs to~$L^t\times L^s$ and to~\eqref{space}.
\end{cor}

Splitting the integral at a fixed large radius shows that uniform decay implies~\eqref{absmean}. In Appendix~\ref{ae-all} we apply Corollary~\ref{vanish}, proved in Section~\ref{weaksec}, at a limit already known to satisfy~\eqref{one}. No uniform energy bound on the approximating solutions is needed.

\subsection{Outline of the proofs}

\noindent\emph{Powers below two.}
If~$p<2$, then~$V^{p-2}$ grows at infinity. The same difficulty arises for~$U^{q-2}$ when~$q<2$. In the moving plane argument we estimate reflected differences relative to the positive profiles. For the linearized equations the corresponding device is to test each source against the opposite profile. Symmetry of the Riesz kernel gives
\begin{equation*}
 \int V P(|\psi|)=(2p-1)\int f_U|\psi|,\qquad
 \int U Q(|\phi|)=(2q-1)\int f_V|\phi|.
\end{equation*}
Both right-hand sides are finite when~$(\phi,\psi)\in L^t\times L^s$. The weights on the left control the tails of the Newton integrals, giving the representations in Lemma~\ref{signed}. In particular, we never need a global bound on either coefficient~$WV^{p-2}$ or~$ZU^{q-2}$.

The order of the two equations is important for decay. Interchanging~$(U,q,\beta,Z,a,t)$ and~$(V,p,\alpha,W,b,s)$ if necessary, we may assume that
\begin{equation*}
 a\le b\qquad\text{or, equivalently,}\qquad
 \frac{N+\beta}{q}\le\frac{N+\alpha}{p}\,.
\end{equation*}
For equal orders this amounts to~$q\ge p$. Starting from~$V(x)=O(|x|^{-b-v})$ for some small~$v>0$, we first improve the decay of~$U$ and then that of~$f_V$. Lemma~\ref{dual-gain} gives a fixed factor greater than one by which we can increase~$v$ as long as the improved exponent for~$V$ stays below~$N-2$. After finitely many steps the decay exponent for~$f_V$ exceeds~$N$ (Lemma~\ref{mass}). This estimate allows us to start moving planes and later gives compactness in the radial problem.

\smallskip
\noindent\emph{The radial kernel.}
The positive functions~$r^a U(r)$ and~$r^b V(r)$ tend to zero at both ends of~$(0,\infty)$ by regularity, radial monotonicity and critical integrability. Their derivatives therefore change sign, as do the components of the dilation. We replace the perturbations by the integrals of~$V P\psi$ and~$U Q\phi$ over concentric balls. In the second integral, transposing first the Riesz kernel and then the Newton kernel leads to the quotient
\begin{equation*}
 \frac{\Gamma*(f_V A_R)}{V},
 \qquad
 A_R=\frac{I_\beta*(U^q\ind_{B_R})}{I_\beta*U^q}.
\end{equation*}
To obtain a positive operator on the integrated sources, it suffices to show that the first quotient is nonincreasing in the radial variable. For~$\beta\ge2$, the determinant inequality of~\cite[Lemma~5.3]{XZZ} gives monotonicity of~$A_R$ itself.

For every~$0<\beta<N$, Newton's formula reduces the problem to the weaker inequality
\begin{equation*}
 A_R(r)\le
 \frac{\displaystyle\int_{B_r} f_V A_R\,dx}
      {\displaystyle\int_{B_r} f_V\,dx}
 \qquad(r,R>0).
\end{equation*}
For~$0<\beta<2$ and fixed~$r$, we write the difference between the right- and left-hand sides as the integral over~$(0,R)$ of a signed density on~$(0,\infty)$. Its total mass is zero and it changes sign once, from positive to negative. Every such initial integral is nonnegative. This proves the comparison without differentiating across the singularity of the angular kernel. Consequently the ball average is nonincreasing in~$r$. By Newton's formula, $[\Gamma*(f_V A_R)]/V$ is a weighted average of these ball averages over larger radii and is also nonincreasing (Lemma~\ref{leftaverage} and~\eqref{B}). We argue similarly for the order~$\alpha$.

Each integrated source is now the image of the other under a positive integral operator. Since~$a\le b$, we have~$f_V\in L^1$. For the factor associated with~$f_V$, this implies continuity of the total mass of the kernel as the radius varies in~$[0,\infty]$. For nonnegative densities, pointwise convergence together with convergence of their masses gives convergence in~$L^1$. The Arzel\`a--Ascoli theorem yields compactness of this factor. Boundedness of the second factor suffices for compactness of the product.

For the dilation, symmetrization and Fatou's lemma give a strictly positive lower bound for the Riesz contribution in terms of an integral over pairs of points separated by a sphere. A Wronskian identity gives strict positivity of both integrated sources. Compactness reduces the comparison of fixed points to a closed interval in~$(0,\infty)$ on which the positive fixed point is bounded away from zero. This proves simplicity of the radial mode.

\smallskip
\noindent\emph{The nonradial modes.}
As in~\cite[Section~2.3]{FKP}, we compare the modes of positive degree with translations. Both the Newton and the Riesz kernels have strictly ordered spherical harmonic coefficients off the diagonal. Testing against the positive sources associated with translations rules out every degree~$\ell\ge2$. For~$\ell=1$, equality forces the two radial coefficients of any nonzero projection onto a fixed first harmonic to have the same strict sign almost everywhere. This gives simplicity in each such sector (Proposition~\ref{angular}).

\smallskip
\noindent\emph{Decay and finite energy.}
For Corollary~\ref{vanish}, assume~$a\le b$. By Lemma~\ref{mass}, $f_V(x)\le C(1+|x|)^{-N-\sigma}$ for some~$\sigma>0$. Summing over dyadic annuli and using~\eqref{absmean} gives~$\int f_V|\phi|<\infty$. Decay in absolute mean also eliminates the harmonic part of~$\psi$, so that~$\psi=\Gamma*(Q\phi)$. We transfer the estimate to the other component by~$\int f_U|\psi|\le(2q-1)\int f_V|\phi|$ and recover the first Newton representation without assuming~$f_U\in L^1$. An exterior comparison then gives~$|\phi|\le CU$ and~$|\psi|\le CV$.

Corollary~\ref{vanish} enters the proof of Corollary~\ref{ae-classical} through local isolation. When normalized differences converge locally, mass escaping to infinity may leave an additive constant in each of the four potential representations. Testing against the dilation at the finite-energy limit eliminates these constants. The remaining perturbation satisfies~\eqref{absmean}, and the normalization excludes all~$N+1$ symmetry modes. This proves Proposition~\ref{ae-iso} without an energy bound on the approximating solutions.

For a radial solution of infinite energy, the energy of concentric balls would be an unbounded coordinate preserved by the normalized radial operator. In Appendix~\ref{autoenergy} we bound the second moment of its increments and obtain a lower bound for the transition probabilities on suitable intervals. Together these estimates give a compactly supported function whose image under the unnormalized operator strictly exceeds it on its positive set. Comparison with the dilation then gives a contradiction.

For general solutions, the localized Pohozaev argument of~\cite[Proposition~2.2]{GNTW} uses strict subcriticality. On~\eqref{crit} we retain a nonnegative remainder in the two-point estimate for the Gaussian extension of~\cite{GNTW}. The two Riesz kernels have different frequency measures when~$\alpha\ne\beta$. The coefficients of the localized interaction integrals in Lemma~\ref{ae-quant} satisfy
\begin{equation*}
 N-2-\frac{N-c_\beta}{q}=b,\qquad
 -\frac{N-c_\alpha}{p}=-b\,.
\end{equation*}
This leaves a difference of the two localized integrals, which we estimate using the Newton representations. In particular, we need no equality of the total interaction integrals at this stage.

Combining the remainder estimate with local isolation and a covering argument as in~\cite[Section~5]{GHPY}, we bound the energy on~$B_R$ by a power of~$\log(2+R)$ for normalized solutions. This growth bound forces equality in Jensen's inequality for the extended profiles and hence radial symmetry. Appendix~\ref{autoenergy} gives finite energy for the limit, and local isolation transfers it to the original solution.

\subsection{Variational setting}
For~$1<r<N/2$ we take~$\dot W^{2,r}$ to be the completion of~$C_c^\infty$ in the norm~$\|\Delta\cdot\|_r$. By~\eqref{scale} and~\eqref{ts},
\begin{equation*}
 \frac1{s'}=\frac1t+\frac2N,\quad
 \frac1{t'}=\frac1s+\frac2N,\quad
 1<s',t'<N/2,\qquad
 \dot W^{2,s'}\hookrightarrow L^t,\quad
 \dot W^{2,t'}\hookrightarrow L^s\,.
\end{equation*}
We call a nonzero critical point of least energy among all nonzero critical points a ground state. The functional on~\eqref{space} is
\begin{equation*}
 \int\nabla u\cdot\nabla v
 -\frac1{2p}\int(I_\alpha*|v|^p)|v|^p
 -\frac1{2q}\int(I_\beta*|u|^q)|u|^q .
\end{equation*}
The mixed term is continuous because~$\nabla u\in L^{N/(a+1)}$ and~$\nabla v\in L^{N/(b+1)}$, and these exponents are conjugate.

Indeed, for~$v\in C_c^\infty$,
\begin{equation*}
 v=\Gamma*(-\Delta v),\qquad
 |\nabla v|\le |\mathbb S^{N-1}|^{-1}I_1*|\Delta v| .
\end{equation*}
Both the embeddings and the gradient bounds follow by completion from~$1/s'-1/N=(a+1)/N$, $1/t'-1/N=(b+1)/N$ and the Hardy--Littlewood--Sobolev inequality (HLS)~\cite{Lieb}
\begin{equation}\label{hls}
 \|I_\gamma*F\|_{N d/(N-\gamma d)}\le C_{N,\gamma,d}\|F\|_d,
 \qquad 0<\gamma<N,\quad 1<d<N/\gamma\,.
\end{equation}
In particular, convolution with~$I_\alpha$ maps~$L^{2N/(N+\alpha)}$ continuously into its dual~$L^{2N/(N-\alpha)}$, and convolution with~$I_\beta$ maps~$L^{2N/(N+\beta)}$ continuously into~$L^{2N/(N-\beta)}$. To differentiate the two interaction terms, we use the pointwise estimate
\begin{equation*}
 \big||z|^{m-2}z-|w|^{m-2}w\big|\le C_m
 \begin{cases}
 |z-w|^{m-1},&1<m<2,\\
 |z-w|,&m=2,\\
 (|z|+|w|)^{m-2}|z-w|,&m>2 ,
 \end{cases}
\end{equation*}
where~$|z|^{m-2}z$ is understood to be zero at~$z=0$. For~$1<m<2$ the estimate follows from subadditivity of~$t^{m-1}$ on~$[0,\infty)$ when~$zw\ge0$, and from
\begin{equation*}
 |z|^{m-1}+|w|^{m-1}\le 2^{2-m}(|z|+|w|)^{m-1}
\end{equation*}
when~$zw<0$. For~$m\ge2$ it follows from the mean value theorem. For~$m>1$ and~$1<r<\infty$, H\"older's inequality gives continuity of~$u\mapsto |u|^{m-2}u$ from~$L^{mr}$ to~$L^{mr/(m-1)}$. The identity
\begin{equation*}
 |u+h|^m-|u|^m
 =m\int_0^1 |u+\tau h|^{m-2}(u+\tau h)h\,d\tau
\end{equation*}
gives Fr\'echet differentiability of~$u\mapsto |u|^m$ from~$L^{mr}$ to~$L^r$. Indeed, after subtraction of~$m|u|^{m-2}uh$ the remainder has~$L^r$ norm at most
\begin{equation*}
 m\|h\|_{mr}\sup_{0\le\tau\le1}
 \big\||u+\tau h|^{m-2}(u+\tau h)-|u|^{m-2}u\big\|_{mr/(m-1)}
 =o(\|h\|_{mr}).
\end{equation*}
The same continuity estimate gives continuity of the derivative. Since~$s/p=2N/(N+\alpha)$ and~$t/q=2N/(N+\beta)$, HLS and the symmetry of both kernels show that both interaction terms are of class~$C^1$ on~\eqref{space}.

Each factor in the double integral contributes equally to the first variation. For instance, the term involving~$v$ has derivative
\begin{equation*}
 \psi\longmapsto -\int (I_\alpha*|v|^p)|v|^{p-2}v\psi .
\end{equation*}
Testing the first variation against compactly supported smooth pairs gives~\eqref{sys} at every positive critical point. Theorem~\ref{main} concerns a given solution and does not require an existence theorem for ground states.

\section{Interaction energies and critical norms}\label{energysec}

For solutions of~\eqref{sys}, finiteness of either interaction integral implies finiteness of both critical norms. To prove~\eqref{halforder} below, we use the fact that~$I_{\alpha/2}*I_{\alpha/2}$ is a constant multiple of~$I_\alpha$, and likewise for~$I_{\beta/2}*I_{\beta/2}$ and~$I_\beta$.

\begin{Prop}\label{energy}
For every nonnegative distributional solution of~\eqref{sys}, the following four conditions are equivalent.
\begin{equation}\label{four}
 \begin{gathered}
 \iint_{\R^N\times\R^N}\frac{V(x)^p V(y)^p}{|x-y|^{N-\alpha}}\,dx\,dy<\infty,\qquad
 \iint_{\R^N\times\R^N}\frac{U(x)^q U(y)^q}{|x-y|^{N-\beta}}\,dx\,dy<\infty,\\
 V\in L^s,\qquad U\in L^t .
 \end{gathered}
\end{equation}
If any of these conditions holds, then
\begin{equation}\label{newtonUV}
 \begin{gathered}
 U=\Gamma*f_U,\qquad V=\Gamma*f_V,\\
 \iint_{\R^N\times\R^N}\frac{V(x)^p V(y)^p}{|x-y|^{N-\alpha}}\,dx\,dy
 =\iint_{\R^N\times\R^N}\frac{U(x)^q U(y)^q}{|x-y|^{N-\beta}}\,dx\,dy .
 \end{gathered}
\end{equation}
Independently of~\eqref{four}, either both components vanish almost everywhere or both are positive almost everywhere.
\end{Prop}

\begin{proof}
Let~$g$ be nonnegative and measurable with~$\int_{\R^N}(I_\alpha*g)g<\infty$. By homogeneity and rotation invariance,
\begin{equation*}
 I_{\alpha/2}*I_{\alpha/2}=\kappa_\alpha I_\alpha,\qquad
 \kappa_\alpha=\int_{\R^N}\frac{dy}{|e_1-y|^{N-\alpha/2}|y|^{N-\alpha/2}}\in(0,\infty).
\end{equation*}
Indeed, the singularities at zero and at~$e_1$ have order~$N-\alpha/2<N$, and the integrand decays as~$|y|^{-2N+\alpha}$ at infinity. Tonelli's theorem gives
\begin{equation*}
 \|I_{\alpha/2}*g\|_2^2=\kappa_\alpha\int_{\R^N}(I_\alpha*g)g,\qquad
 I_{\alpha/2}*(I_{\alpha/2}*g)=\kappa_\alpha I_\alpha*g .
\end{equation*}
Since~$\alpha<N$, the exponent~$2$ lies strictly below~$2N/\alpha$. Applying~\eqref{hls} to~$I_{\alpha/2}*g$ with~$\gamma=\alpha/2$ and~$d=2$ gives
\begin{equation}\label{halforder}
 \|I_\alpha*g\|_{2N/(N-\alpha)}
 \le C\left(\int_{\R^N}(I_\alpha*g)g\right)^{1/2}.
\end{equation}
The application of HLS to the half-order potential in~\eqref{halforder} requires no a priori assumption that~$g\in L^{2N/(N+\alpha)}$. Replacing~$\alpha$ by~$\beta$ throughout gives the estimate for~$I_\beta$, with~$\kappa_\beta$ in the convolution identities.

Suppose first that
\begin{equation*}
 \iint_{\R^N\times\R^N}\frac{V(x)^p V(y)^p}{|x-y|^{N-\alpha}}\,dx\,dy<\infty .
\end{equation*}
By~\eqref{halforder} with~$g=V^p$, we have~$W\in L^{N/c_\alpha}$. The factorization
\begin{equation*}
 f_U=W^{1/p}(WV^p)^{(p-1)/p},\qquad
 \frac{c_\alpha}{Np}+\frac{p-1}{p}=1-\frac bN=\frac1{s'},
\end{equation*}
allows us to apply H\"older's inequality and~\eqref{halforder} once more. We find
\begin{equation*}
 \|f_U\|_{s'}
 \le \|W\|_{N/c_\alpha}^{1/p}\left(\int_{\R^N} WV^p\,dx\right)^{(p-1)/p}
 \le C\left(\iint_{\R^N\times\R^N}\frac{V(x)^p V(y)^p}{|x-y|^{N-\alpha}}\,dx\,dy\right)^{1-1/(2p)} .
\end{equation*}
Since~$1/s'-2/N=1/t$ and~$1<s'<N/2$, \eqref{hls} gives~$\Gamma*f_U\in L^t$. Approximating~$f_U$ in~$L^{s'}$ by smooth functions of compact support and using the same estimate to pass to the limit, we obtain~$-\Delta(\Gamma*f_U)=f_U$ in distributions. Thus~$U-\Gamma*f_U$ is harmonic by Weyl's lemma.

To show that the harmonic part vanishes, we use the other Riesz potential. Choose~$z$ such that~$Z(z)<\infty$. For each~$x\in\R^N$, comparison with the kernel at~$z$ and H\"older's inequality give
\begin{equation*}
 \int_{B_R(x)} U^q\le (R+|z-x|)^{N-\beta} Z(z),\qquad
 \frac1{|B_R|}\int_{B_R(x)} U
 \le C R^{-N/q}(R+|z-x|)^{(N-\beta)/q}Z(z)^{1/q}\longrightarrow0 .
\end{equation*}
The average of~$|\Gamma*f_U|$ over the same ball is at most~$|B_R|^{-1/t}\|\Gamma*f_U\|_t$. Letting~$R\to\infty$ in the mean value formula for the harmonic representative of~$U-\Gamma*f_U$, we obtain~$U=\Gamma*f_U$ almost everywhere. In particular, $U\in L^t$.

Now~$U^q\in L^{2N/(N+\beta)}$, so~\eqref{hls} gives
\begin{equation*}
 \iint_{\R^N\times\R^N}\frac{U(x)^q U(y)^q}{|x-y|^{N-\beta}}\,dx\,dy
 \le C\|U^q\|_{2N/(N+\beta)}^2=C\|U\|_t^{2q}<\infty .
\end{equation*}
Conversely, suppose that the interaction integral of~$U^q$ is finite. Applying~\eqref{halforder} to~$g=U^q$ with~$\beta$ in place of~$\alpha$, we obtain~$Z\in L^{N/c_\beta}$ and hence~$f_V=Z^{1/q}(ZU^q)^{(q-1)/q}\in L^{t'}$. Here we use
\begin{equation*}
 \frac{c_\beta}{Nq}+\frac{q-1}{q}=1-\frac aN=\frac1{t'},
 \qquad \frac1{t'}-\frac2N=\frac1s\,.
\end{equation*}
Arguing as above, now with a point of finiteness of~$W$ to exclude the harmonic part, we obtain
\begin{align*}
 \iint_{\R^N\times\R^N}\frac{U(x)^q U(y)^q}{|x-y|^{N-\beta}}\,dx\,dy<\infty
 &\quad\Longrightarrow\quad V=\Gamma*f_V\in L^s\\
 &\quad\Longrightarrow\quad \iint_{\R^N\times\R^N}\frac{V(x)^p V(y)^p}{|x-y|^{N-\alpha}}\,dx\,dy<\infty .
\end{align*}
In both cases the implication from the critical norm to the interaction integral follows directly from~\eqref{hls}, since~$t/q=2N/(N+\beta)$ and~$s/p=2N/(N+\alpha)$. This proves the equivalence in~\eqref{four}.

To prove the equality of the two interaction integrals, we use Tonelli's theorem and the symmetry of~$\Gamma$ to write
\begin{equation*}
 \int_{\R^N} WV^p=\int_{\R^N} V f_U
 =\int_{\R^N} (\Gamma*f_V)f_U
 =\int_{\R^N} U f_V=\int_{\R^N} ZU^q .
\end{equation*}
For the last assertion, let~$y$ be either component. Since~$-\Delta y\ge0$ in distributions, convolution with a nonnegative smooth approximate identity gives smooth superharmonic functions. Applying the ball mean inequality to these functions and passing to the limit at any Lebesgue point~$x$ of~$y$, we obtain
\begin{equation*}
 y(x)\ge \frac1{|B_R|}\int_{B_R(x)}y(z)\,dz\qquad(R>0).
\end{equation*}
The integral converges under mollification by local~$L^1$ convergence. If~$y$ is nonzero, the right-hand side is positive for all sufficiently large~$R$. Finally, if~$U=0$ almost everywhere, then~$WV^{p-1}=0$ almost everywhere. A nonzero~$V$ would give~$W>0$ almost everywhere and hence~$WV^{p-1}>0$ on a set of positive measure. The same argument with~$U,V$ interchanged completes the proof.
\end{proof}

We also obtain~\eqref{one} if~$U,V\in\dot H^1(\R^N)$, where~$\dot H^1$ is the completion of~$C_c^\infty$ in the gradient norm. To justify testing the first equation with~$V$, choose~$\chi\in C_c^\infty(B_2)$ with~$0\le\chi\le1$ and~$\chi=1$ on~$B_1$. The Sobolev inequality and H\"older's inequality give
\begin{equation*}
 \|\nabla(V-\chi(\cdot/R)V)\|_2
 \le \|\nabla V\|_{L^2(B_R^c)}
      +C\|V\|_{L^{2N/(N-2)}(B_{2R}\setminus B_R)}
 \longrightarrow0 .
\end{equation*}
Mollifying the cutoffs of~$V$ with a nonnegative kernel and passing to a subsequence, we obtain nonnegative~$v_j\in C_c^\infty$ converging to~$V$ in the gradient norm and almost everywhere. Testing the first equation against~$v_j$ and applying Fatou's lemma, we obtain
\begin{align*}
 \iint_{\R^N\times\R^N}\frac{V(x)^p V(y)^p}{|x-y|^{N-\alpha}}\,dx\,dy
 &=\int_{\R^N} V f_U\,dx
 \le \liminf_{j\to\infty}\int_{\R^N} v_j f_U\,dx\\
 &=\int_{\R^N}\nabla U\cdot\nabla V\,dx<\infty .
\end{align*}
Thus Theorem~\ref{main} applies also to nontrivial nonnegative solutions in~$\dot H^1\times\dot H^1$. The spaces for the perturbations remain those in the theorem.

\subsection{The zero solution}
For the nonlinearities extended to real-valued functions, the Hardy--Littlewood--Sobolev and H\"older inequalities give
\begin{align*}
 \|(I_\alpha*|v|^p)|v|^{p-2}v\|_{s'}&\le C\|v\|_s^{2p-1},\\
 \|(I_\beta*|u|^q)|u|^{q-2}u\|_{t'}&\le C\|u\|_t^{2q-1}.
\end{align*}
Since both exponents on the right exceed one, both nonlinearities have zero Fr\'echet derivative at the origin. Thus the linearization at~$(0,0)$ reduces to~$-\Delta\phi=-\Delta\psi=0$. The mean value property gives~$\phi=\psi=0$ in~$L^t\times L^s$, and the Sobolev embeddings give the same conclusion in~\eqref{space}. We use~\eqref{lin} only at positive solutions.

\subsection{Newton representation for classical solutions}

In Appendix~\ref{autoenergy} we shall need the Newton representations for classical solutions before any energy estimate is available. Let~$(U,V)$ be a positive~$C^2$ solution with both potentials finite everywhere. The ball average estimate in the proof of Proposition~\ref{energy} uses only~$Z(z)<\infty$ at a single point and~$q>1$. The average of~$U$ over~$B_R(x)$ therefore tends to zero. Since~$U$ is superharmonic, its spherical average is nonincreasing in~$R$ and lies between zero and the ball average. Integrating the equation for the spherical average gives
\begin{equation*}
 U(x)=\frac{1}{|\partial B_R|}\int_{\partial B_R(x)}U\,dS
  +\int_{B_R(x)}\big(\Gamma(x-y)-\Gamma(Re_1)\big)f_U(y)\,dy .
\end{equation*}
The integrand extended by zero outside~$B_R(x)$ increases to~$\Gamma(x-y)f_U(y)$. Monotone convergence gives~$U=\Gamma*f_U$ pointwise. Using a point of finiteness of~$W$ in place of~$Z$, we obtain~$V=\Gamma*f_V$ in the same way. Neither representation requires~\eqref{four}.

\section{Regularity, decay and symmetry}\label{profiles}

\subsection{Regularity and decay at the critical scale}
Let~$(U,V)$ be a nontrivial nonnegative distributional solution of~\eqref{sys} satisfying~\eqref{one}. We do not assume symmetry at this stage. By Proposition~\ref{energy}, $U,V>0$ almost everywhere and~$(U,V)\in L^t\times L^s$. The Hardy--Littlewood--Sobolev inequality~\eqref{hls} and H\"older's inequality give
\begin{equation*}
 \begin{gathered}
 W\in L^{N/c_\alpha},\quad Z\in L^{N/c_\beta},\quad f_U\in L^{s'},\quad f_V\in L^{t'},\\
 \frac{c_\alpha}N+\frac{p-1}{s}=\frac1{s'},\qquad \frac{c_\beta}N+\frac{q-1}{t}=\frac1{t'} .
 \end{gathered}
\end{equation*}
By~\eqref{newtonUV} and the definitions of~$W,Z$, we have
\begin{equation}\label{rows}
 \begin{aligned}
 U&=\Gamma*(V^{p-1}W), & V&=\Gamma*(U^{q-1}Z),\\
 W&=I_\alpha*(V^{p-1}V), & Z&=I_\beta*(U^{q-1}U).
 \end{aligned}
\end{equation}
For~$Y=(U,V,W,Z)$ the scaling exponents and kernel orders are~$k=(a,b,c_\alpha,c_\beta)$ and~$(\gamma_1,\gamma_2,\gamma_3,\gamma_4)=(2,2,\alpha,\beta)$, respectively. We regard the first factor in each product as a coefficient, so that
\begin{equation*}
 D=(V^{p-1},U^{q-1},V^{p-1},U^{q-1}),\qquad
 d=\big((p-1)b,(q-1)a,(p-1)b,(q-1)a\big).
\end{equation*}
We have~$D_i\in L^{N/d_i}$, $d_i>0$ and~$k_i+\gamma_i<N$. The factors multiplying~$D_i$ in~\eqref{rows} are~$W,Z,V,U$, in this order. Their exponents satisfy
\begin{equation*}
 (k_i+\gamma_i-d_i)_{i=1}^4=(c_\alpha,c_\beta,b,a).
\end{equation*}
Thus, if we keep the coefficients~$D_i$ fixed and decrease all four exponents by the same amount, the identities needed to apply HLS in~\eqref{rows} are preserved.

\begin{lemma}\label{reg}
Each component~$Y_i$ has a strictly positive representative in~$C^\infty\cap C_0$ satisfying~$Y_i(x)=o(|x|^{-k_i})$ as~$|x|\to\infty$.
\end{lemma}
\begin{proof}
We adapt the truncation argument of Chen and Li~\cite[proof of Theorem~1.3, (2.7)--(2.14)]{CLreg} for the critical Hardy--Littlewood--Sobolev system. Hang~\cite[p.~374, Theorem~1.1]{Hang} proved smoothness for that system throughout the admissible range, including sublinear powers. In~\eqref{rows}, keeping~$W$ and~$Z$ as unknowns allows us to use~$V^{p-1}$ and~$U^{q-1}$ as coefficients in all four equations. Since~$p-1,q-1>0$, the corresponding exponents~$d_i$ remain positive even when~$p<2$ or~$q<2$.

Choose~$0<\delta<\min_i\{k_i,d_i\}$ and restrict the coefficients~$D_i$ in~\eqref{rows} to~$\{D_i>L\}$. The resulting linear operator is a contraction on two product spaces for all sufficiently large~$L$. Indeed, for~$\tau=0,\delta$, the identity
\begin{equation*}
 \frac{d_i}{N}+\frac{k_i+\gamma_i-d_i-\tau}{N}=\frac{k_i+\gamma_i-\tau}{N}
 \in(\gamma_i/N,1)
\end{equation*}
allows us to apply H\"older's inequality and~\eqref{hls}. On~$\prod_i L^{N/(k_i-\tau)}$ the operator norm is bounded by~$C\max_i\|D_i\ind_{\{D_i>L\}}\|_{N/d_i}$, which tends to zero as~$L\to\infty$. For the complementary part we keep the original exponent of the factor multiplying~$D_i$ and use
\begin{equation*}
 D_i\ind_{\{D_i\le L\}}\in L^{N/d_i}\cap L^{N/(d_i-\delta)},\qquad
 \frac{d_i-\delta}{N}+\frac{k_i+\gamma_i-d_i}{N}
 =\frac{k_i+\gamma_i-\delta}{N}\,.
\end{equation*}
Write~$T_L$ for the operator with the restricted coefficients and~$F_L$ for the remaining part of the right-hand side evaluated at~$Y$. We have~$Y=T_LY+F_L$, with~$F_L$ in both product spaces by the estimates above. For large~$L$ the series~$\sum_{n\ge0}T_L^n F_L$ converges in both spaces to the same distribution, since both norms control convergence in~$L^1_{\rm loc}$. Uniqueness in~$\prod_iL^{N/k_i}$ identifies its sum with~$Y$.

Interpolating componentwise, we obtain~$Y_i\in L^{N/(\theta k_i)}$ for any common~$\theta\in(0,1)$ sufficiently close to one, since~$k_i-\delta\le\theta k_i\le k_i$ for all four indices. Returning to the nonlinear system, we now use this improved integrability also for the coefficients. Thus the source in the~$i$th equation of~\eqref{rows} belongs to~$L^{N/[\theta(k_i+\gamma_i)]}\cap L^{N/(k_i+\gamma_i)}$. Set~$\varepsilon=(\min_i\gamma_i)/(2\max_i k_i)$ and~$\theta_+=\theta-\varepsilon(1-\theta)$. If~$\theta_+>0$, then
\begin{equation*}
 \theta(k_i+\gamma_i)<\theta_+k_i+\gamma_i<k_i+\gamma_i .
\end{equation*}
Interpolation between the two source spaces followed by~\eqref{hls} yields~$Y_i\in L^{N/(\theta_+k_i)}$. At each step~$1-\theta_+=(1+\varepsilon)(1-\theta)$, so after finitely many steps we reach~$\theta_+\le0$. At this stage
\begin{equation*}
 \theta(k_i+\gamma_i)\le \theta_+ k_i+\gamma_i
       -\tfrac12(1-\theta)\gamma_i <\gamma_i\,.
\end{equation*}
Thus the two source exponents lie strictly on opposite sides of~$N/\gamma_i$. Applying H\"older's inequality with the larger exponent on~$|x-y|<1$ and the smaller one on~$|x-y|\ge1$ bounds each potential uniformly. Truncation followed by mollification approximates each source in both norms simultaneously. The corresponding potentials belong to~$C_0$ and converge uniformly, so~$Y_i\in C_0$.

The integral representations now give strict positivity everywhere. By interior elliptic estimates, $U,V\in C^{1,\theta}_{\rm loc}$ for every~$0<\theta<1$. To estimate~$W=I_\alpha*V^p$ on a fixed closed ball, split~$V^p$ with a smooth compactly supported cutoff equal to one on a neighborhood of the ball. In the local integral we translate the variable of integration and differentiate the product of the cutoff and the source. Only the local integrability of~$I_\alpha$ enters the resulting H\"older estimates, even when~$\alpha\le1$. On the support of the remaining source, each derivative of fixed order of~$I_\alpha(x-y)$ is bounded by~$C(1+|y|)^{\alpha-N}$ uniformly for~$x$ in the ball. This majorant belongs to~$L^{N/c_\alpha}$ and~$V^p$ to the conjugate space~$L^{2N/(N+\alpha)}$, justifying differentiation under the integral. For~$Z=I_\beta*U^q$ we use the local integrability of~$I_\beta$, the majorant~$C(1+|y|)^{\beta-N}$ in~$L^{N/c_\beta}$ and~$U^q\in L^{2N/(N+\beta)}$. Since the profiles have positive minima on compact sets, we can iterate this argument together with the interior Schauder estimates to obtain smoothness.

To prove the decay, set~$m(x)=\sum_iY_i(x)^{1/k_i}$. If~$|x|m(x)$ fails to tend to zero, there are~$\rho>0$ and a sequence~$|x_n|\to\infty$ such that~$|x_n|m(x_n)\ge8\rho$. Choose~$y_n$ maximizing~$m(y)\operatorname{dist}(y,\partial\mathcal B_n)$ in~$\mathcal B_n=B_{|x_n|/2}(x_n)$ and put~$\lambda_n=1/m(y_n)$. Comparison with the value at~$x_n$ gives~$\operatorname{dist}(y_n,\partial\mathcal B_n)\ge4\rho\lambda_n$. Each point of~$B_{2\rho\lambda_n}(y_n)$ lies at least half as far from~$\partial\mathcal B_n$ as~$y_n$ does. Maximality therefore gives~$m\le2m(y_n)$ on this smaller ball.

By scaling, the functions~$\lambda_n^{k_i}Y_i(y_n+\lambda_n x)$ solve~\eqref{rows}. They are uniformly bounded on~$B_{2\rho}$, and the sum of their respective~$1/k_i$ powers at zero equals one. They are also equicontinuous on~$B_\rho$. For the contribution from~$B_{2\rho}$ this follows from the uniform bound on the rescaled sources and continuity of translations of the kernels in~$L^1$ on bounded sets. For~$|x|<\rho$ and~$|y|\ge2\rho$ every kernel~$J\in\{\Gamma,I_\alpha,I_\beta\}$ satisfies~$|\nabla J(x-y)|\le C_\rho J(y)$. Positivity thus bounds the gradient of the remaining integral by a constant times the rescaled value at zero. On the other hand, the integral over~$B_\rho$ of the~$N/k_i$ power of each rescaled component is bounded by~$\int_{\mathcal B_n}Y_i^{N/k_i}\to0$, since the balls escape to infinity. Passing to a subsequence, we may suppose that some fixed component has rescaled value at least~$4^{-k_i}$ at zero. Equicontinuity gives a uniform positive lower bound on a fixed smaller ball, a contradiction.
\end{proof}

\subsection{An integrable source}
Interchanging the equations if necessary, we may assume that~$a\le b$, as in Section~\ref{intro}. In this ordering we need an integrable bound only for~$f_V$. We shall use it in the moving plane argument and in the proof of compactness in Section~\ref{monosec}.

For a component of scaling exponent~$k$, a gain of~$v$ in the decay exponent means that the component is bounded by a constant times~$(1+|x|)^{-k-v}$. We first determine how an improvement in the decay of~$V$ affects that of~$U$ and hence that of~$f_V$. The bound~$b$ in the definition of~$A$ below corresponds to the Newton rate of decay for~$U$, since~$a+b=N-2$. In the definition of~$B$ we estimate the source~$f_V$ before taking its Newton potential.

\begin{lemma}\label{dual-gain}
Suppose~$N\ge3$, $0<\alpha,\beta<N$, $p,q>1$ and
\begin{equation*}
 0<a=\frac{N+\beta}{2q}\le b=\frac{N+\alpha}{2p},\qquad a+b=N-2\,.
\end{equation*}
With~$c_\alpha,c_\beta$ as in~\eqref{scale}, define
\begin{equation*}
 A(v)=\min\{b,(p-1)v+\min(c_\alpha,pv)\},\qquad
 B(u)=(q-1)u+\min(c_\beta,qu)\,.
\end{equation*}
There exist constants~$\kappa\in(0,1)$ and~$\lambda>1$ such that for all~$0<v\le a$,
\begin{equation}\label{gain-pair}
 0<\kappa v<A(v),\qquad B(\kappa v)\ge\lambda v\,.
\end{equation}
\end{lemma}
\begin{proof}
Choose
\begin{equation*}
 \frac{a}{b+2}<\kappa<\min\left\{1,\frac{a+2}{b}\right\},
 \qquad \lambda=\frac{b+2}{a}\kappa\,.
\end{equation*}
The interval is nonempty since~$a\le b$ and~$ab<(a+2)(b+2)$, and the lower bound on~$\kappa$ gives~$\lambda>1$. Since~$pb=N-c_\alpha>c_\alpha$, both~$c_\alpha$ and~$pv$ are at least~$c_\alpha v/b$ for~$0<v\le a\le b$. It follows from~\eqref{scale} that
\begin{equation*}
 A(v)\ge\min\left\{b,\frac{(p-1)b+c_\alpha}{b}v\right\}
 =\min\left\{b,\frac{a+2}{b}v\right\}>\kappa v\,.
\end{equation*}
For~$u=\kappa v<a$, the inequality~$qa=N-c_\beta>c_\beta$ gives~$\min(c_\beta,qu)\ge c_\beta u/a$. Therefore
\begin{equation*}
 B(u)\ge\frac{(q-1)a+c_\beta}{a}u=\frac{b+2}{a}\kappa v=\lambda v\,.
\end{equation*}
\end{proof}

\begin{lemma}\label{mass}
There exist~$\sigma>0$ and~$C<\infty$ such that~$f_V(x)\le C(1+|x|)^{-N-\sigma}$ for all~$x\in\R^N$.
\end{lemma}
\begin{proof}
We first record a weighted estimate. For~$0<\gamma<N$ and~$0<\nu<N-\gamma$, we have
\begin{equation}\label{weight}
 [I_\gamma*\big((1+|\cdot|)^{-\nu-\gamma}\big)](x)
 \le C(1+|x|)^{-\nu}.
\end{equation}
For~$|x|\ge1$, replace~$1+|y|$ by~$|y|$ in the integrand and rescale by~$|x|$. The resulting integral converges at the origin since~$\nu+\gamma<N$, at the kernel singularity since~$\gamma>0$, and at infinity since~$\nu>0$. For~$|x|\le1$, split the integral at~$|y|=2$ and use local integrability of the kernel on the inner ball and decay of order~$|y|^{-N-\nu}$ on its complement.

Restrict the coefficients~$D_i$ in~\eqref{rows} to~$|x|>L$. Lemma~\ref{reg} gives~$D_i=o(|x|^{-d_i})$. By~\eqref{weight}, the resulting linear operator has norm~$o(1)$ as~$L\to\infty$ in each of the two weighted supremum norms
\begin{equation*}
 \max_i\|(1+|x|)^{k_i+\tau}Y_i\|_\infty,
 \qquad \tau=0,\delta,\qquad 0<\delta<\min(a,b,c_\alpha,c_\beta).
\end{equation*}
Indeed, $k_i+\tau<N-\gamma_i$, and for any vector in the corresponding unit ball the absolute value of the product in the~$i$th equation on~$|x|>L$ is at most
\begin{equation*}
 \Big(\sup_{|z|>L}(1+|z|)^{d_i}D_i(z)\Big)
 (1+|x|)^{-k_i-\gamma_i-\tau}.
\end{equation*}
The remaining sources are bounded and supported in~$\overline B_L$. Their potentials are bounded and decay at least as fast as~$|x|^{\gamma_i-N}$ at infinity, so they belong to both spaces. The argument of Lemma~\ref{reg}, with uniqueness in the space corresponding to~$\tau=0$, gives~$Y_i=O((1+|x|)^{-k_i-\delta})$.

Let~$\kappa,\lambda$ be as in Lemma~\ref{dual-gain} and fix~$1<\rho<\lambda$. Suppose that~$V(x)=O((1+|x|)^{-b-v})$ for some~$0<v<a$. By the preceding estimate we may start with~$v=\delta$. Since~$pb=c_\alpha+\alpha$, we have
\begin{equation*}
 V^p=O((1+|x|)^{-c_\alpha-\alpha-pv})\,.
\end{equation*}
Applying~\eqref{weight} to~$W=I_\alpha*V^p$, we obtain for every~$0<w<\min\{c_\alpha,pv\}$,
\begin{equation*}
 W=O((1+|x|)^{-c_\alpha-w}),\qquad
 f_U=O((1+|x|)^{-a-2-(p-1)v-w})\,.
\end{equation*}
By the first inequality in~\eqref{gain-pair}, $u=\kappa v<b$ and we may choose~$w$ in this interval so that~$(p-1)v+w>u$. A second application of~\eqref{weight}, now with order two and exponent~$a+u<N-2$, gives~$U=O((1+|x|)^{-a-u})$.

We next use~$qa=c_\beta+\beta$ to obtain
\begin{equation*}
 f_V=O((1+|x|)^{-b-2-z})\qquad(0<z<B(u))\,.
\end{equation*}
Indeed, choose~$0<w'<\min\{c_\beta,qu\}$ with~$z<(q-1)u+w'$. Applying~\eqref{weight} to~$Z=I_\beta*U^q$, we find
\begin{equation*}
 Z=O((1+|x|)^{-c_\beta-w'}),\qquad
 ZU^{q-1}=O((1+|x|)^{-b-2-(q-1)u-w'})\,.
\end{equation*}
By the second inequality in~\eqref{gain-pair}, $B(u)\ge\lambda v>\rho v$. If~$\rho v<a$, we take~$z=\rho v$ and apply~\eqref{weight} to the Newton kernel~$\Gamma$. Thus we may replace~$v$ by~$\rho v$ in the estimate for the decay of the second component.

After finitely many steps we have~$\rho v\ge a$. We may now choose~$a<z<B(u)$, so that~$b+2+z=N+(z-a)>N$. This proves the assertion with~$\sigma=z-a$. In particular, even in the case of equality at the last step, we have used~\eqref{weight} only with exponents strictly below the endpoint.
\end{proof}

\subsection{Common symmetry}
\begin{lemma}\label{symmetry}
The profiles~$U,V,W,Z$ are radial about a common center and strictly decreasing in the distance from that center.
\end{lemma}
\begin{proof}
For the local Lane--Emden system, Guo, Hu, Peng and Yuan~\cite[Lemma~2.7 and the proof of Lemma~2.8]{GHPY} estimate the Newton potential of an exterior source relative to the corresponding ground state component. We extend this estimate to~$f_V=ZU^{q-1}$ restricted to an arbitrary measurable set. This allows us to compare each profile with its reflection before symmetry is known.

Restricting the two Newton integrals to a fixed ball gives~$U,V\ge C(1+|x|)^{2-N}$. We claim that for every measurable set~$E\subset\R^N$ and every~$R\ge2$,
\begin{equation}\label{small}
 \sup_{x\in\R^N}\frac{[\Gamma*(f_V\ind_E)](x)}{V(x)}
 \le CR^{-\sigma}+C_R|E\cap B_R|^{2/N}.
\end{equation}
On~$|y|>R$ with~$|x-y|\ge(1+|x|)/2$, Lemma~\ref{mass} bounds the contribution to the numerator by~$C(1+|x|)^{2-N}R^{-\sigma}$. On the rest of~$\{|y|>R\}$ we have~$(1+|y|)\ge(1+|x|)/2$ and~$(1+|x|)\ge2R/3$. Integration of the kernel over the ball of radius~$(1+|x|)/2$ about~$x$ gives a bound of~$C(1+|x|)^{2-N-\sigma}$. Dividing by~$V(x)$ bounds the entire exterior contribution by~$CR^{-\sigma}$.

On~$E\cap B_R$ we use boundedness of~$f_V$ and the estimate~$\int_D|x-y|^{2-N}\,dy\le C|D|^{2/N}$, obtained by splitting at~$|x-y|=|D|^{1/N}$. For~$|x|\le2R$ the denominator has a positive lower bound depending on~$R$. For~$|x|>2R$ the contribution to the quotient is bounded by~$C|E\cap B_R|\le C_R|E\cap B_R|^{2/N}$. This proves~\eqref{small}.

Fix a unit vector~$e$. Let~$x^\lambda$ be the reflection of~$x$ across~$x\cdot e=\lambda$ and write~$y^\lambda(x)=y(x^\lambda)$. In the half-space~$\Sigma_\lambda=\{x:x\cdot e<\lambda\}$, define
\begin{equation*}
 H_y=\sup_{\Sigma_\lambda}\frac{(y-y^\lambda)_+}{y}
 \quad(y=U,V,W,Z),\qquad
 E_\lambda=\{x\in\Sigma_\lambda:U>U^\lambda\ \text{or}\ Z>Z^\lambda\}\,.
\end{equation*}
Splitting the integral in each equation~$y=J*S$ of~\eqref{rows}, with~$J\in\{\Gamma,I_\alpha,I_\beta\}$, at the plane and reflecting one half gives
\begin{equation*}
 y(x)-y^\lambda(x)=\int_{\Sigma_\lambda}
 [J(x-z)-J(x^\lambda-z)](S(z)-S^\lambda(z))\,dz .
\end{equation*}
For each choice of kernel the difference is positive in the open half-space and the integral of the absolute value is bounded by~$y(x)+y^\lambda(x)$. For~$A,B>0$ and~$m>0$, we use Le's estimate~\cite[(10)]{LeScalar} in the form
\begin{equation*}
 (A^m-B^m)_+\le\max(1,m)A^m (A-B)_+/A .
\end{equation*}
For~$B<A$, use~$(B/A)^m\ge B/A$ if~$m<1$ and convexity of the power function if~$m\ge1$. For products we also use
\begin{equation*}
 (1-uv)_+\le 1-\min(1,u)\min(1,v)\le(1-u)_++(1-v)_+
 \qquad(u,v\ge0)\,.
\end{equation*}
Taking~$u=W^\lambda/W$ and~$v=(V^\lambda/V)^{p-1}$, for instance, bounds~$(f_U-f_U^\lambda)_+/f_U$ by~$H_W+\max\{1,p-1\}H_V$. The relative bound remains uniform as~$V\to0$, including when~$p-1<1$. Since~$(f_V-f_V^\lambda)_+$ vanishes in~$\Sigma_\lambda\setminus E_\lambda$, we obtain
\begin{align*}
 H_W&\le pH_V,\qquad H_Z\le qH_U\,,\\
 H_U&\le\max\{1,p-1\}H_V+H_W\,,\\
 H_V&\le\big(\max\{1,q-1\}H_U+H_Z\big)
       \sup_x\frac{[\Gamma*(f_V\ind_{E_\lambda})](x)}{V(x)}\,.
\end{align*}
In particular~$H_U\le(p+\max\{1,p-1\})H_V$. Substituting this bound and~$H_Z\le qH_U$ into the last inequality gives
\begin{equation*}
 H_V\le (p+\max\{1,p-1\})(q+\max\{1,q-1\})H_V
 \sup_x\frac{[\Gamma*(f_V\ind_{E_\lambda})](x)}{V(x)}\,.
\end{equation*}
If the coefficient on the right is strictly less than one, then~$H_V=0$ since~$0\le H_V\le1$. The three preceding inequalities force~$H_U=H_W=H_Z=0$. Thus all four comparisons hold in~$\Sigma_\lambda$.

In~\eqref{small} choose first~$R$ large and then take the plane to the left of~$B_R$. The second term on the right vanishes, so the comparisons hold for all sufficiently negative~$\lambda$. Let~$\lambda_*$ be the supremum of those~$\lambda$ for which the four comparisons hold in~$\Sigma_\nu$ for every~$\nu\le\lambda$. Since~$U>0$ tends to zero at infinity, comparison at a fixed point rules out~$\lambda_*=\infty$. Continuity gives the inequalities at~$\lambda_*$.

Suppose that one comparison is strict somewhere. It is then strict on an open set. Each source is strictly increasing in each of its positive arguments, and the reflected kernels have strictly positive differences in the open half-space. Following the cycle~$V\to W\to U\to Z\to V$, we obtain strict inequalities everywhere in~$\Sigma_{\lambda_*}$ for all four profiles. For each point off the limiting plane we would then have~$\ind_{E_\lambda}\to0$ as~$\lambda\downarrow\lambda_*$. By dominated convergence, $|E_\lambda\cap B_R|\to0$ for each fixed~$R$. Choosing first~$R$ large and then the displacement small, we could continue the comparisons by~\eqref{small}, a contradiction. Thus all four profiles are symmetric about the limiting plane. Two distinct parallel planes of symmetry would imply periodicity, so the comparisons are strict at every earlier position.

Since~$U>0$ and~$U\in C_0$, it attains a maximum. In each coordinate direction a maximizer must lie on the corresponding symmetry plane. Indeed, if it lies off that plane, reflect it to the left if necessary. Comparison across the plane midway between the maximizer and its orthogonal projection then gives a larger value at the projection. Hence the coordinate symmetry planes intersect at the unique maximizer. Every other symmetry plane fixes this point, proving radial symmetry of all four profiles. Comparison across the plane midway between two points on the same ray from the center gives strict radial decrease.
\end{proof}

\section{The linearized system}\label{linearsec}
We retain the hypotheses of Theorem~\ref{main} and choose the common center given by Lemma~\ref{symmetry} as the origin. Simultaneous translation preserves both~\eqref{lin} and the perturbation spaces. We first estimate the derivatives arising from translations and dilations. For~$y=U,V$ the radial Newton formula gives
\begin{equation}\label{newt}
 M_y(r)=\int_0^r f_y(t)t^{N-1}\,dt=-r^{N-1}y'(r),\qquad
 y(r)=\int_r^\infty t^{1-N}M_y(t)\,dt .
\end{equation}
Since~$M_y$ is strictly increasing, the second identity yields~$y(r)>M_y(r)r^{2-N}/(N-2)$ for~$r>0$. Thus~$0<-ry'<(N-2)y$. Near the origin~$y'(r)=O(r)$ and~$y(0)>0$, whence~$|y'|\le Cy$ everywhere. Each pair in~\eqref{modes} therefore satisfies~$|\phi|\le CU$ and~$|\psi|\le CV$.

\begin{lemma}\label{signed}
The pairs in~\eqref{modes} solve~\eqref{lin} and belong to~$\dot W^{2,s'}\times\dot W^{2,t'}$. For arbitrary directions in~$L^t\times L^s$, the two source terms in~\eqref{lin} are the directional derivatives in~$L^1_{\rm loc}$ of the nonlinear terms in the Euler--Lagrange equations of Section~\ref{intro}. Every solution~$(\phi,\psi)\in L^t\times L^s$ of~\eqref{lin} satisfies
\begin{equation}\label{inverse}
 \phi=\Gamma*(P\psi),\qquad \psi=\Gamma*(Q\phi)
\end{equation}
with absolutely convergent integrals almost everywhere.
\end{lemma}
\begin{proof}
As observed in Section~\ref{intro}, translations and dilations preserve~\eqref{sys}. Integrating the bounds on the logarithmic derivatives following~\eqref{newt} gives~$y(x+h)\le Cy(x)$ for~$|h|\le1$ and~$y(\lambda x)\le Cy(x)$ for~$1/2\le\lambda\le2$. Throughout these ranges the absolute values of the derivatives with respect to the translation and dilation parameters are also bounded by~$Cy(x)$. Indeed, in the case of dilations we use the bound on the logarithmic derivative at the scaled radius. For each fixed~$x$, the differentiated integrands in the two Riesz potentials are therefore bounded by~$CI_\alpha(x-y)V(y)^p$ and~$CI_\beta(x-y)U(y)^q$. Their integrals are finite by Lemma~\ref{reg}. Dominated convergence justifies differentiation of the equations and gives~\eqref{lin} for the symmetry modes. In particular, differentiating the scaling formulas of Section~\ref{intro} for the two potentials, we obtain
\begin{equation}\label{potdil}
 \eta_*=c_\alpha W+x\cdot\nabla W,\qquad \zeta_*=c_\beta Z+x\cdot\nabla Z .
\end{equation}
For each mode, $|\eta|\le CW$ and~$|\zeta|\le CZ$, so~$|P\psi|\le Cf_U$ and~$|Q\phi|\le Cf_V$. By the integrability of the two sources proved in Section~\ref{profiles}, it remains to invert~$-\Delta$ on~$L^{s'}$ and~$L^{t'}$, respectively.

Indeed, convolution with~$\Gamma$ maps~$L^r$ into~$\dot W^{2,r}$ for~$1<r<N/2$. For~$F\in C_c^\infty$, the potential~$v=\Gamma*F$ satisfies~$v=O(|x|^{2-N})$ and~$\nabla v=O(|x|^{1-N})$ at infinity. Thus for a smooth cutoff~$\chi$ equal to one on~$B_1$ and supported in~$B_2$ we have
\begin{equation*}
 \|\Delta[(1-\chi(\cdot/R))v]\|_r=O(R^{N/r-N})\longrightarrow0.
\end{equation*}
It follows that~$v\in\dot W^{2,r}$ with~$\|\Delta v\|_r=\|F\|_r$. Approximation in~$L^r$ extends this norm identity to general data, and~\eqref{hls} identifies the limit with the Newton potential. The harmonic remainders vanish by the mean value property since they belong to~$L^t$ and~$L^s$, respectively.

\smallskip
\noindent\emph{Directional derivatives.}
Let~$(\phi,\psi)\in L^t\times L^s$. For arbitrary directions we no longer have the bounds relative to~$U,V$. By H\"older's inequality, $V^{p-1}\psi$ and~$U^{q-1}\phi$ belong to~$L^{2N/(N+\alpha)}$ and~$L^{2N/(N+\beta)}$, respectively. Thus~\eqref{hls} gives~$\eta\in L^{N/c_\alpha}$ and~$\zeta\in L^{N/c_\beta}$. For~$v_\tau=V+\tau\psi$ and~$w_\tau=I_\alpha*|v_\tau|^p$, write
\begin{equation*}
 \frac{w_\tau |v_\tau|^{p-2}v_\tau-WV^{p-1}}{\tau}
 =\frac{w_\tau-W}{\tau}\,|v_\tau|^{p-2}v_\tau
  +W\frac{|v_\tau|^{p-2}v_\tau-V^{p-1}}{\tau}\,.
\end{equation*}
By Section~\ref{intro} and~\eqref{hls}, as~$\tau\to0$,
\begin{equation*}
 \frac{w_\tau-W}{\tau}\longrightarrow\eta\quad\text{in }L^{N/c_\alpha},
 \qquad |v_\tau|^{p-2}v_\tau\longrightarrow V^{p-1}
       \quad\text{in }L^{s/(p-1)}\,.
\end{equation*}
Since~$1/s'=c_\alpha/N+(p-1)/s$, the first term on the right converges to~$\eta V^{p-1}$ in~$L^{s'}$. To control the second term when~$1<p<2$, we use the inequality
\begin{equation*}
 \big||z+h|^{p-2}(z+h)-z^{p-1}\big|\le C(p)z^{p-2}|h|
 \qquad(z>0)\,.
\end{equation*}
For~$|h|<z/2$ this follows from the mean value theorem on~$[z/2,3z/2]$. For~$|h|\ge z/2$, the left-hand side is at most~$C(p)|h|^{p-1}$ and~$|h|^{p-2}\le(z/2)^{p-2}$. This also covers perturbations for which~$z+h\le0$. In particular, for any compact set~$K$ and~$1<p<2$,
\begin{equation*}
 \left|\frac{|v_\tau|^{p-2}v_\tau-V^{p-1}}{\tau}\right|
 \le C(p)(\min_K V)^{p-2}|\psi|\qquad\text{a.e. on }K,\quad \tau\ne0 .
\end{equation*}
For~$p>2$ and~$|\tau|\le1$, the corresponding bound is~$C(p)(V^{p-2}|\psi|+|\psi|^{p-1})$. For~$p=2$ the quotient equals~$\psi$. In each case the majorant is locally integrable because~$s>p$. Since~$V>0$, the pointwise limit of the scalar quotient is~$(p-1)V^{p-2}\psi$ almost everywhere. Local boundedness of~$W$ and dominated convergence now give convergence of the full difference quotient to~$P\psi$ in~$L^1_{\rm loc}$.

For~$Q\phi$ we use the same decomposition, now with the exponents~$N/c_\beta$ and~$t/(q-1)$ in the first product. Since~$1/t'=c_\beta/N+(q-1)/t$, this product converges to~$\zeta U^{q-1}$ in~$L^{t'}$. When~$1<q<2$ the local majorant for the scalar quotient is~$C(q)(\min_K U)^{q-2}|\phi|$ on each compact set~$K$. For~$q\ge2$ we argue as above, using~$t>q$. Hence the difference quotient for the second source converges to~$Q\phi$ in~$L^1_{\rm loc}$.

\smallskip
\noindent\emph{Inverting the Laplacian.}
Now suppose that~$(\phi,\psi)$ solves~\eqref{lin}. To control the tails of the Newton integrals we need a global estimate. We obtain it by testing the two sources against~$V$ and~$U$, respectively. By the symmetry of each Riesz kernel and Tonelli's theorem,
\begin{equation*}
 \int V^p[I_\alpha*(V^{p-1}|\psi|)]=\int f_U|\psi|,\qquad
 \int U^q[I_\beta*(U^{q-1}|\phi|)]=\int f_V|\phi|.
\end{equation*}
Adding the contributions of the multiplication terms in~\eqref{lin} and applying H\"older's inequality, we obtain
\begin{equation}\label{bound}
 \int V\,P(|\psi|)=(2p-1)\int f_U|\psi|<\infty,\qquad
 \int U\,Q(|\phi|)=(2q-1)\int f_V|\phi|<\infty.
\end{equation}
Since~$|P\psi|\le P(|\psi|)$ and~$V\ge C(1+|x|)^{2-N}$, both choices~$D=P\psi$ and~$D=P(|\psi|)$ satisfy~$\int(1+|y|)^{2-N}|D(y)|\,dy<\infty$. For every compact set~$K$, the estimate~$\int_K\Gamma(x-y)\,dx\le C_K(1+|y|)^{2-N}$ gives~$\Gamma*|D|\in L^1_{\rm loc}$. Fubini's theorem therefore applies when we test~$\Gamma*D$ against~$-\Delta\chi$ for~$\chi\in C_c^\infty$, and we obtain~$-\Delta(\Gamma*D)=D$ in distributions.

To rule out a harmonic remainder, average the potential over~$B_R$ for~$R\ge1$. We obtain
\begin{equation*}
 \frac1{|B_R|}\int_{B_R}|\Gamma*D|
 \le C\int (R+|y|)^{2-N}|D(y)|\,dy\longrightarrow0 .
\end{equation*}
Indeed, the mean of the kernel is bounded by~$CR^{2-N}$ for~$|y|\le2R$ and by~$C|y|^{2-N}$ otherwise, so dominated convergence applies. The same limit holds on balls about any fixed center, since they lie in~$B_{2R}$ for all large~$R$. The mean of~$|\phi|$ on these balls tends to zero by H\"older's inequality. Taking~$D=P\psi$, we conclude that the harmonic distribution~$\phi-\Gamma*D$ vanishes by Weyl's lemma and the mean value property. Applying the same argument to~$Q\phi$ with the bound on~$Q(|\phi|)$ weighted by~$U$ proves the second identity in~\eqref{inverse}.
\end{proof}

\section{Monotonicity and compactness of the radial operators}\label{monosec}

We compare the Riesz potential of a source truncated to a ball with the potential of the full source. In the equation for~$V$, when~$0<\beta<2$, we compare the quotient on the boundary of a ball with its weighted average over the ball. By Newton's formula this comparison determines the sign of the kernel acting on the radial primitives.

\smallskip
\noindent\emph{Hypotheses for the radial estimates.}
We give the argument for~$V$, with~$Z=I_\beta*U^q$ and~$f_V=ZU^{q-1}$. The argument for~$U$ follows by interchanging~$(U,q,\beta,Z)$ and~$(V,p,\alpha,W)$. No ordering of~$\alpha$ and~$\beta$ is required.

Throughout this section assume that~$U,V$ are positive, continuous and radially nonincreasing, that~$W,Z$ are finite, continuous and radially nonincreasing, and that~$U=\Gamma*f_U$ and~$V=\Gamma*f_V$ pointwise, with the notation of Section~\ref{intro}. We state these hypotheses separately because Appendix~\ref{autoenergy} uses the comparison before the interaction energies are known to be finite. Only the compactness assertion of Lemma~\ref{compact} requires a finite source mass.

Let
\begin{equation*}
 K_\beta(u,t)=\int_{\mathbb S^{N-1}} I_\beta(ue_1-t\omega)\,d\omega\,.
\end{equation*}
Since the squared distance is $u^2+t^2-2ut\omega_1$, $K_\beta$ is symmetric. We define~$K_\alpha$ by the same formula with~$I_\alpha$ in place of~$I_\beta$. For a nonnegative radial source~$g$ we have
\begin{equation*}
 (I_\beta*g)(u)=\int_0^\infty K_\beta(u,t)g(t)\,t^{N-1}\,dt.
\end{equation*}
If~$0<\beta\le1$, then~$K_\beta(u,u)=+\infty$ for~$u>0$. Indeed, in polar coordinates about the pole the angular integrand, including the surface element, is of order~$\theta^{\beta-2}$ as the polar angle~$\theta$ tends to zero. In this range we compare the kernels only off the diagonal. For each fixed~$u$ and~$L<\infty$,
\begin{equation*}
 \int_0^L K_\beta(u,t)\,t^{N-1}\,dt=\int_{B_L}I_\beta(ue_1-y)\,dy<\infty
\end{equation*}
by $\beta>0$. In fact, for~$u>0$ and~$0<\delta<u$,
\begin{equation*}
 \int_{u-\delta}^{u+\delta} K_\beta(u,t)t^{N-1}\,dt
 =\int_{\{y:\,\lvert |y|-u\rvert<\delta\}} |ue_1-y|^{\beta-N}\,dy
 \longrightarrow0
 \qquad(\delta\downarrow0)
\end{equation*}
by absolute continuity of the integral on~$B_{2u}$. Thus deleting the diagonal leaves the radial integrals unchanged, even when the angular integral on the diagonal is infinite.

Let~$M_V$ be as in~\eqref{newt}. For~$R>0$ we define the quotient of the two potentials and its mean with respect to the radial source by
\begin{equation}\label{trunc}
 A_R(t)=\frac{[I_\beta*(U^q\ind_{B_R})](t)}{Z(t)},\qquad
 C_R(s)=\frac{\int_0^s A_R(t)\,dM_V(t)}{M_V(s)} .
\end{equation}
Interchanging the equations gives the corresponding quantities with weight~$dM_U$. The comparison below uses only radial monotonicity and finiteness of the potentials. Under the hypotheses of Theorem~\ref{main} these properties follow from Lemmas~\ref{reg} and~\ref{symmetry}.

\begin{lemma}\label{leftaverage}
For every~$R>0$ and~$0<\beta<N$, the function~$s\mapsto C_R(s)$ is nonincreasing on~$(0,\infty)$. If~$0<\beta<2$, then~$C_R'(s)<0$ for every~$s>0$. For the mean with weight~$dM_U$ the same conclusions hold with~$\alpha$ in place of~$\beta$.
\end{lemma}
\begin{proof}
We prove the assertions for the mean with weight~$dM_V$.
Since~$U^q\ind_{B_R}$ is bounded and compactly supported, continuity of translations of~$I_\beta$ in~$L^1$ on bounded sets gives continuity of the numerator of~$A_R$ in~\eqref{trunc}. Thus~$A_R$ is continuous with~$0<A_R<1$. Differentiating its weighted mean for~$s>0$, we obtain
\begin{equation}\label{avgdiff}
 C_R'(s)=\frac{M_V'(s)}{M_V(s)}\big(A_R(s)-C_R(s)\big).
\end{equation}
Since the factor multiplying the difference is positive, it suffices to prove~$C_R(s)\ge A_R(s)$, with strict inequality in the first case below.

\smallskip
\noindent\emph{Case $0<\beta<2$.}
Fix~$s>0$. On each compact subset of~$B_s$ the distance to the sphere of integration is positive. Applying the radial Laplacian under the integral for~$0<u<s$, we obtain
\begin{equation*}
 \big(u^{N-1}\partial_u K_\beta(u,s)\big)'
 =(N-\beta)(2-\beta)u^{N-1}
 \int_{\mathbb S^{N-1}}|ue_1-s\omega|^{\beta-N-2}\,d\omega>0.
\end{equation*}
By smoothness at zero, the radial flux vanishes there. Thus~$K_\beta(\cdot,s)$ is strictly increasing on~$(0,s)$. This calculation involves no differentiation across~$u=s$.

This strict increase also explains why the determinant inequality~\eqref{minor} below fails in the present range. For~$0<u<t_1<t_2$, homogeneity gives
\begin{equation*}
 \frac{K_\beta(u,t_1)}{K_\beta(0,t_1)}
 =\frac{K_\beta(u/t_1,1)}{K_\beta(0,1)}
 >\frac{K_\beta(u/t_2,1)}{K_\beta(0,1)}
 =\frac{K_\beta(u,t_2)}{K_\beta(0,t_2)}\,.
\end{equation*}
By continuity, the determinant with rows at~$u_1,u$ and columns at~$t_1,t_2$ is negative for all sufficiently small~$u_1>0$. To compare~$C_R(s)$ with~$A_R(s)$ in this range, we represent~$M_V(s)(C_R(s)-A_R(s))$ as the integral over~$(0,R)$ of a signed density of total mass zero.

For $u\ne s$ set
\begin{equation*}
 D_s(u)=[I_\beta*(U^{q-1}\ind_{B_s})](u)-\frac{M_V(s)}{Z(s)}K_\beta(u,s).
\end{equation*}
Both nonnegative terms are integrable against $U^q\,u^{N-1}\,du$ on the whole half-line. Indeed, Tonelli's theorem and symmetry give
\begin{align*}
 \int_0^\infty U(u)^q[I_\beta*(U^{q-1}\ind_{B_s})](u)\,u^{N-1}\,du
 &=\int_0^s U(t)^{q-1}Z(t)\,t^{N-1}\,dt=M_V(s),\\
 \frac{M_V(s)}{Z(s)}\int_0^\infty U(u)^q K_\beta(u,s)\,u^{N-1}\,du&=M_V(s).
\end{align*}
In particular, $U^qD_s\in L^1((0,\infty),u^{N-1}\,du)$ with zero integral. Restricting the integration in~$u$ to~$(0,R)$ gives
\begin{equation}\label{cross}
 \begin{aligned}
 \int_0^R U(u)^qD_s(u)\,u^{N-1}\,du
 &=\int_0^s U(t)^{q-1}[I_\beta*(U^q\ind_{B_R})](t)\,t^{N-1}\,dt-M_V(s)A_R(s)\\
 &=M_V(s)\big(C_R(s)-A_R(s)\big).
 \end{aligned}
\end{equation}

More precisely, the integral of~$U^q|D_s|$ with respect to~$u^{N-1}\,du$ is at most~$2M_V(s)$. Hence the signed integral in~\eqref{cross} is absolutely continuous in its upper limit, including at~$R=s$. The differentiation in~\eqref{avgdiff} acts only on the two indefinite integrals in~\eqref{trunc}.

The first term in~$D_s$ is radially nonincreasing. Indeed, the layer cake representation for the two radially nonincreasing factors reduces the assertion to monotonicity of the volume of intersection of two balls as their centers move apart. Slicing parallel to the line of centers gives intervals of fixed lengths whose overlap decreases or stays constant with increasing separation. Since~$K_\beta(\cdot,s)$ increases strictly on~$(0,s)$, $D_s$ decreases strictly there. For fixed~$u>s$, symmetry gives~$K_\beta(u,t)<K_\beta(u,s)$ for~$0<t<s$. Using~$Z(t)\ge Z(s)$ on this interval, we find
\begin{equation*}
 [I_\beta*(U^{q-1}\ind_{B_s})](u)
 <K_\beta(u,s)\int_0^s U(t)^{q-1}\,t^{N-1}\,dt
 \le K_\beta(u,s)\frac{M_V(s)}{Z(s)}\,.
\end{equation*}
Thus $D_s<0$ on $(s,\infty)$.

We claim that the signed density in~\eqref{cross} changes sign exactly once. Indeed, its total integral is zero and the integral over~$(s,\infty)$ is strictly negative. Hence~$D_s$ is positive somewhere in~$(0,s)$. Set
\begin{equation*}
 r_*=\sup\{u\in(0,s):D_s(u)>0\}.
\end{equation*}
Strict decrease on~$(0,s)$ gives~$D_s>0$ on~$(0,r_*)$ and~$D_s<0$ on~$(r_*,s)$, where the latter interval may be empty. For~$R\le r_*$ the integral in~\eqref{cross} is positive by the first inequality. For~$R>r_*$ it is the negative of the strictly negative integral over~$(R,\infty)$. Thus for every~$s,R>0$, including~$R=s$,
\begin{equation*}
 C_R(s)-A_R(s)=\frac{1}{M_V(s)}\int_0^R U(u)^q D_s(u)\,u^{N-1}\,du>0,
 \qquad C_R'(s)<0\,.
\end{equation*}
Here we have used only the equality of the two finite masses and the sign of~$D_s$ off the diagonal. In particular, we need neither a value at~$u=s$ nor monotonicity of~$A_R$.

\smallskip
\noindent\emph{Case $2\le\beta<N$.}
In this range the quotient~$A_R$ itself is nonincreasing. We use the determinant inequality of Xia, Zhang and Zhang~\cite[Lemmas~5.1--5.3]{XZZ} for the radial Riesz kernel. Multiplying the kernel by a positive constant preserves the sign of the determinant. We include the calculation with our normalization.
For $0<u_1<u_2$ and $0<t_1<t_2$ one has
\begin{equation}\label{minor}
 K_\beta(u_1,t_1)K_\beta(u_2,t_2)\ge K_\beta(u_1,t_2)K_\beta(u_2,t_1).
\end{equation}
To prove~\eqref{minor}, define
\begin{equation*}
 g(v)=\begin{cases}
 e^{-c_\beta v}(1-e^{-2v})^{\beta/2-1},&v>0,\\
 0,&v\le0
 \end{cases}\,.
\end{equation*}
In logarithmic coordinates the kernel admits the representation
\begin{equation}\label{auto}
 (ut)^{c_\beta} K_\beta(u,t)=\frac{2K_\beta(0,1)}{\mathrm B(c_\beta,\beta/2)}\int_{\R}g(\log u-z)g(\log t-z)\,dz\,.
\end{equation}
Here~$\mathrm B$ denotes the beta function. Suppose first that~$u<t$ and put~$\rho=u/t$. By scaling, $t^{N-\beta}K_\beta(u,t)/K_\beta(0,1)$ equals the spherical mean of~$|e_1-\rho\omega|^{\beta-N}$. For~$0<\rho<1$ its power series is
\begin{equation*}
 \sum_{j=0}^{\infty}
 \frac{(c_\beta)_j(1-\beta/2)_j}{(N/2)_j\,j!}\rho^{2j},
 \qquad (d)_j=d(d+1)\cdots(d+j-1),\quad (d)_0=1 .
\end{equation*}
Indeed, both zeros of~$1-2\rho\omega_1+\rho^2$ lie on the unit circle. Thus the Taylor series of $(1-2\rho\omega_1+\rho^2)^{-c_\beta}$ at zero converges uniformly in~$\omega$ on compact subdisks. The odd terms have zero mean by symmetry. For the term of degree~$2j$ we shall use the moment identity
\begin{equation*}
 \frac{1}{|\mathbb S^{N-1}|}
 \int_{\mathbb S^{N-1}}(\xi\cdot\omega)^{2j}\,d\omega
 =|\xi|^{2j}\frac{(1/2)_j}{(N/2)_j}
\end{equation*}
obtained by rotation and integration in the first coordinate. Substituting~$\nabla$ for~$\xi$ and dividing by~$(2j)!$ shows that the coefficient of~$\rho^{2j}$ is
\begin{equation*}
 \frac{\left.\Delta_x^j |x|^{\beta-N}\right|_{x=e_1}}{4^j j!(N/2)_j}
 =\frac{(c_\beta)_j(1-\beta/2)_j}{(N/2)_j\,j!}\,,
\end{equation*}
where the equality follows by iterating the radial Laplacian. The substitution~$v=e^{-2(\log u-z)}$ transforms the integral in~\eqref{auto} into
\begin{equation*}
 \frac{\rho^{c_\beta}}{2}\int_0^1 v^{c_\beta-1}(1-v)^{\beta/2-1}
                   (1-\rho^2v)^{\beta/2-1}\,dv .
\end{equation*}
For fixed~$0<\rho<1$ the binomial series of the last factor converges uniformly on~$[0,1]$. Termwise integration gives the same series multiplied by~$\rho^{c_\beta}\mathrm B(c_\beta,\beta/2)/2$. This proves~\eqref{auto} for~$u<t$, and symmetry covers~$u>t$. To pass to~$u=t>0$, observe that for~$\rho\in[1/2,1]$ the angular integrand is bounded by a constant times~$|e_1-\omega|^{\beta-N}$. This is integrable on the sphere since~$N-\beta<N-1$. On the right of~\eqref{auto} continuity follows from continuity of translations in~$L^2(\R)$, since~$g\in L^2(\R)$. The argument includes~$\beta=2$.

The function~$\log(1-e^{-2v})$ is concave for~$v>0$, so~$g$ is log-concave on its support. Consequently $\det[g(x_i-z_j)]_{i,j=1}^2\ge0$ whenever~$x_1<x_2$ and~$z_1<z_2$. If the off-diagonal product is positive, this follows by comparing increments of~$\log g$ over intervals of equal length. If the product vanishes, the inequality follows from nonnegativity.

Set~$x_i=\log u_i$ and~$y_i=\log t_i$. Expanding the determinant of the matrix of integrals in~\eqref{auto} and interchanging~$z_1,z_2$ on the region~$z_1>z_2$, we obtain
\begin{equation*}
 \int_{z_1<z_2}
 \det[g(x_i-z_j)]_{i,j=1}^2\,
 \det[g(y_i-z_j)]_{i,j=1}^2\,dz_1dz_2\ge0 .
\end{equation*}
Since~$g\in L^2$, each term in the expansion is absolutely integrable by Cauchy--Schwarz. Removing the positive row and column factors proves~\eqref{minor}. We multiply~\eqref{minor} by~$U(u_1)^q U(u_2)^q (u_1u_2)^{N-1}$ and integrate over~$0<u_1<R<u_2$. Division by~$Z(t_1)Z(t_2)$ gives
\begin{equation*}
 A_R(t_1)(1-A_R(t_2))\ge A_R(t_2)(1-A_R(t_1)),
\end{equation*}
so~$A_R(t_1)\ge A_R(t_2)$. Averaging over the interval to the left of~$s$ gives~$C_R(s)\ge A_R(s)$, and~\eqref{avgdiff} completes the proof.
\end{proof}

\subsection{The two radial operators}
Equip~$C_0((0,\infty))$ with the supremum norm. Its elements vanish at zero and at infinity. We consider two choices of~$A_R$, the Riesz quotient in~\eqref{trunc} and the indicator~$\ind_{(0,R)}$. In each case let~$C_R$ be the weighted mean in~\eqref{trunc}. Since~$0\le f_V A_R\le f_V$, the Newton potential of~$f_V A_R$ is finite and bounded by~$V$. The spherical Newton formula gives
\begin{equation}\label{B}
 \mathcal B_R(s)=\frac{[\Gamma*(f_V A_R)](s)}{V(s)}
 =\frac{\int_s^\infty t^{1-N}M_V(t)C_R(t)\,dt}
        {\int_s^\infty t^{1-N}M_V(t)\,dt}.
\end{equation}
Indeed, the mean value property and symmetry give
\begin{equation*}
 \int_{\mathbb S^{N-1}}\Gamma(se_1-u\omega)\,d\omega
 =\frac{\max(s,u)^{2-N}}{N-2}
 =\int_{\max(s,u)}^\infty t^{1-N}\,dt .
\end{equation*}
Since~$\int_0^t f_V(r)A_R(r)\,r^{N-1}\,dr=M_V(t)C_R(t)$, Tonelli's theorem gives~\eqref{B} for either choice of~$A_R$. For the Riesz quotient~$A_R$ in~\eqref{trunc} define
\begin{equation*}
 (\mathcal D_V X)(R)=\int_0^\infty X(s)(-\mathcal B_R'(s))\,ds\,.
\end{equation*}
We denote the operator obtained with~$A_R=\ind_{(0,R)}$ by~$\mathcal P_V$ and define~$\mathcal D_U,\mathcal P_U$ by interchanging the equations.

\begin{lemma}\label{compact}
The four operators are positive contractions on~$C_0((0,\infty))$. For~$y=U,V$, the image under~$\mathcal P_y$ of every nonzero nonnegative function in~$C_0((0,\infty))$ is strictly positive on~$(0,\infty)$. The same strict positivity holds for~$\mathcal D_V$ if~$\beta<2$ and for~$\mathcal D_U$ if~$\alpha<2$. If~$M_y(\infty)<\infty$, both~$\mathcal P_y$ and~$\mathcal D_y$ are compact.
\end{lemma}
\begin{proof}
For the indicator, $C_R(s)=M_V(\min(s,R))/M_V(s)$ is continuous and nonincreasing, with strict decrease on~$(R,\infty)$. For the Riesz quotient, continuity and monotonicity follow from Lemma~\ref{leftaverage} and its proof. Formula~\eqref{B} expresses~$\mathcal B_R(s)$ as the mean of~$C_R$ on~$[s,\infty)$ with a positive continuous weight. By the fundamental theorem of calculus, $\mathcal B_R\in C^1(0,\infty)$ and
\begin{equation}\label{density}
 0\le\mathcal B_R(s)\le C_R(s)\le1,\qquad
 -\mathcal B_R'(s)=\frac{s^{1-N}M_V(s)}{V(s)}
       \big(C_R(s)-\mathcal B_R(s)\big)\ge0.
\end{equation}
More explicitly, subtracting~\eqref{B} from~$C_R(s)$ gives the density of the operator in the form
\begin{equation*}
 -\mathcal B_R'(s)
 =\frac{s^{1-N}M_V(s)}{V(s)^2}
 \int_s^\infty t^{1-N}M_V(t)\big(C_R(s)-C_R(t)\big)\,dt\,.
\end{equation*}
The weight has integral~$V(s)<\infty$. The sign follows from the monotonicity of~$C_R$.

For the indicator the strict inequality~$C_R(t)<C_R(s)$ holds whenever~$t>\max\{s,R\}$. Hence~$-\mathcal B_R'(s)>0$ for every~$s>0$. For the Riesz quotient and~$0<\beta<2$ the difference under the integral is strictly positive for every~$t>s$. This gives strict positivity for~$\mathcal D_V$ when~$\beta<2$. The same argument gives strict positivity for~$\mathcal D_U$ when~$\alpha<2$.

By monotonicity the one-sided limits of~$\mathcal B_R$ exist and
\begin{equation}\label{rowmass}
 \int_0^\infty(-\mathcal B_R'(s))\,ds=\mathcal B_R(0)-\mathcal B_R(\infty)\le1.
\end{equation}
Thus each integral defines an order-preserving map of norm at most one. In the cases where the density is strictly positive, any nonzero nonnegative continuous input is positive on an interval and hence has strictly positive image.

To prove continuity of the images, suppose~$R_n\to R\in[0,\infty]$ and set~$A_0=0$, $A_\infty=1$. For fixed~$t>0$ the measure~$K_\beta(t,u)U(u)^q u^{N-1}\,du$ has mass~$Z(t)$ and no atoms. This remains true when~$K_\beta(t,t)=\infty$. Integrating~$\ind_{(0,R_n)}$ against this measure gives~$A_{R_n}(t)\to A_R(t)$ after division by~$Z(t)$. For the indicators, convergence holds almost everywhere, which suffices since~$dM_V$ has a density. Dominated convergence on~$(0,s)$ and then in~\eqref{B} gives convergence of~$C_{R_n}(s)$ and~$\mathcal B_{R_n}(s)$ for each~$s>0$. Both limits equal zero for~$R=0$ and one for~$R=\infty$. For~$X\in C_c^1(0,\infty)$ integration by parts gives
\begin{equation*}
 \int_0^\infty X(s)(-\mathcal B_R'(s))\,ds
 =\int_0^\infty \mathcal B_R(s)X'(s)\,ds.
\end{equation*}
The right side is continuous in $R$ and tends to zero at both ends, since $\int_0^\infty X'(s)\,ds=0$. For~$X\in C_0((0,\infty))$ choose~$X_j\in C_c^1(0,\infty)$ converging uniformly to~$X$. By~\eqref{rowmass} the error in either image is at most~$\|X-X_j\|_\infty$, uniformly for~$0<R<\infty$. Both operators therefore map~$C_0((0,\infty))$ into itself. Up to this point the total mass~$M_V(\infty)$ may be infinite.

Suppose now that~$M_V(\infty)<\infty$. For fixed~$R$, formula~\eqref{B} gives~$C_R(\infty)\le\mathcal B_R(s)\le C_R(s)$. Hence the two means have the same limit as~$s\to\infty$. In particular,
\begin{equation*}
 \mathcal B_R(\infty)=\frac{\int_0^\infty A_R\,dM_V}{M_V(\infty)},\qquad
 \mathcal B_R(0)=\frac{\int_0^\infty t^{1-N}M_V(t)C_R(t)\,dt}{V(0)}\,.
\end{equation*}
The first formula uses the finite measure~$dM_V$. In the second the dominating weight has integral~$V(0)$, by letting~$s\downarrow0$ in the Newton representation and using monotone convergence. Both expressions are continuous in $R$ on $[0,\infty]$ by dominated convergence. At $R=0$ both are zero, and at $R=\infty$ both are one.

We compactify the radius interval by~$R\mapsto R/(1+R)$ and extend~$-\mathcal B_R'$ by zero at~$R=0,\infty$. For~$R_n\to R$ in~$[0,\infty]$, formula~\eqref{density} gives pointwise convergence of the densities for every~$s>0$. Their integrals converge by~\eqref{rowmass} and the endpoint formulas above. Since the densities are nonnegative,
\begin{align*}
 \|\mathcal B_{R_n}'-\mathcal B_R'\|_1
 &=\|\mathcal B_{R_n}'\|_1+\|\mathcal B_R'\|_1
 -2\int_0^\infty\min\{-\mathcal B_{R_n}',-\mathcal B_R'\}\,ds
 \longrightarrow0\,.
\end{align*}
The minimum is dominated by~$-\mathcal B_R'\in L^1(ds)$. Hence the map~$R\mapsto-\mathcal B_R'$ is continuous from the compactified interval into~$L^1(ds)$, with value zero at both endpoints. In particular,
\begin{equation*}
 \sup_{\|X\|_\infty\le1}
 |(\mathcal D_V X)(R)-(\mathcal D_V X)(R')|
 \le\|\mathcal B_R'-\mathcal B_{R'}'\|_1 ,
\end{equation*}
and the same estimate holds for~$\mathcal P_V$ with the indicator in~\eqref{B}. Hence the images are equicontinuous on~$[0,\infty]$, uniformly bounded and zero at both endpoints. The Arzel\`a--Ascoli theorem gives compactness in~$C_0((0,\infty))$. In the equation for~$U$ we use~$M_U$ and~$U(0)$ in the endpoint formulas. The assumption~$M_U(\infty)<\infty$ enters only in the proof of compactness.
\end{proof}

At fixed~$R$, the two endpoint values of~$\mathcal B_R$ give the mass of~$-\mathcal B_R'$ by~\eqref{rowmass}. Compactness uses convergence of the entire density in~$L^1(ds)$ as~$R$ varies, including at~$R=\infty$. In Appendix~\ref{autoenergy} we use~\eqref{density} and determine~$\mathcal B_R(\infty)$ at fixed~$R$ directly from a localized energy identity.

\section{The radial kernel}\label{radialsec}

We return to the hypotheses of Theorem~\ref{main} and take the common center of the profiles as the origin. In particular, both interaction integrals are finite by Proposition~\ref{energy}.
\begin{Prop}\label{radial}
The radial kernel of~\eqref{lin} in~$L^t\times L^s$ is spanned by the infinitesimal dilation
\begin{equation*}
 (\Phi,\Psi)=(aU+rU',bV+rV')\,.
\end{equation*}
\end{Prop}

\begin{proof}
As in Lemma~\ref{mass}, we may interchange the two equations, together with the corresponding perturbations, so that~$a\le b$. We shall use~$M_V(\infty)<\infty$ only in proving compactness of a product of two operators.

Following Georgiev, Tarulli and Venkov~\cite[Section~3, (3.4) and (3.16)]{GTV}, we integrate the radial perturbation against weights determined by the solution. In the coupled system, four integrals~$F,G,H,J$ describe the variations of the profiles and their potentials. Integrating the two linearized sources against the opposite profiles gives two further functions~$X,Y$ to which we can apply the operators of Section~\ref{monosec}. We shall show that the dilation gives a strictly positive fixed point in these variables.

Let~$(\phi,\psi)$ be a radial solution of~\eqref{lin} in~$L^t\times L^s$. For~$R>0$ set
\begin{equation*}
 \begin{aligned}
 F(R)&=\int_0^R f_V\phi\,r^{N-1}\,dr,& G(R)&=\int_0^R f_U\psi\,r^{N-1}\,dr\,,\\
 H(R)&=\int_0^R V^p\eta\,r^{N-1}\,dr,& J(R)&=\int_0^R U^q\zeta\,r^{N-1}\,dr\,,\\
 X(R)&=\int_0^R V P\psi\,r^{N-1}\,dr,& Y(R)&=\int_0^R U Q\phi\,r^{N-1}\,dr\,.
 \end{aligned}
\end{equation*}
By~\eqref{lin} we have
\begin{equation}\label{XY}
 X=(p-1)G+H,\qquad Y=(q-1)F+J .
\end{equation}
By HLS, H\"older's inequality and~\eqref{bound}, all six integrals converge absolutely on~$(0,\infty)$. The resulting functions vanish at zero, are locally absolutely continuous and have derivatives in~$L^1(dR)$. To justify the changes of order below, we use the estimates
\begin{align*}
 \int_0^\infty f_V(\Gamma*|P\psi|)\,r^{N-1}\,dr
  &=\int_0^\infty V|P\psi|\,r^{N-1}\,dr<\infty,\\
 \int_0^\infty U^q[I_\beta*(U^{q-1}|\phi|)]\,r^{N-1}\,dr
  &=\int_0^\infty f_V|\phi|\,r^{N-1}\,dr<\infty
\end{align*}
and the corresponding estimates obtained by interchanging~$(U,q,\phi)$ with~$(V,p,\psi)$ and~$\beta$ with~$\alpha$. These identities follow from Tonelli's theorem in polar coordinates, since the same factor~$|\mathbb S^{N-1}|$ occurs on both sides. By~\eqref{inverse} and symmetry of the kernels,
\begin{align*}
 F(\infty)&=X(\infty),&G(\infty)&=Y(\infty),\\
 H(\infty)&=pG(\infty),&J(\infty)&=qF(\infty).
\end{align*}
Substitution into~\eqref{XY} gives~$F(\infty)=(2p-1)G(\infty)$ and~$G(\infty)=(2q-1)F(\infty)$. Since~$(2p-1)(2q-1)>1$, both limits vanish. Hence all six functions belong to~$C_0((0,\infty))$. In particular, we have used both linearized equations to eliminate the boundary terms at infinity in the integrations by parts below. The estimate~\eqref{rowmass} alone gives no such conclusion.

The radial operators express the first four primitives in terms of the last two through the identities
\begin{equation}\label{transp}
 F=\mathcal P_V X,\qquad J=q\mathcal D_V X,\qquad
 G=\mathcal P_U Y,\qquad H=p\mathcal D_U Y .
\end{equation}
For example, moving first the Riesz kernel and then the Newton kernel to the other factor, we obtain from~\eqref{trunc} and~\eqref{B}
\begin{align*}
 \frac{J(R)}q
 &=\int_0^\infty U^{q-1}\phi\,[I_\beta*(U^q\ind_{B_R})]\,r^{N-1}\,dr
 =\int_0^\infty f_V A_R\phi\,r^{N-1}\,dr\\
 &=\int_0^\infty [\Gamma*(f_V A_R)]P\psi\,r^{N-1}\,dr
 =\int_0^\infty \mathcal B_R(s)X'(s)\,ds
 =(\mathcal D_V X)(R).
\end{align*}
Since~$0\le A_R,\mathcal B_R\le1$, the preceding absolute estimates apply to both truncated integrals. For the last equality use~$X'(s)=s^{N-1}V(s)P\psi(s)$ almost everywhere and integrate by parts on~$[\delta,L]\subset(0,\infty)$. As~$\delta\downarrow0$ and~$L\uparrow\infty$, the boundary terms vanish because~$X\in C_0((0,\infty))$ and~$\mathcal B_R$ is bounded. Absolute convergence follows from~$X'\in L^1(ds)$ and~\eqref{rowmass}. Taking~$A_R=\ind_{(0,R)}$ in the Newton integral yields~$F=\mathcal P_V X$. Interchanging the equations, we transpose~$I_\alpha$ against~$V^p\ind_{B_R}$ and then~$\Gamma$ to obtain~$H=p\mathcal D_U Y$. The indicator alone gives~$G=\mathcal P_U Y$.

To see where the weighted comparison of Section~\ref{monosec} enters, recall that after the two changes of order of integration the coefficient of~$X'$ in the formula for~$J/q$ is
\begin{equation*}
 \mathcal B_R(s)=
 \frac{\big[\Gamma*\big(U^{q-1}[I_\beta*(U^q\ind_{B_R})]\big)\big](s)}
      {V(s)}\,.
\end{equation*}
After integration by parts the coefficient of~$X$ is~$-\mathcal B_R'$. By Lemma~\ref{leftaverage} and~\eqref{density} it is nonnegative even for~$0<\beta<2$, where the determinant comparison fails. The analogous assertion for the other Riesz order follows from the same weighted comparison in the first equation.

\smallskip
\noindent\emph{Positivity of the dilation integrals.}
We use a subscript~$*$ for the six primitives associated with~$(\Phi,\Psi)$. We first prove that~$H_*(R),J_*(R)>0$ for every~$R>0$. As in the symmetrization of the Hartree term by Guo, Niu, Tang and Wang~\cite[(2.21)--(2.22)]{GNTW}, we interchange the two points of integration. Here we take a symmetric difference in the dilation parameter before passing to the limit. In this way we avoid differentiating the singular kernel on the diagonal.

For the potential~$W=I_\alpha*V^p$ set
\begin{equation*}
 W_\tau(x)=e^{c_\alpha\tau}W(e^\tau x),\qquad
 D_\tau(x,y)=e^\tau|x|^2+e^{-\tau}|y|^2-2x\cdot y\,.
\end{equation*}
Factoring the dilation out of the squared distance gives~$W_\tau(x)=\int D_\tau(x,y)^{-c_\alpha}V(y)^p\,dy$. For each fixed~$\tau$, the integrals of both dilated potentials against~$V(x)^p$ on~$B_R$ are finite by local boundedness. Since~$D_\tau(x,y)=D_{-\tau}(y,x)$, the contributions from~$B_R\times B_R$ cancel. Thus
\begin{align*}
 &\int_{B_R} V(x)^p\frac{W_\tau(x)-W_{-\tau}(x)}{2\tau}\,dx\\
 &\qquad=\int_{B_R}\int_{B_R^c}V(x)^pV(y)^p
 \frac{D_\tau(x,y)^{-c_\alpha}-D_{-\tau}(x,y)^{-c_\alpha}}{2\tau}\,dy\,dx\,.
\end{align*}
For~$\tau>0$ the quotient on the right is nonnegative. Indeed, $|y|>|x|$ on the domain of integration and
\begin{equation*}
 D_{-\tau}(x,y)-D_\tau(x,y)
 =(e^\tau-e^{-\tau})(|y|^2-|x|^2)>0\,.
\end{equation*}
At each such pair of points the limit of the quotient is~$c_\alpha(|y|^2-|x|^2)|x-y|^{\alpha-N-2}$. On the left the difference quotient converges uniformly on~$\overline B_R$ to~$\eta_*$ by smoothness and~\eqref{potdil}. Applying Fatou's lemma as~$\tau\downarrow0$, we obtain
\begin{equation}\label{Hpositive}
 |\mathbb S^{N-1}| H_*(R)\ge c_\alpha\int_{B_R}\int_{B_R^c}
 \frac{(|y|^2-|x|^2)V(x)^pV(y)^p}{|x-y|^{N-\alpha+2}}\,dy\,dx>0\,.
\end{equation}
Restricting the integral to~$|x|<R/2$ and~$2R<|y|<3R$ already gives strict positivity. Using~$Z=I_\beta*U^q$ and~$Z_\tau(x)=e^{c_\beta\tau}Z(e^\tau x)$, we obtain~$J_*(R)>0$ in the same way. Neither argument requires local integrability of~$\nabla I_\alpha$ or~$\nabla I_\beta$ near the origin.

We next prove~$F_*+G_*>0$. In the definitions of~$F_*,G_*$ write~$r^{N-1}f_y=-(r^{N-1}y')'$ for~$y=U,V$. Integrating by parts gives
\begin{align*}
 F_*(r)+G_*(r)
 &=-r^{N-1}\big(\Phi V'+\Psi U'\big)
    +(a+b+2)\int_0^r t^{N-1}U'V'\,dt\\
 &\quad+\int_0^r t^N(U'V')'\,dt .
\end{align*}
Integrating the last term by parts, we obtain
\begin{align*}
 F_*(r)+G_*(r)
 &=-r^{N-1}(aUV'+bVU'+rU'V')\\
 &\quad +(a+b+2-N)\int_0^r t^{N-1}U'(t)V'(t)\,dt\,.
\end{align*}
The boundary terms at zero vanish since~$U',V'=O(r)$. Using~$a+b=N-2$ and the strict bounds on the logarithmic derivatives following~\eqref{newt}, we obtain
\begin{align*}
 \frac{N-2}{r^{N-1}}\big(F_*(r)+G_*(r)\big)
 &=a(-V')\big((N-2)U+rU'\big)\\
 &\quad+b(-U')\big((N-2)V+rV'\big)>0\,.
\end{align*}
The equations for~$\Phi$ and~$V$ give
\begin{equation*}
 -\big[r^{N-1}(V\Phi'-V'\Phi)\big]'=X_*'-F_*',\qquad
 -r^{N-1}(V\Phi'-V'\Phi)=X_*-F_*\,,
\end{equation*}
since the flux vanishes at zero. Dividing the second identity by~$r^{N-1}V^2$ gives the negative derivative of the quotient~$\Phi/V$ on the left. Using~$F_*'=r^{N-1}f_V\Phi$ and~$G_*'=r^{N-1}f_U\Psi$ in this identity and its counterpart for~$\Psi$, we obtain from~\eqref{XY}
\begin{equation}\label{wr}
 \begin{aligned}
 -\left(\frac{F_*'}{r^{N-1}f_V V}\right)'
 &=\frac{(p-1)G_*+H_*-F_*}{r^{N-1}V^2},\\
 -\left(\frac{G_*'}{r^{N-1}f_U U}\right)'
 &=\frac{(q-1)F_*+J_*-G_*}{r^{N-1}U^2}.
 \end{aligned}
\end{equation}
These identities exclude a nonpositive local minimum of either primitive at any~$r>0$. Indeed, if~$F_*$ has such a minimum, then~$G_*(r)>0$ since~$F_*+G_*>0$. At that point the left-hand side of the first equation in~\eqref{wr} equals~$-F_*''/(r^{N-1}f_V V)\le0$, whereas its right-hand side is strictly positive. The second equation excludes a nonpositive local minimum of~$G_*$ in the same way. This argument uses only identities at finite radii and the positivity of~$H_*,J_*$. We shall use it again in Appendix~\ref{autoenergy}.

Here~$F_*,G_*$ vanish both at zero and at infinity. Any negative value would therefore force a negative interior minimum. Once negative values are excluded, an interior zero would itself be a local minimum. Thus~$F_*,G_*>0$ and, by~\eqref{XY}, $X_*,Y_*>0$.

\smallskip
\noindent\emph{Simplicity.}
Combining~\eqref{XY} with~\eqref{transp} and eliminating~$Y$, we obtain
\begin{equation*}
 X=\mathcal T X,\qquad
 \mathcal T=\big[(p-1)\mathcal P_U+p\mathcal D_U\big]
            \big[(q-1)\mathcal P_V+q\mathcal D_V\big].
\end{equation*}
By Lemma~\ref{mass}, $M_V(\infty)<\infty$. Hence the right factor is compact on~$C_0((0,\infty))$ by Lemma~\ref{compact}. The left factor is bounded, so the product is compact even if~$M_U(\infty)$ is infinite. Since~$p-1,q-1>0$ and the Riesz contributions preserve order,
\begin{equation*}
 \mathcal T h\ \ge\ (p-1)(q-1)\mathcal P_U\mathcal P_V h>0
 \quad\text{on }(0,\infty)
 \quad\text{if }h\in C_0((0,\infty)),\ h\ge0,\ h\not\equiv0\,.
\end{equation*}
For the general theory of positive operators we refer to~\cite{Schaefer}. Here the positive cone in~$C_0((0,\infty))$ has empty interior. Indeed, given a nonnegative function, an arbitrarily small negative bump near either endpoint can make it negative there. We use compactness to reduce the comparison of fixed points to a nonempty compact interval~$K\subset(0,\infty)$ such that
\begin{equation}\label{tailnorm}
 \sup_{r\notin K}|(\mathcal T h)(r)|\le\tfrac12\|h\|_\infty
 \qquad (h\in C_0((0,\infty))).
\end{equation}
Indeed, cover the image of the closed unit ball by finitely many balls of radius $1/4$ in $C_0((0,\infty))$. Choose $K$ so that every center has absolute value at most $1/4$ outside $K$, and use homogeneity.

By Lemma~\ref{signed} and the preceding calculation, $\mathcal T X_*=X_*$ and~$X_*>0$. For any real fixed point~$X$ set
\begin{equation*}
 d=\max_{r\in K}\frac{X(r)}{X_*(r)},\qquad L=(X-dX_*)_+ .
\end{equation*}
Since~$\min_K X_*>0$, the maximum is finite and attained. The comparison allows~$d$ of either sign. Positivity of~$\mathcal T$ gives~$X-dX_*=\mathcal T(X-dX_*)\le\mathcal T L$ and~$\mathcal T L\ge0$, whence~$0\le L\le\mathcal T L$. As~$L=0$ on~$K$, estimate~\eqref{tailnorm} yields
\begin{equation*}
 \|L\|_\infty=\sup_{r\notin K}L(r)
 \le\sup_{r\notin K}(\mathcal T L)(r)\le\tfrac12\|L\|_\infty\,.
\end{equation*}
Hence~$dX_*-X$ is a nonnegative fixed point vanishing at a maximizer in~$K$. Strict positivity of~$\mathcal T$ forces~$X=dX_*$ without any estimate of the quotient at the endpoints.

By~\eqref{transp}, $F=dF_*$ and~$J=dJ_*$. Equation~\eqref{XY} now gives~$Y=dY_*$ and~\eqref{transp} gives~$G=dG_*$. Differentiating~$F,G$ almost everywhere and using~$f_V,f_U>0$ yields~$(\phi,\psi)=d(\Phi,\Psi)$. Conversely, the dilation belongs to the kernel by Lemma~\ref{signed}.
\end{proof}

\section{The nonradial modes}\label{angularsec}

We retain the hypotheses of Theorem~\ref{main}. Following Frank, Kim and Pistoia~\cite[Section~2.3]{FKP}, we compare each mode of positive degree with a translation. For~\eqref{lin} we need strict decrease in the degree of the spherical harmonic coefficients of the Newton kernel and of each of the two Riesz kernels. We prove this property for an arbitrary Riesz order.

For a real spherical harmonic of degree~$\ell$, let~$T_{\alpha,\ell}$ and~$T_{\beta,\ell}$ be the radial operators induced on its coefficient by convolution with~$I_\alpha$ and~$I_\beta$, respectively. We denote their kernels by~$K_{\alpha,\ell}$ and~$K_{\beta,\ell}$. In degree zero these are the kernels~$K_{\alpha,0}=K_\alpha$ and~$K_{\beta,0}=K_\beta$ of Section~\ref{monosec}. All radial kernels and pairings in this section are taken with respect to~$r^{N-1}\,dr$.

\begin{lemma}\label{angularorder}
For every~$0<\alpha<N$, the kernel~$K_{\alpha,\ell}$ is symmetric and satisfies~$0<K_{\alpha,\ell+1}(r,u)<K_{\alpha,\ell}(r,u)$ for~$r,u>0$ with~$r\ne u$. The kernel~$K_{\beta,\ell}$ has the same properties for every~$0<\beta<N$. The corresponding Newton kernel is
\begin{equation}\label{green}
 G_\ell(r,u)=\frac{\min(r,u)^\ell\max(r,u)^{2-N-\ell}}{2\ell+N-2}.
\end{equation}
\end{lemma}
\begin{proof}
We prove the assertion for~$I_\alpha$. Fix~$r,u>0$ with~$r\ne u$. Set~$d=(N-1)/2$ and~$D=r^2+u^2-2ruz$. Since~$D\ge(r-u)^2>0$ on~$[-1,1]$, the Funk--Hecke formula with surface measure on~$\mathbb S^{N-1}$ and integration by parts give
\begin{equation*}
 K_{\alpha,\ell}(r,u)=|\mathbb S^{N-2}|\frac{(c_\alpha)_\ell(ru)^\ell}{(d)_\ell}
 \int_{-1}^1 w_\ell(z)\,dz\,,\qquad
 w_\ell(z)=(1-z^2)^{d+\ell-1}D^{-c_\alpha-\ell}\,.
\end{equation*}
Indeed, for the zonal polynomial~$L_\ell$ normalized by~$L_\ell(1)=1$, Rodrigues' formula reads
\begin{equation*}
 (1-z^2)^{d-1}L_\ell(z)
 =\frac{(-1)^\ell}{2^\ell(d)_\ell}
   \frac{d^\ell}{dz^\ell}(1-z^2)^{d+\ell-1}.
\end{equation*}
In the Funk--Hecke integral, the factor multiplying~$(1-z^2)^{d-1}L_\ell(z)$ is~$|\mathbb S^{N-2}|D^{-c_\alpha}$. Integrating by parts~$\ell$ times gives the stated coefficient since~$\partial_z^\ell D^{-c_\alpha}=(2ru)^\ell(c_\alpha)_\ell D^{-c_\alpha-\ell}$. All boundary terms vanish since~$(1-z^2)^{d+\ell-1}$ and its derivatives of order less than~$\ell$ vanish at both endpoints for~$\ell\ge1$. The representation shows that~$K_{\alpha,\ell}$ is symmetric and strictly positive. To compare successive degrees, we use the identity
\begin{equation*}
 0=\int_{-1}^1\frac{d}{dz}\big[(1-z^2)^{d+\ell}D^{-c_\alpha-\ell}\big]dz
 =2\int_{-1}^1\big[(c_\alpha+\ell)ru\,w_{\ell+1}-(d+\ell)z w_\ell\big]dz .
\end{equation*}
In the formula for~$K_{\alpha,\ell}$ the factor in front of the integral is multiplied by~$(c_\alpha+\ell)ru/(d+\ell)$ when we increase~$\ell$ by one. Hence
\begin{equation*}
 K_{\alpha,\ell+1}(r,u)=|\mathbb S^{N-2}|\frac{(c_\alpha)_\ell(ru)^\ell}{(d)_\ell}
 \int_{-1}^1 z w_\ell(z)\,dz<K_{\alpha,\ell}(r,u)\,.
\end{equation*}
Indeed, the integral with~$z w_\ell$ is positive by the representation for~$K_{\alpha,\ell+1}$, and the strict upper bound follows from~$(1-z)w_\ell(z)>0$ on~$(-1,1)$. Replacing~$\alpha$ by~$\beta$ gives the assertion for~$I_\beta$.

For the Newton potential, the radial equation in degree~$\ell$ has the homogeneous solutions~$r^\ell$ and~$r^{2-N-\ell}$. For fixed~$u>0$, regularity at zero, decay at infinity and continuity at~$r=u$ determine the Green function up to a factor. Integrating the radial equation across~$u$ fixes this factor by
\begin{equation*}
 \big[r^{N-1}\partial_r G_\ell(r,u)\big]_{r=u^-}^{r=u^+}=-1 .
\end{equation*}
This gives~\eqref{green}, first for smooth data supported in an annulus. In particular, our normalization of~$I_2$ gives~$K_{2,\ell}=(N-2)|\mathbb S^{N-1}|G_\ell$.
\end{proof}

\begin{Prop}\label{angular}
For solutions of~\eqref{lin} in~$L^t\times L^s$, the modes of degree one are precisely the infinitesimal simultaneous translations. All components of degree~$\ell\ge2$ vanish.
\end{Prop}
\begin{proof}
Fix a real normalized spherical harmonic of degree~$\ell\ge1$, and let~$h,k$ be the corresponding coefficients of~$\phi,\psi$. We also write~$G_\ell$ for the operator with kernel~\eqref{green}. Define
\begin{align*}
 P_\ell k&=(p-1)WV^{p-2}k+pV^{p-1}T_{\alpha,\ell}(V^{p-1}k),\\
 Q_\ell h&=(q-1)ZU^{q-2}h+qU^{q-1}T_{\beta,\ell}(U^{q-1}h).
\end{align*}
By Lemma~\ref{angularorder} and Tonelli's theorem both operators have symmetric pairings on nonnegative functions. Projecting~\eqref{inverse} onto the chosen harmonic gives
\begin{equation}\label{project}
 h=G_\ell P_\ell k,\qquad k=G_\ell Q_\ell h .
\end{equation}
To justify~\eqref{project}, first apply H\"older's inequality on the sphere to obtain~$h\in L^t((0,\infty),r^{N-1}\,dr)$ and~$k\in L^s((0,\infty),r^{N-1}\,dr)$. By HLS the absolute potentials satisfy
\begin{equation*}
 I_\alpha*(V^{p-1}|\psi|)\in L^{N/c_\alpha},\qquad
 I_\beta*(U^{q-1}|\phi|)\in L^{N/c_\beta}.
\end{equation*}
Both are locally integrable. The outer potentials~$\Gamma*P(|\psi|)$ and~$\Gamma*Q(|\phi|)$ belong to~$L^1_{\rm loc}$ by~\eqref{bound} and Lemma~\ref{signed}. Polar integration shows that each majorant has finite spherical integral at almost every radius. Since the harmonic is bounded, Fubini's theorem and the Funk--Hecke formula apply at these radii, first to the inner potentials and then to~\eqref{inverse}.

Indeed, in each integral we may first restrict the integration to radii differing by more than~$\varepsilon$. The absolute potentials estimated above dominate the corresponding truncations, so we may pass to the limit by dominated convergence. Even when~$\min\{\alpha,\beta\}\le1$, the diagonal has measure zero in the radial integration. Moreover, $0<K_{\alpha,\ell}\le K_\alpha$ and~$0<K_{\beta,\ell}\le K_\beta$ off the diagonal, so the projected integrals with absolute values are finite at almost every radius.

The functions~$f=-U'$ and~$g=-V'$ are strictly positive on~$(0,\infty)$ by~\eqref{newt}. Projecting the equations for a translation onto the corresponding coordinate function on the sphere, we obtain
\begin{equation}\label{translate}
 f=G_1P_1g,\qquad g=G_1Q_1f .
\end{equation}
Using~$f\le CU$ and~$0<K_{\beta,1}\le K_\beta$ gives~$0<Q_1f\le Cf_V$. Likewise, $g\le CV$ and~$0<K_{\alpha,1}\le K_\alpha$ give~$0<P_1g\le Cf_U$. Since~$f_V\in L^{t'}$ and~$f_U\in L^{s'}$, the pairings~$\langle |h|,Q_1f\rangle$ and~$\langle |k|,P_1g\rangle$ are finite. Combining Lemma~\ref{angularorder} with~\eqref{project},~\eqref{translate} and Tonelli's theorem, we obtain
\begin{align*}
 \langle |h|,Q_1f\rangle
 &\le \langle G_\ell P_\ell|k|,Q_1f\rangle
 \le \langle G_1P_1|k|,Q_1f\rangle
 =\langle |k|,P_1g\rangle\\
 &\le \langle G_\ell Q_\ell|h|,P_1g\rangle
 \le \langle G_1Q_1|h|,P_1g\rangle
 =\langle |h|,Q_1f\rangle .
\end{align*}
For the first equality we transpose~$G_1$ and then~$P_1$, using~$G_1Q_1f=g$. For the last equality we transpose~$G_1$ and then~$Q_1$, using~$G_1P_1g=f$. More explicitly,
\begin{align*}
 \langle G_1P_1|k|,Q_1f\rangle
 &=\langle P_1|k|,G_1Q_1f\rangle
 =\langle P_1|k|,g\rangle=\langle |k|,P_1g\rangle,\\
 \langle G_1Q_1|h|,P_1g\rangle
 &=\langle Q_1|h|,G_1P_1g\rangle
 =\langle Q_1|h|,f\rangle=\langle |h|,Q_1f\rangle\,.
\end{align*}
All the integrands in these changes of order are nonnegative. The two endpoints of the chain agree and are finite, so equality holds throughout.

If~$\ell\ge2$ and~$k\ne0$, then~$P_\ell|k|\ge(p-1)WV^{p-2}|k|$ is positive on a set of positive measure. Since~$G_1-G_\ell>0$ and~$Q_1f>0$, we would have
\begin{equation*}
 \langle G_\ell P_\ell|k|,Q_1f\rangle
 <\langle G_1P_\ell|k|,Q_1f\rangle
 \le\langle G_1P_1|k|,Q_1f\rangle\,,
\end{equation*}
a contradiction. Hence~$k=0$ and~\eqref{project} gives~$h=0$.

For~$\ell=1$, the nonnegative difference~$G_1P_1|k|-|h|$ pairs to zero with~$Q_1f>0$, so~$|G_1P_1k|=G_1P_1|k|$ almost everywhere. If~$k$ changed sign, its positive and negative parts would both have finite, strictly positive images almost everywhere under~$G_1P_1$, by positivity of the local multiplier and of~$G_1$. Indeed, wherever these images are finite, the difference between their sum and the absolute value of their difference is
\begin{equation*}
 2\min\{G_1P_1(k_+),G_1P_1(k_-)\}>0\,,
\end{equation*}
contradicting equality in the triangle inequality. By~\eqref{project}, the two components of every nonzero pair thus have the same strict sign almost everywhere.

We now subtract~$\big(\langle h,Q_1f\rangle/\langle f,Q_1f\rangle\big)(f,g)$ from~$(h,k)$. The denominator is positive and finite since~$0<f\le CU$ and~$0<Q_1f\le Cf_V$. The difference still solves~\eqref{project}, and its first component pairs to zero with~$Q_1f>0$. The sign property forces the difference to vanish. Since the coordinate functions on the sphere span the first harmonics, this gives precisely the infinitesimal translations.
\end{proof}

\begin{proof}[Proof of Theorem~\ref{main}]
By Proposition~\ref{energy} and Lemmas~\ref{reg}--\ref{symmetry}, the four profiles are smooth and, with the origin chosen as in the statement, strictly decreasing in~$|x|$. Let~$(\phi,\psi)\in L^t\times L^s$ solve~\eqref{lin}. By Jensen's inequality, spherical averaging is bounded on both~$L^t$ and~$L^s$. Since the coefficients are radial, the projection argument for~\eqref{project} with the constant harmonic gives~\eqref{inverse} for the spherical averages. Applying~$-\Delta$ in distributions as in Lemma~\ref{signed} shows that the averages solve~\eqref{lin} on all of~$\R^N$, including the origin. By Proposition~\ref{radial} they form a multiple of the dilation mode.

Subtract this multiple and the translations given by Proposition~\ref{angular}. Since a basis of spherical harmonics is countable, we may choose a single exceptional set of radii of measure zero outside which all coefficients of both remainders vanish. On each such sphere where the remainders are integrable, they define finite signed measures that annihilate the spherical polynomials. Restrictions of polynomials to the sphere are finite sums of spherical harmonics and are uniformly dense in~$C(\mathbb S^{N-1})$. Hence both measures vanish. Thus~$L^1$ integrability on almost every sphere suffices. By polar integration both remainders vanish almost everywhere in~$\R^N$.

The dilation mode is nonzero at the origin, where all translation modes vanish, and the translations are linearly independent since~$U'<0$ on~$(0,\infty)$. Finally, Lemma~\ref{signed} places all~$N+1$ modes in~\eqref{space}, and the Sobolev embeddings give the reverse inclusion of kernels.
\end{proof}

\section{Weak solutions vanishing at infinity}\label{weaksec}

For the local system, Frank, Kim and Pistoia~\cite[Lemma~2 and Corollary~3]{FKP} used decay of the ground state to place a decaying perturbation in the energy space. Here it suffices to assume decay in absolute mean as in~\eqref{absmean}. The decay of one of the two Newton sources suffices to obtain the representation of the corresponding perturbation. Transposing the Newton kernel then gives the estimate needed for the other equation. Finally, we compare the perturbations with the profiles outside a large ball.

\begin{proof}[Proof of Corollary~\ref{vanish}]
Let~$(U,V)$ be as in Theorem~\ref{main}, and suppose that~$(\phi,\psi)$ solves~\eqref{lin} in the weak sense of Section~\ref{intro} and satisfies~\eqref{absmean}. We may interchange~$(U,q,\beta,Z,a,t,\phi)$ and~$(V,p,\alpha,W,b,s,\psi)$ to arrange that~$a\le b$. Since the weak formulation involves truncations about the origin, we keep their center fixed throughout the proof. By~\eqref{newtonUV} and Lemma~\ref{reg}, all four profiles are smooth and strictly positive. Restricting each potential to its source in~$B_1$ gives
\begin{equation*}
 \begin{gathered}
 U,V\ge C^{-1}(1+|x|)^{2-N},\\
 W\ge C^{-1}(1+|x|)^{\alpha-N},\qquad Z\ge C^{-1}(1+|x|)^{\beta-N}.
 \end{gathered}
\end{equation*}

\smallskip
\noindent\emph{Weighted integrability.}
For a nonnegative measurable function~$h$, we interpret~$P(h)$ and~$Q(h)$ in~$[0,\infty]$. Tonelli's theorem gives
\begin{equation}\label{weakweights}
 \int UQ(h)=(2q-1)\int f_V h,\qquad
 \int VP(h)=(2p-1)\int f_U h.
\end{equation}
Indeed, the nonlocal part of the first integral is
\begin{equation*}
 q\int U^q[I_\beta*(U^{q-1}h)]
 =q\int (I_\beta*U^q)U^{q-1}h=q\int f_V h.
\end{equation*}
The multiplication term contributes~$(q-1)\int f_Vh$. Replacing~$(U,q,\beta,Z)$ by~$(V,p,\alpha,W)$ gives the second identity. For signed inputs we have~$|Qh|\le Q(|h|)$ and~$|Ph|\le P(|h|)$ wherever the majorants are finite.

By~\eqref{absmean} and local integrability, $\int_{B_R}|\phi|\le CR^N$ for~$R\ge1$. With~$\sigma>0$ from Lemma~\ref{mass},
\begin{equation*}
 \int_{2^j\le |x|<2^{j+1}} f_V|\phi|
 \le C2^{-j(N+\sigma)}\int_{B_{2^{j+1}}}|\phi|
 \le C2^{-j\sigma}\qquad(j\ge0).
\end{equation*}
Since~$\sigma>0$, summation over the annuli and local integrability give~$\int f_V|\phi|<\infty$. Hence~$\int UQ(|\phi|)<\infty$ by~\eqref{weakweights}. Since~$U$ is bounded away from zero on compact sets, $Q(|\phi|)\in L^1_{\rm loc}$. In particular, the integral defining~$\zeta$ converges absolutely almost everywhere. Moreover,
\begin{equation*}
 \int U\big|Q\phi-Q(\ind_{B_R}\phi)\big|
 \le (2q-1)\int_{B_R^c} f_V|\phi|\longrightarrow0.
\end{equation*}
The positive lower bound for~$U$ on each compact set gives convergence of the truncated sources in~$L^1_{\rm loc}$. By the definition of weak solution the second equation therefore reads~$-\Delta\psi=Q\phi$ in distributions.

\smallskip
\noindent\emph{Newton representations.}
At this stage we have no global Lebesgue bounds on the perturbations. We give the details of the argument in Lemma~\ref{signed} under the weighted integrability condition just obtained. Suppose that~$\int(1+|y|)^{2-N}|D(y)|\,dy<\infty$. For~$R\ge1$,
\begin{equation}\label{weakmeans}
 \frac1{|B_R|}\int_{B_R}(\Gamma*|D|)(x)\,dx
 \le C\int_{\R^N}(R+|y|)^{2-N}|D(y)|\,dy\longrightarrow0.
\end{equation}
For~$|y|\le2R$ the integral of~$\Gamma(x-y)$ over~$B_R$ is at most~$\int_{B_{3R}}\Gamma=CR^2$. For~$|y|>2R$ we have~$|x-y|\ge |y|/2$ on~$B_R$. Dividing by~$|B_R|$ and using Tonelli's theorem gives the bound in~\eqref{weakmeans}. Dominated convergence applies since~$N>2$ and~$R\ge1$.

In particular, $\Gamma*|D|\in L^1_{\rm loc}$. For~$\xi\in C_c^\infty(\R^N)$, the integral of~$(\Gamma*|D|)|\Delta\xi|$ is finite. Fubini's theorem and the fundamental solution identity give
\begin{equation*}
 \int (\Gamma*D)(-\Delta\xi)=\int D\xi.
\end{equation*}
If~$-\Delta u=D$ and the averages of~$|u|$ on~$B_R$ tend to zero, Weyl's lemma gives a harmonic representative~$H$ of~$u-\Gamma*D$. For any fixed~$x$ and~$R>|x|$,
\begin{equation*}
 |H(x)|\le \frac1{|B_R|}\int_{B_R(x)}|H|
 \le \frac{2^N}{|B_{2R}|}\int_{B_{2R}}\big(|u|+\Gamma*|D|\big)
 \longrightarrow0.
\end{equation*}
Thus~$u=\Gamma*D$ almost everywhere.

By the lower bound on~$U$, the estimate~$\int UQ(|\phi|)<\infty$ and~\eqref{absmean}, we may take~$D=Q\phi$ and~$u=\psi$. Thus~$\psi=\Gamma*(Q\phi)$. To obtain the corresponding estimate for the first equation, we write
\begin{equation}\label{weaktransfer}
 \int f_U|\psi|
 \le\int f_U[\Gamma*Q(|\phi|)]
 =\int UQ(|\phi|)
 =(2q-1)\int f_V|\phi|<\infty.
\end{equation}
For the first equality we used~$\Gamma*f_U=U$ and Tonelli's theorem. In particular, we do not need to assume that~$f_U\in L^1$. Applying~\eqref{weakweights} once more, we obtain
\begin{equation*}
 \int VP(|\psi|)<\infty,\qquad
 \int V\big|P\psi-P(\ind_{B_R}\psi)\big|
 \le (2p-1)\int_{B_R^c} f_U|\psi|\longrightarrow0.
\end{equation*}
Thus~$\eta$ is absolutely convergent almost everywhere and~$-\Delta\phi=P\psi$ in distributions. Using the lower bound on~$V$ and~\eqref{absmean} gives~$\phi=\Gamma*(P\psi)$. Both identities in~\eqref{inverse} hold with absolute convergence almost everywhere. The two Riesz integrals are now independent of the center used for truncation.

\smallskip
\noindent\emph{Local boundedness.}
The estimates above imply
\begin{align*}
 &\int (1+|y|)^{2-N}\big(P(|\psi|)+Q(|\phi|)\big)(y)\,dy<\infty,\\
 &\int\big[(1+|y|)^{\alpha-N}V^{p-1}|\psi|
       +(1+|y|)^{\beta-N}U^{q-1}|\phi|\big]\,dy<\infty.
\end{align*}
For the second integral we used the lower bounds on~$W,Z$ and~\eqref{weaktransfer}. Since~$|x-y|\ge |y|/2$ for~$x\in B_R$ and~$y\notin B_{2R}$, these two estimates give uniform bounds on the exterior parts of all four convolutions.

Fix~$R\ge1$ and suppose that~$\phi,\psi\in L^r(B_{4R})$, $1\le r\le N$. All coefficients in~\eqref{lin} are bounded on~$\overline B_{4R}$. In particular, when~$1<p<2$,
\begin{equation*}
 \sup_{B_{4R}} WV^{p-2}
 \le \frac{\sup_{B_{4R}}W}{(\min_{\overline B_{4R}} V)^{2-p}},
\end{equation*}
and when~$1<q<2$ the corresponding bound for~$ZU^{q-2}$ is~$(\sup_{B_{4R}} Z)/(\min_{\overline B_{4R}}U)^{2-q}$. These bounds are local and may depend on~$R$.

For~$x\in B_{2R}$ and~$y\in B_{4R}$ each Riesz kernel can be restricted to~$B_{6R}$. Since
\begin{equation*}
 \|I_\alpha\ind_{B_{6R}}\|_1=|\mathbb S^{N-1}|\frac{(6R)^\alpha}{\alpha},\qquad
 \|I_\beta\ind_{B_{6R}}\|_1=|\mathbb S^{N-1}|\frac{(6R)^\beta}{\beta},
\end{equation*}
Young's inequality and the exterior bounds give~$P(|\psi|),Q(|\phi|)\in L^r(B_{2R})$. This uses only~$\alpha,\beta>0$ at the kernel singularity. For~$x\in B_R$ and~$y\in B_{2R}$ we use~$\Gamma\ind_{B_{3R}}\in L^{N/(N-1)}$, since~$(N-2)N/(N-1)<N$. Young's inequality in~\eqref{inverse} gives
\begin{equation*}
 \phi,\psi\in L^u(B_R),\qquad
 \frac1u=\frac1r-\frac1N.
\end{equation*}
At~$r=N$ we use H\"older's inequality with the conjugate exponents~$N$ and~$N/(N-1)$, which gives~$u=\infty$. Starting with~$L^1(B_{4^N R})$, we obtain after~$i$ steps the reciprocal exponent~$1-i/N$ on~$B_{4^{N-i}R}$. Thus after~$N$ steps both perturbations are bounded on~$B_R$. The Riesz estimate with~$r=\infty$ then gives~$P(|\psi|),Q(|\phi|)\in L^\infty_{\rm loc}$.

\smallskip
\noindent\emph{Comparison with the profiles.}
Set~$\chi_L=\ind_{B_L^c}$. Taking~$E=B_L^c$ and~$R=L$ in~\eqref{small} gives
\begin{equation*}
 \varepsilon_L=\sup_x\frac{[\Gamma*(\chi_L f_V)](x)}{V(x)}
 \le CL^{-\sigma}\quad(L\ge2).
\end{equation*}
First choose~$L$ so large that~$\theta=(2p-1)(2q-1)\varepsilon_L<1$. Then fix~$C_L>0$ such that almost everywhere on~$B_L$,
\begin{equation*}
 |\phi|\le C_LU,\qquad Q(|\phi|)\le C_L f_V.
\end{equation*}
Such a constant exists by local boundedness and the positive minima of~$U,f_V$ on~$\overline B_L$. Take~$M=(2p-1)C_L/(1-\theta)\ge C_L$ and set~$w=(|\phi|-MU)_+$. We have~$w=0$ on~$B_L$ and~$\int f_Vw\le\int f_V|\phi|<\infty$.

The global inequality~$|\phi|\le MU+w$ and~$Q(U)=(2q-1)f_V$ give
\begin{equation*}
 Q(|\phi|)\le C_L\ind_{B_L}f_V+(2q-1)M\chi_L f_V+\chi_L Q(w).
\end{equation*}
In the last term we have restricted the source to the exterior only after applying~$Q$. Indeed, the estimate on~$B_L$ already takes account of the contribution to the Riesz integral from outside~$B_L$. Omitting the cutoff in the last term by positivity and using~$\Gamma*f_V=V$, we obtain
\begin{equation*}
 |\psi|\le\Gamma*Q(|\phi|)
 \le \big(C_L+(2q-1)M\varepsilon_L\big)V+\Gamma*Q(w).
\end{equation*}
To justify the next comparison, use~\eqref{weakweights} and Tonelli's theorem to obtain
\begin{align*}
 \int VP\big(\Gamma*Q(w)\big)
 &=(2p-1)\int f_U[\Gamma*Q(w)]\\
 &=(2p-1)\int UQ(w)
 =(2p-1)(2q-1)\int f_Vw<\infty.
\end{align*}
In particular the Newton potential of~$P(\Gamma*Q(w))$ is finite almost everywhere by~\eqref{weakmeans} and the lower bound on~$V$.

Using~$P(V)=(2p-1)f_U$ and~$\Gamma*f_U=U$ in the first equation of~\eqref{inverse}, we find
\begin{equation*}
 |\phi|\le \big((2p-1)C_L+\theta M\big)U+\Gamma*P\big(\Gamma*Q(w)\big).
\end{equation*}
The choice of~$M$ gives
\begin{equation*}
 (2p-1)C_L+\theta M=(1-\theta)M+\theta M=M\,.
\end{equation*}
Since~$w=0$ on~$B_L$, taking positive parts gives
\begin{equation*}
 0\le w\le\chi_L\big[\Gamma*P\big(\Gamma*Q(w)\big)\big].
\end{equation*}
To use the smallness of the exterior potential once more, we multiply by~$f_V$ and transpose the outer Newton kernel. It follows that
\begin{align*}
 \int f_Vw
 &\le\int [\Gamma*(\chi_L f_V)]P\big(\Gamma*Q(w)\big)\\
 &\le\varepsilon_L\int VP\big(\Gamma*Q(w)\big)
 =\theta\int f_Vw.
\end{align*}
Since~$f_V>0$, the finiteness of this integral and~$\theta<1$ force~$w=0$ almost everywhere. Hence
\begin{equation*}
 |\phi|\le MU,\qquad |\psi|\le M\Gamma*Q(U)=(2q-1)MV.
\end{equation*}

By Proposition~\ref{energy}, $(U,V)\in L^t\times L^s$. The comparison just proved therefore gives~$(\phi,\psi)\in L^t\times L^s$. Theorem~\ref{main} identifies the pair as an element of~\eqref{modes} and gives membership in~\eqref{space}. Conversely, Lemma~\ref{signed} gives the two linearized equations for every mode. The estimates following~\eqref{newt} bound each component in absolute value by a multiple of the corresponding profile. Thus both Riesz variations converge absolutely, and both components vanish uniformly at infinity by Lemma~\ref{reg}. Splitting the integral into a fixed ball and its complement gives~\eqref{absmean} as well.
\end{proof}

\appendix
\section{Finite energy of radial classical solutions}\label{autoenergy}

In this appendix we assume only that one of the components is radial. We derive the Newton representations directly and verify the hypotheses of the weighted comparison in Section~\ref{monosec}. In particular, the proof does not use the symmetry of finite-energy solutions.

\begin{lemma}\label{renergy}
Let~$N\ge3$, $0<\alpha,\beta<N$ and let~$p,q>1$ satisfy~\eqref{crit}. Suppose that~$(U,V)$ is a positive~$C^2$ solution of~\eqref{sys} in~$\R^N$ and that both potentials are finite everywhere. If either component is radial about some point, then both interaction integrals in~\eqref{one} are finite.
\end{lemma}

\noindent\emph{Proof of Lemma~\ref{renergy}.} Suppose, by contradiction, that one of the interaction integrals is infinite. We shall see that the two energies on concentric balls differ by a bounded quantity. We take the first of these energies, denoted by~$E_U$, as a coordinate on the half-line. It increases from zero to infinity. We add the missing mass of each radial kernel at zero and normalize the product. The resulting probability kernel preserves the energy coordinate in the mean.

We shall test this kernel on the positive part of a quadratic polynomial in the energy. A uniform bound on the second moment of the increments gives the required estimate in the interior of a long interval. Near its endpoints we use lower bounds for the kernel on two shorter intervals. In this way we obtain a compactly supported function~$h\ge0$ such that~$\mathcal T h>h$ wherever~$h>0$, contradicting comparison with the dilation mode.

\subsection{Scale bounds}
Interchanging~$(U,q,\beta,Z,a)$ and~$(V,p,\alpha,W,b)$ if necessary, we may assume that~$U$ is radial. Translate its center to the origin. By rotational invariance of the Riesz kernel, the source~$ZU^{q-1}$ is radial. Hence~$V$ and its spherical average~$\overline V$ have the same Laplacian. The radial superharmonic function~$\overline V$ is bounded above by~$V(0)$. Thus~$V-\overline V$ is harmonic on~$\R^N$, bounded below by~$-V(0)$ and zero at the origin. Liouville's theorem gives~$V=\overline V$.

For~$y=U,V$, the radial equation gives~$-r^{N-1}y'(r)=M_y(r)>0$ for~$r>0$, with~$M_y$ as in~\eqref{newt}. Each component decreases to zero, since a positive limit would make the corresponding Riesz potential infinite. Integrating from~$r$ to infinity, we find
\begin{equation*}
 y(r)=\int_r^\infty t^{1-N}M_y(t)\,dt
 =\int_0^\infty\left(\int_{\max\{r,s\}}^\infty t^{1-N}\,dt\right)
             s^{N-1}f_y(s)\,ds
\end{equation*}
by Tonelli's theorem. Splitting the last integral at~$s=r$ and using the radial equation, we obtain
\begin{equation}\label{a-newton}
 (N-2)y(r)=r^{2-N}M_y(r)+\int_r^\infty t f_y(t)\,dt,\qquad
 (N-2)y(r)+ry'(r)=\int_r^\infty t f_y(t)\,dt>0\,.
\end{equation}
In particular, $0<-ry'<(N-2)y$ and the spherical Newton formula gives~$y=\Gamma*f_y$. The tail integral in~\eqref{a-newton} is finite even if~$M_y(\infty)=\infty$. The layer-cake representation shows that~$W,Z$ are radially nonincreasing, since the volume of intersection of two balls is nonincreasing in the distance between their centers.

To bound the rescaled profiles we follow Guo, Niu, Tang and Wang~\cite[proof of Corollary~2.1, (2.13)--(2.15)]{GNTW} and estimate both potentials from below on the same ball. By radial monotonicity, $W(x)\ge (2r)^{\alpha-N}|B_r|V(r)^p$ for~$x\in B_r$. Restricting the Newton integral for~$U(r)$ to~$B_r$, we may bound the Newton kernel from below by~$C^{-1}r^{2-N}$ and the remaining factor of the source by~$V(r)^{p-1}$. Applying the same argument to the other equation, we find
\begin{equation*}
 U(r)\ge C^{-1}r^{2+\alpha}V(r)^{2p-1},\qquad
 V(r)\ge C^{-1}r^{2+\beta}U(r)^{2q-1}.
\end{equation*}
Since~$(2p-1)b-a=2+\alpha$ and~$(2q-1)a-b=2+\beta$, we obtain
\begin{equation*}
 r^aU(r)\ge C^{-1}(r^bV(r))^{2p-1},\qquad
 r^bV(r)\ge C^{-1}(r^aU(r))^{2q-1}\,.
\end{equation*}
Substituting the second inequality into the first gives~$(r^aU(r))^{(2p-1)(2q-1)-1}\le C$. Since the exponent is positive, $r^aU(r)$ is bounded, and the same argument gives a bound for~$r^bV(r)$. Using~$pb=N-c_\alpha$ and~$qa=N-c_\beta$, we obtain
\begin{equation*}
 V(x)^p\le C|x|^{-N+c_\alpha},\qquad U(x)^q\le C|x|^{-N+c_\beta}\,.
\end{equation*}
By rotation and scaling, using~$c_\beta=(N-\beta)/2$, we have
\begin{equation*}
 (I_\beta*|\cdot|^{-N+c_\beta})(x)
 =|x|^{-c_\beta}\int_{\R^N}\frac{|y|^{-N+c_\beta}}{|e_1-y|^{N-\beta}}\,dy\qquad(x\ne0).
\end{equation*}
The singularities at zero and~$e_1$ have orders~$N-c_\beta<N$ and~$N-\beta<N$, respectively. At infinity the integrand is~$O(|y|^{-N-c_\beta})$. The bound on~$U^q$ therefore gives~$Z(x)\le C|x|^{-c_\beta}$. Replacing~$\beta$ by~$\alpha$ and using the bound on~$V^p$ gives~$W(x)\le C|x|^{-c_\alpha}$.

The cutoff argument in the proof of Lemma~\ref{reg} now gives local smoothness. On a fixed ball we transfer derivatives to the cutoff times the source in the local part of each Riesz potential. In the remaining integrals the derivatives in~$x$ of~$I_\alpha(x-y)V(y)^p$ and~$I_\beta(x-y)U(y)^q$ are~$O(|y|^{-N-c_\alpha})$ and~$O(|y|^{-N-c_\beta})$, respectively, as~$|y|\to\infty$, uniformly for~$x$ in the ball. The positive minima of~$U,V$ on compact sets allow us to iterate this argument and the interior Schauder estimates.

We have verified all the hypotheses at the beginning of Section~\ref{monosec}. In particular, \eqref{density} is available. We shall make no use of the compactness assertion of Lemma~\ref{compact}.

Set~$r=e^\tau$ and write
\begin{equation*}
 u(\tau)=r^aU(r),\qquad v(\tau)=r^bV(r),\qquad
 w(\tau)=r^{c_\alpha}W(r),\qquad z(\tau)=r^{c_\beta}Z(r).
\end{equation*}
All four functions are bounded, and~\eqref{a-newton} gives~$|u'|\le Cu$ and~$|v'|\le Cv$. In the logarithmic variable the integral representations become convolutions on~$\R$,
\begin{equation}\label{logrows}
 \begin{aligned}
 w&=k_\alpha*v^p,& z&=k_\beta*u^q,\\
 u&=g_{a,b}*(wv^{p-1}),&v&=g_{b,a}*(zu^{q-1}),
 \end{aligned}
\end{equation}
where
\begin{equation*}
 \begin{gathered}
 k_\alpha(\tau)=\int_{\mathbb S^{N-1}}(2\cosh\tau-2\omega_1)^{-c_\alpha}\,d\omega,\qquad
 k_\beta(\tau)=\int_{\mathbb S^{N-1}}(2\cosh\tau-2\omega_1)^{-c_\beta}\,d\omega,\\[3pt]
 g_{a,b}(\tau)=\frac1{N-2}
 \begin{cases}
 e^{-b\tau},&\tau\ge0,\\
 e^{a\tau},&\tau<0 .
 \end{cases}
 \end{gathered}
\end{equation*}
We obtain~$g_{b,a}$ by interchanging~$a$ and~$b$. The Newton kernels follow from~\eqref{a-newton} and~$a+b=N-2$. For the Riesz kernels we use~$pb+c_\alpha=qa+c_\beta=N$ and
\begin{equation*}
 |e^\tau e_1-e^\sigma\omega|^2
 =e^{\tau+\sigma}\big(2\cosh(\tau-\sigma)-2\omega_1\big).
\end{equation*}
The kernel~$k_\beta$ is even, strictly decreasing on~$(0,\infty)$ and~$O(e^{-c_\beta|\tau|})$ at infinity. It is locally integrable since integration over a bounded interval in~$\tau$ reduces to integration of~$I_\beta(e_1-\cdot)$ against a bounded weight on an annulus. We shall need the identity
\begin{equation}\label{kprime}
 \int_0^\infty -\tau k_\beta'(\tau)\,d\tau=\frac12\|k_\beta\|_1 .
\end{equation}
Indeed, integration by parts on~$[\delta,L]$ gives
\begin{equation*}
 \int_\delta^L -t k_\beta'(t)\,dt
 =\delta k_\beta(\delta)-Lk_\beta(L)+\int_\delta^L k_\beta(t)\,dt\,.
\end{equation*}
By monotonicity, $\delta k_\beta(\delta)\le\int_0^\delta k_\beta(t)\,dt\to0$ as~$\delta\downarrow0$, and exponential decay gives~$Lk_\beta(L)\to0$ as~$L\to\infty$. This proves~\eqref{kprime} even when~$k_\beta'$ fails to be integrable at zero. For~$\beta\le1$ the value assigned to~$k_\beta(0)$ in the convolutions is immaterial.

For later use, when~$0<\beta<2$ and~$0<t\le1$, differentiation at positive separation and polar integration give
\begin{equation*}
 0<-k_\beta'(t)\le C t\int_0^\pi
 \frac{\theta^{N-2}}{(t^2+\theta^2)^{c_\beta+1}}\,d\theta
 \le C t^{\beta-2}.
\end{equation*}
Indeed, $\cosh t-\cos\theta\ge C^{-1}(t^2+\theta^2)$ on this range. After the substitution~$\theta=ts$, the integrand in~$s$ is~$O(s^{\beta-4})$ at infinity. In particular,
\begin{equation*}
 \int_0^\varepsilon t[-k_\beta'(t)]\,dt
 \le C\frac{\varepsilon^\beta}{\beta}\qquad(0<\varepsilon\le1).
\end{equation*}
The same identities and estimates hold for~$k_\alpha$ with~$\alpha$ in place of~$\beta$. In particular, the last two bounds for~$k_\alpha$ require only~$0<\alpha<2$, independently of~$\beta$.

We now compare the integrals of the two energy densities over~$B_R$. Omitting the common factor~$|\mathbb S^{N-1}|$, we put
\begin{equation*}
 E_U(R)=\int_0^R Vf_U\,r^{N-1}\,dr,\qquad E_V(R)=\int_0^R Uf_V\,r^{N-1}\,dr .
\end{equation*}
The subscripts refer to the sources~$f_U$ and~$f_V$, so that the respective integrands, apart from the radial weight, are~$WV^p$ and~$ZU^q$. The derivatives of~$E_U$ and~$E_V$ with respect to~$\log R$ are~$wv^p$ and~$zu^q$, respectively, evaluated at~$\log R$. To compare the energies, integrate
\begin{equation*}
 \big[r^{N-1}(UV'-VU')\big]'=r^{N-1}(Vf_U-Uf_V)
\end{equation*}
from zero to~$R$. The boundary term at the origin vanishes. Since the two logarithmic slopes~$-ry'/y$ lie in~$(0,N-2)$, their difference is bounded in absolute value by~$N-2$. The bounds on the rescaled profiles then give, with the profiles evaluated at~$R$,
\begin{equation}\label{Ediff}
 |E_U(R)-E_V(R)|=R^{N-1}|UV'-VU'|\le (N-2) R^{N-2} UV\le C .
\end{equation}
Since at least one energy is unbounded, \eqref{Ediff} shows that both~$E_U$ and~$E_V$ tend to infinity. Their derivatives are strictly positive at positive radii, and each is a continuous bijection of~$[0,\infty)$ onto itself. Moreover,
\begin{equation*}
 E_U(R)\le V(0)M_U(R),\qquad E_V(R)\le U(0)M_V(R).
\end{equation*}
Hence both sources have infinite mass under our assumption. We must therefore justify the use of the radial operators independently of the compactness argument in Section~\ref{radialsec}.

\subsection{Positivity of the dilation integrals}
Let~$(\Phi,\Psi)=(aU+rU',bV+rV')$. We define the six primitives of Section~\ref{radialsec} for the dilation mode at each finite radius. We impose no ordering on the exponents and assume no integrability of the derivatives of the primitives on the half-line. We first deduce from~\eqref{a-newton} that
\begin{equation*}
 |\Phi|\le C U,\quad |\Psi|\le C V,\quad
 |\eta_*|\le C W,\quad |\zeta_*|\le C Z,\quad
 |X_*'|\le C E_U',\quad |Y_*'|\le C E_V' .
\end{equation*}
Put~$U_\lambda(x)=\lambda^aU(\lambda x)$ and~$V_\lambda(x)=\lambda^bV(\lambda x)$. For~$1/2\le\lambda\le2$, \eqref{a-newton} gives~$|\partial_\lambda U_\lambda|\le C U_\lambda$ and~$|\partial_\lambda V_\lambda|\le C V_\lambda$. Taking~$\lambda=1$ gives the first two bounds. Integrating the bounds on the logarithmic derivatives in~$\lambda$ shows that~$U_\lambda,V_\lambda$ are uniformly comparable to~$U,V$, respectively. Hence~$|\partial_\lambda V_\lambda^p|\le C V^p$ and~$|\partial_\lambda U_\lambda^q|\le C U^q$. A change of variables gives
\begin{equation*}
 (I_\alpha*V_\lambda^p)(x)=\lambda^{c_\alpha}W(\lambda x),\qquad
 (I_\beta*U_\lambda^q)(x)=\lambda^{c_\beta}Z(\lambda x)\,.
\end{equation*}
Since both potentials are finite, we may differentiate the integrals at~$\lambda=1$ by dominated convergence. This proves~\eqref{potdil} and the bounds on~$\eta_*,\zeta_*$.

For any~$m>0$ we have
\begin{equation*}
 \big|\partial_\lambda V_\lambda^m\big|
 =m V_\lambda^m\big|\partial_\lambda\log V_\lambda\big|
 \le C m V_\lambda^m ,
\end{equation*}
and likewise for~$U_\lambda$. In particular,
\begin{equation*}
 \big|\partial_\lambda V_\lambda^{p-1}\big|
 \le C(p-1)V_\lambda^{p-1}\le C V^{p-1},\qquad
 \big|\partial_\lambda(I_\alpha*V_\lambda^p)\big|\le C W\,.
\end{equation*}
Thus the derivative of~$(I_\alpha*V_\lambda^p)V_\lambda^{p-1}$ is bounded by~$Cf_U$ even for~$1<p<2$, since~$V_\lambda^{p-2}$ occurs multiplied by~$\partial_\lambda V_\lambda$. The corresponding derivative in the second equation is bounded by~$Cf_V$ for every~$q>1$. Since~$c_\alpha+(p-1)b=a+2$ and~$c_\beta+(q-1)a=b+2$, we may use the two scaling identities and change variables in the Newton integrals to obtain
\begin{equation*}
 U_\lambda=\Gamma*\big[(I_\alpha*V_\lambda^p)V_\lambda^{p-1}\big],\qquad
 V_\lambda=\Gamma*\big[(I_\beta*U_\lambda^q)U_\lambda^{q-1}\big].
\end{equation*}
For fixed~$x$, the majorants~$C\Gamma(x-y)f_U(y)$ and~$C\Gamma(x-y)f_V(y)$ have integrals~$CU(x)$ and~$CV(x)$ by~\eqref{a-newton}. Differentiating at~$\lambda=1$ gives~$\Phi=\Gamma*(P\Psi)$ and~$\Psi=\Gamma*(Q\Phi)$ pointwise. Multiplication of the source bounds by~$r^{N-1}V$ and~$r^{N-1}U$ gives the bounds on~$X_*',Y_*'$.

To recover the positivity in~\eqref{Hpositive} without a global energy bound, we express the interaction across a sphere in logarithmic coordinates. By~\eqref{logrows}, $z=k_\beta*u^q$. We claim that
\begin{equation}\label{radcross}
 J_*(e^\tau)=\int_{-\infty}^{\tau} u(x)^q z'(x)\,dx
 =\int_{x<\tau<y}u(x)^q u(y)^q[-k_\beta'(y-x)]\,dx\,dy .
\end{equation}
The first equality follows from~$z'(\log r)=r^{c_\beta}\zeta_*(r)$ and~$qa+c_\beta=N$. To prove the second equality, observe that~$u^q$ is bounded, $|(u^q)'|\le C u^q$ and~$u(x)^q=O(e^{qax})$ as~$x\to-\infty$. Thus~$u^q\in L^1(-\infty,\tau)$ for each~$\tau$. Differentiating~$u^q$ in the convolution under the majorant~$\|(u^q)'\|_\infty k_\beta$ gives~$z'=k_\beta*(u^q)'$.

To transfer the derivative to the kernel, set~$k_{\beta,\varepsilon}(t)=k_\beta(\max\{|t|,\varepsilon\})$. This function belongs to~$W^{1,1}(\R)$ with weak derivative~$k_\beta'(t)\ind_{\{|t|>\varepsilon\}}$, since the traces agree at~$\pm\varepsilon$. Boundedness of~$u^q$ and decay of~$k_{\beta,\varepsilon}$ justify integration by parts, giving~$k_{\beta,\varepsilon}*(u^q)'=k_{\beta,\varepsilon}'*u^q$. The integral of~$|u(x)^q k_{\beta,\varepsilon}'(x-y)u(y)^q|$ over~$x<\tau$, $y\in\R$ is at most~$\|u^q\|_{L^1(-\infty,\tau)}\|u^q\|_\infty\|k_{\beta,\varepsilon}'\|_1$. By Fubini's theorem and oddness of~$k_{\beta,\varepsilon}'$, the contribution from~$x,y<\tau$ vanishes. On~$x<\tau<y$ we have~$k_{\beta,\varepsilon}'(x-y)=-k_\beta'(y-x)\ind_{\{y-x>\varepsilon\}}$ almost everywhere.

The constant continuation avoids the boundary terms at~$\pm\varepsilon$ which would arise upon differentiating the kernel with the diagonal strip deleted. We have thus proved
\begin{equation*}
 \int_{-\infty}^{\tau}u(x)^q(k_{\beta,\varepsilon}*(u^q)')(x)\,dx
 =\int_{\substack{x<\tau<y\\y-x>\varepsilon}}
        u(x)^q u(y)^q[-k_\beta'(y-x)]\,dx\,dy\,.
\end{equation*}

As~$\varepsilon\downarrow0$, the error from replacing~$k_\beta*(u^q)'$ by~$k_{\beta,\varepsilon}*(u^q)'$ in~\eqref{radcross} is at most
\begin{equation*}
 \|u^q\|_{L^1(-\infty,\tau)}\|(u^q)'\|_\infty\|k_\beta-k_{\beta,\varepsilon}\|_1\longrightarrow0\,.
\end{equation*}
On the right we may pass to the limit by monotone convergence. This proves~\eqref{radcross}. For fixed~$t=y-x>0$, the admissible values of~$x$ form an interval of length~$t$. Thus~\eqref{kprime} bounds the integral by~$\|u\|_\infty^{2q}\|k_\beta\|_1/2$. For~$0<\beta<2$ the contribution from~$0<y-x\le\varepsilon$ is at most~$C\|u\|_\infty^{2q}\varepsilon^\beta/\beta$ by the estimate following~\eqref{kprime}, uniformly in~$\tau$. The integrand is strictly positive, so~$J_*$ is bounded and positive for~$r>0$.

For~$H_*$ we use~$w=k_\alpha*v^p$. Since~$pb+c_\alpha=N$, the same argument gives
\begin{equation*}
 0<H_*(e^\tau)
 =\int_{x<\tau<y} v(x)^p v(y)^p[-k_\alpha'(y-x)]\,dx\,dy
 \le \tfrac12\|v\|_\infty^{2p}\|k_\alpha\|_1\,.
\end{equation*}
The estimate for each kernel involves only its own order and applies also when the orders lie on opposite sides of~$2$.

Translating both variables in~\eqref{radcross}, we may write~$J_*(e^\tau)$ as the integral of~$u(x+\tau)^q u(y+\tau)^q$ against the fixed measure
\begin{equation*}
 \ind_{\{x<0<y\}}[-k_\beta'(y-x)]\,dx\,dy
\end{equation*}
of mass~$\int_0^\infty t[-k_\beta'(t)]\,dt=\|k_\beta\|_1/2$.

The product rule and the zero limits as~$\tau\to-\infty$ give
\begin{equation}\label{logprim}
 qF_*(e^\tau)+J_*(e^\tau)=u(\tau)^q z(\tau),\qquad
 pG_*(e^\tau)+H_*(e^\tau)=v(\tau)^p w(\tau).
\end{equation}
Indeed, $\frac{d}{d\tau}F_*(e^\tau)=zu^{q-1}u'$ and~$\frac{d}{d\tau}J_*(e^\tau)=u^qz'$. Interchanging the components gives the second identity. Thus~$F_*,G_*$ are bounded, and so are~$X_*,Y_*$ by~\eqref{XY}.

We next prove the positivity of the remaining four primitives. The integration by parts preceding~\eqref{wr} involves only the interval~$[0,r]$. Using~\eqref{a-newton} in the resulting identity for~$F_*+G_*$ gives
\begin{align*}
 \frac{N-2}{r^{N-1}}(F_*+G_*)(r)
 &=a(-V'(r))\int_r^\infty t f_U(t)\,dt\\
 &\quad+b(-U'(r))\int_r^\infty t f_V(t)\,dt>0\,.
\end{align*}
The tails are finite by~\eqref{a-newton}. The flux identities~\eqref{wr} also hold, since they use only the linearized equations on~$[0,r]$ and smoothness at the origin. At a nonpositive interior minimum of~$F_*$ we would have~$G_*>0$, so the first equation in~\eqref{wr} would give
\begin{equation*}
 0\ge-\frac{F_*''}{r^{N-1}f_V V}
 =\frac{(p-1)G_*+H_*-F_*}{r^{N-1}V^2}>0.
\end{equation*}
The second equation excludes such a minimum of~$G_*$.

We have yet to exclude the possibility that a primitive decreases to a negative limit at infinity. Suppose~$F_*(r_0)<0$. If~$F_*(s)\ge F_*(r_0)$ for some~$s>r_0$, then~$F_*(0)=0$ forces a negative interior minimum on~$[0,s]$. Thus~$F_*(s)<F_*(r_0)$ for every~$s>r_0$. Repeating the argument from each such~$s$ gives strict decrease on~$[r_0,\infty)$. Since~$zu^{q-1}>0$, the derivative formula for~$F_*$ implies~$u'(\tau)\le0$ for~$\tau\ge\log r_0$. Hence~$u(\tau)\to\ell\ge0$. Each fixed translate has the same limit. Since~$u$ is bounded and both kernel measures have finite mass, dominated convergence in~\eqref{logrows} and in the translated form of~\eqref{radcross} gives
\begin{equation*}
 z(\tau)\longrightarrow\ell^q\|k_\beta\|_1,\qquad
 J_*(e^\tau)\longrightarrow\tfrac12\ell^{2q}\|k_\beta\|_1 .
\end{equation*}
Thus~\eqref{logprim} gives~$F_*(e^\tau)\to\ell^{2q}\|k_\beta\|_1/(2q)\ge0$, contrary to the strict decrease from a negative value. Any interior zero would now be a local minimum, which we have already excluded. Applying the same argument to~$G_*$ with~$v,w,p,k_\alpha$ in place of~$u,z,q,k_\beta$ proves that~$F_*,G_*>0$ on~$(0,\infty)$. By~\eqref{XY} we also have~$X_*,Y_*>0$ there.

\subsection{Action of the radial operators}
Fix~$R>0$ and consider the equation for~$V$, with the Riesz kernel~$I_\beta$ and its angular integral~$K_\beta$. For either~$A_R=\ind_{(0,R)}$ or the quotient in~\eqref{trunc}, formula~\eqref{B} represents~$\mathcal B_R(s)$ as the weighted mean of~$C_R$ on~$[s,\infty)$ with weight~$t^{1-N}M_V(t)$. Lemma~\ref{leftaverage} for the quotient and the explicit mean for the indicator give
\begin{equation*}
 0\le\mathcal B_R(s)\le C_R(s)\le1,\qquad
 -\mathcal B_R'(s)=\frac{s^{1-N}M_V(s)}{V(s)}
                 \big(C_R(s)-\mathcal B_R(s)\big)\ge0 .
\end{equation*}
For the Riesz quotient with~$0<\beta<2$, Lemma~\ref{leftaverage} gives~$C_R(t)<C_R(s)$ for~$t>s$. For the indicator the same strict inequality holds for~$t>\max\{s,R\}$. In either case the mean in~\eqref{B} is strictly less than~$C_R(s)$, so~$-\mathcal B_R'(s)>0$. For~$2\le\beta<N$ only the nonnegativity of the density associated with the Riesz quotient will be used. No derivative of the quotient across~$s=R$ is required.

To determine the limit at infinity, we interchange the Newton integrations as in~\cite[(2.16)]{GNTW}. For both choices of~$A_R$, Tonelli's theorem gives
\begin{equation}\label{EUtrans}
 \int_0^\infty \mathcal B_R(s)\,dE_U(s)
 =\int_0^\infty U f_V A_R\,r^{N-1}\,dr=E_V(R)<\infty.
\end{equation}
Indeed, after multiplying the first integral by~$|\mathbb S^{N-1}|$, we obtain
\begin{equation*}
 \int_{\R^N} f_U\,\big[\Gamma*(f_V A_R)\big]\,dx
 =\int_{\R^N}(\Gamma*f_U)f_V A_R\,dx
 =\int_{\R^N} U f_V A_R\,dx .
\end{equation*}
For the indicator the last integral equals~$|\mathbb S^{N-1}|E_V(R)$. For the Riesz quotient, symmetry of~$I_\beta$ gives
\begin{equation*}
 \int_0^\infty U^q[I_\beta*(U^q\ind_{B_R})]\,r^{N-1}\,dr
 =\int_0^R U^q Z\,r^{N-1}\,dr .
\end{equation*}
Since~$\mathcal B_R$ is nonincreasing, \eqref{EUtrans} gives
\begin{equation*}
 0\le\mathcal B_R(s)E_U(s)\le\int_0^s\mathcal B_R\,dE_U\le E_V(R).
\end{equation*}
As~$E_U(s)\to\infty$, we obtain~$\mathcal B_R(\infty)=0$. The fundamental theorem of calculus on compact subintervals of~$(0,\infty)$ then gives~$\mathcal B_R(s)=\int_s^\infty(-\mathcal B_R'(t))\,dt$ for every~$s>0$.

In the proof of Lemma~2.8, Guo, Hu, Peng and Yuan~\cite[p.~14]{GHPY} divide a perturbation by its profile to obtain a positive operator preserving constants. Here the kernels act on cumulative integrals and may have mass less than one. Since these integrals vanish at zero, we may place the missing mass there. Set
\begin{equation}\label{rowcompletion}
 \Lambda_R(ds)=-\mathcal B_R'(s)\,ds+
       (1-\mathcal B_R(0))\delta_0(ds)\quad(R>0),\qquad
 \Lambda_0=\delta_0 .
\end{equation}
Here and below~$\mathcal B_R(0)$ denotes the right limit at zero. By the Newton formula and monotone convergence,
\begin{equation*}
 \mathcal B_R(0)=
 \frac{\int_0^\infty t f_V(t)A_R(t)\,dt}
      {\int_0^\infty t f_V(t)\,dt},\qquad
 \int_0^\infty t f_V(t)\,dt=(N-2)V(0)<\infty .
\end{equation*}
For the indicator, both~$(0,R)$ and~$(R,\infty)$ have positive~$t f_V(t)\,dt$ measure. For the Riesz quotient we have~$0<A_R(t)<1$ for every~$t>0$, since the source is positive on both sides of the sphere. Thus~$0<\mathcal B_R(0)<1$ in either case. Letting~$s\downarrow0$ in the integral for the tail, we obtain~$\int_0^\infty(-\mathcal B_R'(t))\,dt=\mathcal B_R(0)$ by monotone convergence. Hence~$\Lambda_R$ is a probability measure with
\begin{equation*}
 \Lambda_R((0,\infty))=\mathcal B_R(0),\qquad
 \Lambda_R(\{0\})=1-\mathcal B_R(0).
\end{equation*}
The added atom does not change the action on functions vanishing at zero. We keep the notation~$\mathcal P_y,\mathcal D_y$ for the completed kernels, which act on nonnegative Borel functions and on bounded signed Borel functions. For~$R,s>0$ we have
\begin{equation*}
 \Lambda_R([s,\infty))=\int_s^\infty(-\mathcal B_R'(u))\,du
 =\mathcal B_R(s)\,.
\end{equation*}
The restriction to positive thresholds is essential here. At zero the closed tail has mass~$\Lambda_R([0,\infty))=1$, whereas the open tail has mass~$\mathcal B_R(0)$. For~$R=0$ we set~$\mathcal B_0(s)=0$ for every~$s\ge0$, in agreement with the tail formula for~$s>0$.

We verify that these measures define a Borel kernel. In the radial integrals we restrict~$K_\beta(s,t)$ to~$t\ne s$. The omitted singleton has zero~$t^{N-1}\,dt$ measure, even when~$K_\beta(s,s)=\infty$. The formulas for~$A_R,C_R,\mathcal B_R$ are integrals of nonnegative Borel functions with positive denominators at positive radii. Thus~\eqref{density} gives a jointly Borel density in~$(R,s)$ for~$R,s>0$ and~$\mathcal B_R(0)=\lim_{j\to\infty}\mathcal B_R(1/j)$ is Borel in~$R$. In particular, $R\mapsto\Lambda_R(D)$ is measurable for every Borel set~$D\subset[0,\infty)$.

Both kernels associated with~$V$ send~$E_U$ to~$E_V$. Since~$E_U(0)=0$, we can write~$E_U(s)=\int_0^\infty\ind_{\{0<t\le s\}}\,dE_U(t)$. Tonelli's theorem and~\eqref{EUtrans} give
\begin{equation*}
 \int_{[0,\infty)} E_U(s)\,\Lambda_R(ds)
 =\int_0^\infty \mathcal B_R(s)\,dE_U(s)=E_V(R)\,.
\end{equation*}

For the dilation integrals we shall need the corresponding formula for functions whose derivatives may change sign. Suppose that~$\chi$ is locally absolutely continuous on~$[0,\infty)$, $\chi(0)=0$ and~$|\chi'|\le C E_U'$. To integrate~$\chi(s)=\int_0^s\chi'(t)\,dt$ against~$\Lambda_R$, observe that
\begin{equation*}
 \int_0^\infty |\chi'(t)|\,\Lambda_R([t,\infty))\,dt
 =\int_0^\infty |\chi'(t)|\,\mathcal B_R(t)\,dt\le C E_V(R)\,.
\end{equation*}
Thus Fubini's theorem gives~$\int\chi\,d\Lambda_R=\int_0^\infty\mathcal B_R(t)\chi'(t)\,dt$, even if~$\chi'\notin L^1(0,\infty)$. The same estimate gives~$\int|\chi|\,d\Lambda_R\le CE_V(R)$.

We apply this observation to~$X_*$. The bounds~$|X_*'|\le C E_U'$ and~$|P\Psi|\le C f_U$ imply
\begin{equation*}
 \int_{[0,\infty)}\int_0^s |X_*'(t)|\,dt\,\Lambda_R(ds)
 \le C E_V(R),\qquad
 \int_0^\infty f_V A_R\,(\Gamma*|P\Psi|)\,r^{N-1}\,dr \le C E_V(R).
\end{equation*}
We may therefore interchange the integrations in the primitive and in the Newton potential. Using~$X_*'(s)=s^{N-1}V(s)P\Psi(s)$ and~$\Gamma*(P\Psi)=\Phi$, we obtain
\begin{equation*}
 \int_{[0,\infty)}X_*(s)\,\Lambda_R(ds)
 =\int_0^\infty \mathcal B_R X_*'\,ds
 =\int_0^\infty f_V A_R\Phi\,r^{N-1}\,dr.
\end{equation*}
For the indicator the last integral is~$F_*(R)$. For the Riesz quotient we transpose~$I_\beta$ and obtain~$J_*(R)/q$. Indeed,
\begin{align*}
 \int_0^\infty f_V A_R\Phi\,r^{N-1}\,dr
 &=\int_0^\infty U^{q-1}\Phi [I_\beta*(U^q\ind_{B_R})]\,r^{N-1}\,dr\\
 &=\int_0^R U^q[I_\beta*(U^{q-1}\Phi)]\,r^{N-1}\,dr
 =\frac1q J_*(R)\,.
\end{align*}
Absolute convergence follows from~$|\Phi|\le CU$ and~\eqref{EUtrans}. Applying the same argument to the equation for~$U$ with~$I_\alpha$ and~$K_\alpha$, we obtain~$\mathcal P_U Y_*=G_*$ and~$\mathcal D_U Y_*=H_*/p$. Thus~\eqref{transp} holds for the dilation mode.

We now combine the two pairs of operators. Set
\begin{equation}\label{normprod}
 \begin{aligned}
 \mathcal T&=\big[(p-1)\mathcal P_U+p\mathcal D_U\big]
              \big[(q-1)\mathcal P_V+q\mathcal D_V\big],\\
 \rho&=(2p-1)(2q-1)>1,\qquad L=\mathcal T/\rho\,.
 \end{aligned}
\end{equation}
Then, at every~$R\ge0$,
\begin{equation}\label{infinitefixed}
 \mathcal T X_*=X_*,\qquad L1=1,\qquad L E_U=E_U .
\end{equation}
Indeed, by~\eqref{EUtrans} and the tail representation of the completed kernels,
\begin{equation*}
 \mathcal P_V E_U=\mathcal D_V E_U=E_V,\qquad
 \mathcal P_U E_V=\mathcal D_U E_V=E_U.
\end{equation*}
Thus the right factor in~\eqref{normprod} sends~$E_U$ to~$(2q-1)E_V$ and the left factor sends~$E_V$ to~$(2p-1)E_U$. For the dilation integrals, \eqref{transp} and~\eqref{XY} give instead
\begin{equation*}
 [(q-1)\mathcal P_V+q\mathcal D_V]X_*=(q-1)F_*+J_*=Y_*,\qquad
 [(p-1)\mathcal P_U+p\mathcal D_U]Y_*=(p-1)G_*+H_*=X_*.
\end{equation*}
The action on constants follows from~\eqref{rowcompletion}.

At~$R=0$ the kernels are~$\delta_0$ and~$E_U,E_V,X_*,Y_*$ all vanish. In particular, $LE_U=E_U$ involves only finite integrals at each radius, although~$E_U$ is unbounded. The function~$X_*$ is bounded by~\eqref{logprim} and~\eqref{XY}, and we need no condition on its limit at infinity. Thus all three identities in~\eqref{infinitefixed} hold for the completed kernels.

\subsection{A uniform second moment bound for energy increments}
Let~$L(R,ds)$ denote the probability measure representing~$L$ at~$R$. We claim that
\begin{equation}\label{moment}
 \sup_{R\ge0}\int_{[0,\infty)}(E_U(s)-E_U(R))^2\,L(R,ds)<\infty .
\end{equation}
We shall first estimate the two tails for the Newton and Riesz integrals separately and then pass to the product. By~\eqref{Ediff}, the increments of the two energies between any two radii differ by at most~$2\|E_U-E_V\|_\infty$. The constants in this subsection may depend on~$N,\alpha,\beta,p,q$ and the fixed solution. They are uniform in the radii and in the size of the increment.

For~$s>0$, the Newton representation of~$V$ and the Riesz representation of~$Z$ give the probability measures
\begin{equation*}
 \Pi_s(dt)=\frac{\max(s,t)^{2-N}}{(N-2) V(s)}\,dM_V(t),\qquad
 \Xi_s(dt)=\frac{K_\beta(s,t)U(t)^q}{Z(s)}\,t^{N-1}\,dt.
\end{equation*}
We shall prove that there exist~$C,\lambda_0>0$ such that
\begin{equation}\label{conditional}
 \sup_{\nu\in\{\Pi_s,\Xi_s\}}\nu\big\{t:|E_U(t)-E_U(s)|\ge d\big\}\le C e^{-\lambda_0 d}
 \qquad(d>0)
\end{equation}
uniformly in~$s>0$. The normalizations follow from~\eqref{a-newton} and polar integration, respectively. Both measures are absolutely continuous.

We first record a uniform estimate near the diagonal. The angular integral defining~$K_\beta(s,s)$ is infinite if~$\beta\le1$. With~$s=e^\tau$ and~$t=e^\sigma$, \eqref{logrows} gives
\begin{equation*}
 \Xi_s(dt)=\frac{k_\beta(\tau-\sigma)u(\sigma)^q}{z(\tau)}\,d\sigma .
\end{equation*}
Restricting the integral for~$Z(s)$ to~$B_s$ gives~$z(\tau)\ge C^{-1}u(\tau)^q$, and~$|u'|\le Cu$ gives~$u(\sigma)\le C u(\tau)$ for~$|\sigma-\tau|\le1$. Hence, for~$0<\varepsilon\le1/2$,
\begin{equation*}
 \sup_{s>0}\Xi_s\{t:|\log(t/s)|\le\varepsilon\}
 \le C\int_0^\varepsilon k_\beta(t)\,dt
 \le C
 \begin{cases}
 \varepsilon^\beta,&0<\beta<1,\\
 \varepsilon(1+|\log\varepsilon|),&\beta=1,\\
 \varepsilon,&1<\beta<N .
 \end{cases}
\end{equation*}
Indeed, for~$\beta\le1$ use~$k_\beta(t)=k_\beta(1)+\int_t^1[-k_\beta'(r)]\,dr$ and~$-k_\beta'(r)\le Cr^{\beta-2}$ on~$(0,1]$. For~$\beta>1$ the angular integral at zero is finite since~$N-\beta<N-1$. Thus there is no atom at~$t=s$, even in the singular range. The atom in~\eqref{rowcompletion} comes solely from the normalization at zero.

In estimating the two tails we shall use the following elementary inequalities. Write~$\log_+ x=\max(0,\log x)$. For~$A,R,m>0$, splitting each integral where the two entries in the minimum agree gives
\begin{align*}
 \int_R^\infty\min\{1,A r^{-m}\}\frac{dr}{r}
 &\le m^{-1}\big(1+\log_+(A/R^m)\big),\\
 \int_0^R\min\{1,A r^m\}\frac{dr}{r}
 &\le m^{-1}\big(1+\log_+(A R^m)\big).
\end{align*}
We shall use the logarithmic bounds for the energy differences together with bounds for the corresponding probabilities. More precisely, for~$A,C_2,C_3>0$, if~$d\le C_3(1+\log_+ A)$, then
\begin{equation*}
 \min\{1,C_2/A\}\le e\max\{1,C_2\}e^{-d/C_3}\,.
\end{equation*}
For~$A\le1$ the right-hand side is at least one. For~$A>1$ it is at least~$C_2/A$.

\smallskip
\noindent\emph{The Newton measure.}
The inequality~$M_V(R)\le (N-2)R^{N-2}V(R)$ and the Newton representation give
\begin{equation*}
 \begin{aligned}
 \Pi_s((0,R))&\le\frac{R^{N-2}V(R)}{s^{N-2}V(s)}
     &&(0<R<s),\\
 \Pi_s((R,\infty))&\le\frac{V(R)}{V(s)}
     &&(R>s).
 \end{aligned}
\end{equation*}
Indeed, for the lower tail we integrate the constant Newton weight on~$(0,R)$, while for the upper tail we retain only the tail integral in~\eqref{a-newton} at~$R$.
To estimate the energy differences in terms of these ratios, observe that~$r^{N-2}V(r)$ increases and~$V(r)$ decreases by~\eqref{a-newton}. Since~$p>1$ and~$v,w$ are bounded, at~$\log r$ we have
\begin{equation*}
 \frac{d}{d\log r}E_U(r)=wv^p
 \le \|w\|_\infty\|v\|_\infty^{p-1}v
 \le C\min\{1,v\}.
\end{equation*}
Since the power~$v^{p-1}$ remains bounded, this estimate holds also for~$1<p<2$. For~$R<s$ we have~$v(\log r)\le s^{N-2}V(s)r^{-a}$ on~$[R,s]$, so
\begin{align*}
 E_U(s)-E_U(R)
 &\le C\int_R^s\min\{1,s^{N-2} V(s)r^{-a}\}\,\frac{dr}{r}\\
 &\le C\big(1+\log_+(s^{N-2} V(s)/R^a)\big)
 \le C\left(1+\log\frac{s^{N-2}V(s)}{R^{N-2} V(R)}\right).
\end{align*}
For~$R>s$ we have~$v(\log r)\le V(s)r^b$ on~$[s,R]$, hence
\begin{align*}
 E_U(R)-E_U(s)
 &\le C\int_s^R\min\{1,V(s)r^b\}\,\frac{dr}{r}\\
 &\le C\big(1+\log_+(V(s)R^b)\big)
 \le C\left(1+\log\frac{V(s)}{V(R)}\right).
\end{align*}
In the last step of each estimate we factored~$R^bV(R)$ out of the argument of~$\log_+$ and used its uniform upper bound. The remaining factors~$s^{N-2}V(s)/(R^{N-2}V(R))$ and~$V(s)/V(R)$ are at least one. The reciprocal of the first bounds the lower tail for~$R<s$, and that of the second bounds the upper tail for~$R>s$. The elementary inequality above therefore gives exponential decay in~$|E_U(s)-E_U(R)|$ for both tails.

\smallskip
\noindent\emph{The Riesz measure.}
Here it is convenient to estimate the increment of~$E_V$ first. If~$R<s/2$, then~$|se_1-y|\ge s/2$ on~$B_R$. Integrating~$U(r)^q\le C r^{-N+c_\beta}$ there gives~$\Xi_s((0,R))\le C R^{c_\beta}/(s^{N-\beta}Z(s))$. On the other hand, for~$r\le s$,
\begin{equation*}
 r^N U(r)^q\le C\int_{B_r}U^q\le C s^{N-\beta}Z(s).
\end{equation*}
The first inequality uses radial monotonicity of~$U$ and the second uses~$|se_1-y|\le2s$ on~$B_r$. Thus~$u(\log r)^q\le Cs^{N-\beta}Z(s)r^{-c_\beta}$. Since~$\frac{d}{d\log r}E_V(r)=zu^q$ and~$z$ is bounded,
\begin{equation*}
 E_V(s)-E_V(R)
 \le C\int_R^s\min\{1,s^{N-\beta}Z(s)r^{-c_\beta}\}\,\frac{dr}{r}
 \le C\big(1+\log_+(s^{N-\beta}Z(s)/R^{c_\beta})\big).
\end{equation*}
If~$R>2s$, then~$|se_1-y|\ge|y|/2$ for~$|y|>R$. Integrating~$C r^{\beta-N}U(r)^q$ against~$r^{N-1}\,dr$ gives~$\Xi_s((R,\infty))\le C R^{-c_\beta}/Z(s)$. Since~$Z$ is nonincreasing and~$u$ is bounded,
\begin{equation*}
 E_V(R)-E_V(s)
 \le C\int_s^R\min\{1,Z(s)r^{c_\beta}\}\,\frac{dr}{r}
 \le C\big(1+\log_+(R^{c_\beta} Z(s))\big).
\end{equation*}
As in the Newton estimate, the reciprocals of the arguments of~$\log_+$ bound the respective probabilities up to a constant. For~$s/2\le R\le2s$ we have~$|E_V(s)-E_V(R)|\le\|zu^q\|_\infty\log 2$, and it suffices to enlarge the constant. Indeed, on this annulus each probability is bounded by one, which in turn is at most
\begin{equation*}
 \exp\!\big(\lambda_0\|zu^q\|_\infty\log2\big)
 \exp\!\big(-\lambda_0|E_V(s)-E_V(R)|\big).
\end{equation*}
This proves exponential decay in~$|E_V(s)-E_V(R)|$ for both tails without a pointwise bound for~$K_\beta(s,t)$ near~$t=s$.

To return to~$E_U$, we use~\eqref{Ediff} in the form
\begin{equation*}
 |E_U(t)-E_U(s)|\ge d
 \ \Longrightarrow\ |E_V(t)-E_V(s)|\ge d-2\|E_U-E_V\|_\infty\,.
\end{equation*}
Accordingly, a bound~$Ce^{-\lambda_0 d}$ in the~$E_V$ coordinate yields one in the~$E_U$ coordinate with the same rate and prefactor~$C\exp(2\lambda_0\|E_U-E_V\|_\infty)$. Taking~$C\ge1$ covers~$d\le2\|E_U-E_V\|_\infty$ as well. Since the measures have no atoms, we may include the endpoint in either tail. Taking the smaller of the two rates and enlarging the constant, we obtain, for~$\nu=\Pi_s,\Xi_s$,
\begin{equation*}
 \begin{aligned}
 \nu((0,R])&\le C e^{-\lambda_0(E_U(s)-E_U(R))} &&(0<R<s),\\
 \nu([R,\infty))&\le C e^{-\lambda_0(E_U(R)-E_U(s))} &&(R>s).
 \end{aligned}
\end{equation*}
The upper event in~\eqref{conditional} corresponds to~$R=E_U^{-1}(E_U(s)+d)$. For the lower event take~$R=E_U^{-1}(E_U(s)-d)$ if~$d<E_U(s)$. If~$d\ge E_U(s)$, that event has measure zero because~$\nu$ is supported on positive radii. Adding the two estimates and enlarging~$C$ proves~\eqref{conditional}.

Turning to the equation for~$U$, we take~$U,W,V^p,K_\alpha,c_\alpha$ in place of~$V,Z,U^q,K_\beta,c_\beta$ and interchange~$a,b$. The two measures are now
\begin{equation*}
 \frac{\max(s,t)^{2-N}}{(N-2)U(s)}\,dM_U(t),\qquad
 \frac{K_\alpha(s,t)V(t)^p}{W(s)}\,t^{N-1}\,dt\,.
\end{equation*}
The Newton estimate uses~$zu^q\le C\min\{1,u\}$ and gives the increment of~$E_V$, while the Riesz estimate gives the increment of~$E_U$. In the latter estimate the two arguments of~$\log_+$ become~$s^{N-\alpha}W(s)/R^{c_\alpha}$ and~$R^{c_\alpha}W(s)$. Applying~\eqref{Ediff} to the Newton increment in~$E_V$, we obtain~\eqref{conditional} in the same coordinate~$E_U$ for all four measures, with common constants.

\smallskip
\noindent\emph{From the conditional measures to the operator.}
In~\eqref{conditional} we fixed~$s$ and varied the endpoint of the tail. We now fix~$R$ and estimate the tails of the completed kernels. For either equation let~$\Pi_s,\Xi_s$ denote its Newton and Riesz probability measures, respectively. For the indicator, $\mathcal B_R(s)=\Pi_s((0,R))$. For the Riesz quotient, $A_R(t)=\Xi_t((0,R))$, so
\begin{equation*}
 \mathcal B_R(s)=\int \Xi_t((0,R))\,\Pi_s(dt).
\end{equation*}
In the latter case, suppose first that~$s>R$ and set~$d=E_U(s)-E_U(R)$. Then
\begin{align*}
 \mathcal B_R(s)&\le
 \Pi_s\{t:|E_U(t)-E_U(s)|\ge d/2\}\\
 &\quad+\int \Xi_t\{\xi:|E_U(\xi)-E_U(t)|\ge d/2\}\,\Pi_s(dt)\,.
\end{align*}
Indeed, if~$\xi<R$, the triangle inequality forces at least one of these two increments to have magnitude at least~$d/2$. For~$s<R$ we apply the same argument to~$1-\mathcal B_R(s)$ with~$\xi\ge R$ and~$d=E_U(R)-E_U(s)$. For the indicator a single application of~\eqref{conditional} suffices. In the case of the quotient, the estimate for the inner probability is uniform in~$t>0$, and~$\Pi_s$ gives no mass to zero. Replacing~$(C,\lambda_0)$ in~\eqref{conditional} by~$(2C,\lambda_0/2)$ and denoting the new constants again by~$(C,\lambda_0)$, we obtain
\begin{equation*}
 \begin{aligned}
 \mathcal B_R(s)&\le C e^{-\lambda_0(E_U(s)-E_U(R))} &&(s>R),\\
 1-\mathcal B_R(s)&\le C e^{-\lambda_0(E_U(R)-E_U(s))} &&(0<s<R).
 \end{aligned}
\end{equation*}
For fixed~$R$ these are precisely the bounds we need in the variable~$s$. Indeed, the measure in~\eqref{rowcompletion} has no atoms on~$(0,\infty)$, so
\begin{equation*}
 \Lambda_R([s,\infty))=\mathcal B_R(s),\qquad
 \Lambda_R([0,s])=1-\mathcal B_R(s)\qquad(s>0).
\end{equation*}
The lower tail includes the mass added at zero. More precisely, for~$0<s<R$,
\begin{equation*}
 \Lambda_R([0,s])=1-\mathcal B_R(0)
       +\int_0^s(-\mathcal B_R'(t))\,dt .
\end{equation*}
Letting~$s\downarrow0$ gives the mass of~$\{0\}$ by continuity from above. In particular,
\begin{equation*}
 \Lambda_R(\{0\})=1-\mathcal B_R(0)\le C e^{-\lambda_0 E_U(R)}\,.
\end{equation*}
For~$d>0$ take~$s=E_U^{-1}(E_U(R)+d)$ in the upper tail. In the lower tail take~$s=E_U^{-1}(E_U(R)-d)$ when~$d\le E_U(R)$, using~$\Lambda_R([0,s])$. At~$d=E_U(R)>0$ this event is exactly~$\{0\}$, and the preceding estimate applies. For~$d>E_U(R)$ the lower event is empty. Since~$\Lambda_0=\delta_0$, every completed kernel satisfies
\begin{equation*}
 \Lambda_R\{s:|E_U(s)-E_U(R)|\ge d\}\le 2C e^{-\lambda_0 d}\qquad(R\ge0)\,.
\end{equation*}
For~$R\ge0$, Tonelli's theorem gives
\begin{align*}
 &\int_{[0,\infty)} |E_U(s)-E_U(R)|^2\,\Lambda_R(ds)\\
 &\qquad=2\int_0^\infty \lambda\,\Lambda_R\{s:|E_U(s)-E_U(R)|>\lambda\}\,d\lambda
 \le 4C\int_0^\infty \lambda e^{-\lambda_0\lambda}\,d\lambda=\frac{4C}{\lambda_0^2}.
\end{align*}
Let~$\Lambda^U,\Lambda^V$ be the probability kernels of the normalized left and right factors in~\eqref{normprod}, respectively. Each is a convex combination of two completed kernels. Thus the estimate holds for both in the same coordinate~$E_U$. In particular, for every~$t\ge0$,
\begin{equation*}
 \int |E_U(s)-E_U(t)|^2\,\Lambda_t^V(ds)\le\frac{4C}{\lambda_0^2},
 \qquad \int E_U(s)\,\Lambda_t^V(ds)=E_V(t).
\end{equation*}
We emphasize that the first integral measures the increment from~$E_U(t)$, although the mean in the second integral is~$E_V(t)$. This choice of the same energy for both factors allows us to add the two increments. For every Borel set~$D\subset[0,\infty)$,
\begin{equation*}
 L(R,D)=\int_{[0,\infty)}\Lambda_t^V(D)\,\Lambda_R^U(dt).
\end{equation*}
The order follows by applying~$L$ to~$\ind_D$. In particular, the contribution of~$t=0$ is~$\Lambda_R^U(\{0\})\ind_D(0)$ because~$\Lambda_0^V=\delta_0$. Integrating
\begin{equation*}
 |E_U(s)-E_U(R)|^2
 \le 2|E_U(s)-E_U(t)|^2+2|E_U(t)-E_U(R)|^2
\end{equation*}
first against~$\Lambda_t^V(ds)$ and then against~$\Lambda_R^U(dt)$, we obtain
\begin{equation*}
 \int_{[0,\infty)} |E_U(s)-E_U(R)|^2\,L(R,ds)
 \le 2\frac{4C}{\lambda_0^2}+2\frac{4C}{\lambda_0^2}
 =\frac{16C}{\lambda_0^2}.
\end{equation*}
This proves~\eqref{moment}. For the product kernel the mean is exactly~$E_U(R)$, since~$\int E_V(t)\,\Lambda_R^U(dt)=E_U(R)$. No independence of the two radii is used.

\subsection{Intervals of uniform positivity}
The moment estimate will suffice away from the zeros of the comparison function. Near each endpoint we shall need a lower bound for the mass assigned by the kernel to a short interval inside the support. We claim that there exist~$\tau_i\to\infty$ and~$m,C,\kappa_0>0$ independent of~$i$ such that
\begin{align}
 m\le\frac{d}{d\tau} E_U(e^\tau)&\le C
 &&(|\tau-\tau_i|\le1),\label{estrip}\\
 L(e^\tau,\{e^\sigma:\sigma\in D\})&\ge \kappa_0|D|
 &&(|\tau-\tau_i|\le1)\label{minorize}
\end{align}
for every Borel set~$D\subset[\tau_i-1,\tau_i+1]$, where~$|D|$ denotes Lebesgue measure.

We first show that the rescaled profiles cannot both tend to zero at infinity. Suppose that both~$u(\tau)$ and~$v(\tau)$ tend to zero as~$\tau\to\infty$. Fix~$0<\varepsilon<\min(a,b,c_\alpha,c_\beta)$. Each kernel in~\eqref{logrows} is integrable against~$e^{\varepsilon|\tau|}\,d\tau$. Writing the four equations in~\eqref{logrows} in the order of the unknowns~$u,v,w,z$, we have the sources~$v^{p-1}w$, $u^{q-1}z$, $v^{p-1}v$ and~$u^{q-1}u$, as in~\eqref{rows}. We fix the coefficients~$v^{p-1},u^{q-1}$ and restrict them to~$\tau>T$. The resulting linear operator has norm at most
\begin{equation*}
 C_\varepsilon\sup_{\tau>T}\big(v(\tau)^{p-1}+u(\tau)^{q-1}\big)
\end{equation*}
both in the supremum norm and in the weighted norm~$\max_j\sup_\tau e^{\varepsilon\tau}|Y_j(\tau)|$ on four-component functions~$Y$. Indeed, for each kernel~$g$ in~\eqref{logrows},
\begin{equation*}
 e^{\varepsilon\tau}|(g*F)(\tau)|\le
 \|e^{\varepsilon|\cdot|}g\|_1
 \sup_{\sigma\in\R}e^{\varepsilon\sigma}|F(\sigma)|\,.
\end{equation*}
For the remaining sources, supported in~$(-\infty,T]$, the last supremum is at most~$e^{\varepsilon T}\|F\|_\infty$. Their convolutions have both norms finite. Since~$p-1>0$ and~$q-1>0$, the assumed decay of~$u,v$ gives~$\sup_{\tau>T}(v^{p-1}+u^{q-1})\to0$ as~$T\to\infty$. We can therefore choose~$T$ so large that the operator norm is less than one in both spaces. Taking the convolutions of the remaining sources as the inhomogeneous term, we obtain the same partial sums of the Neumann series in the two spaces. Since the weight is bounded above and away from zero on each compact interval, the two limits of the series agree there. Uniqueness among bounded solutions of this linear system identifies the limit with~$(u,v,w,z)$. Thus~$u,v,w,z=O(e^{-\varepsilon\tau})$ as~$\tau\to\infty$, making~$wv^p$ integrable there, contrary to~$E_U(\infty)=\infty$.

Consequently one of~$u,v$ is bounded away from zero along a sequence~$\tau_i\to\infty$. The bounds~$|u'|\le Cu$, $|v'|\le Cv$ extend this lower bound for that component to~$|\tau-\tau_i|\le3$, since, for example, $u(\tau)\ge e^{-3C}u(\tau_i)$ on this interval. The estimates on~$B_r$ at the beginning of the proof, with~$r=e^\tau$, give pointwise
\begin{equation*}
 u\ge C^{-1}v^{2p-1},\qquad
 v\ge C^{-1}u^{2q-1},\qquad
 w\ge C^{-1}v^p,\qquad
 z\ge C^{-1}u^q .
\end{equation*}
For instance, $r^{c_\alpha}W(r)\ge C^{-1}r^{N-c_\alpha}V(r)^p=C^{-1}v(\tau)^p$. All four functions are therefore bounded above and away from zero on these intervals, uniformly in~$i$. Since the energy derivative equals~$wv^p$, this proves~\eqref{estrip}.

To prove~\eqref{minorize} we need only the kernels~$\mathcal P_y$ for~$y=U,V$. At~$R>0$ their restrictions to positive radii are given by
\begin{equation}\label{pydensity}
 \frac{M_y(\min\{R,s\})}{(N-2) s^{N-1}y(s)^2}
 \left(\int_{\max\{R,s\}}^\infty t f_y(t)\,dt\right)ds\,.
\end{equation}
Indeed, for the indicator the Newton representation yields
\begin{equation*}
 \mathcal B_R(s)=
 \begin{cases}
 \displaystyle 1-\frac{1}{(N-2) y(s)}\int_R^\infty t f_y(t)\,dt,& s<R,\\[5pt]
 \displaystyle\frac{M_y(R)}{(N-2) s^{N-2} y(s)},& s>R\,.
 \end{cases}
\end{equation*}
The two expressions agree at~$s=R$ by~\eqref{a-newton}. Differentiating on either side and using~$M_y(s)=-s^{N-1}y'(s)$ and~$(N-2)y(s)+sy'(s)=\int_s^\infty t f_y(t)\,dt$ gives~\eqref{pydensity}.

On~$|\log r-\tau_i|\le3$ the profile bounds and~$c_\alpha+(p-1)b=a+2$ give~$f_U(r)\ge C^{-1}e^{-(a+2)\tau_i}$. Integrating over~$-3\le\log r-\tau_i\le-2$ for the mass and over~$2\le\log r-\tau_i\le3$ for the tail, we obtain
\begin{equation*}
 M_U(s)\ge C^{-1}e^{b\tau_i},\qquad
 \int_s^\infty t f_U(t)\,dt\ge C^{-1}e^{-a\tau_i}
 \qquad (|\log s-\tau_i|\le1)\,.
\end{equation*}
Let~$\log R$ and~$\sigma=\log s$ lie in~$[\tau_i-1,\tau_i+1]$. The product of the mass and the tail integral in~\eqref{pydensity} is bounded below by a positive multiple of~$e^{(b-a)\tau_i}$. With respect to~$d\sigma=ds/s$, the denominator is~$(N-2)s^{N-2}U(s)^2$, which is at most a constant times the same exponential since~$U(s)\le Ce^{-a\tau_i}$.

For~$V$, the identity~$c_\beta+(q-1)a=b+2$ gives~$f_V(r)\ge C^{-1}e^{-(b+2)\tau_i}$ for~$|\log r-\tau_i|\le3$. Integrating over the same two subintervals, we find
\begin{equation*}
 M_V(s)\ge C^{-1}e^{a\tau_i},\qquad
 \int_s^\infty t f_V(t)\,dt\ge C^{-1}e^{-b\tau_i}
 \qquad (|\log s-\tau_i|\le1)\,.
\end{equation*}
The lower bound for the numerator and the upper bound for the denominator now have the common exponential factor~$e^{(a-b)\tau_i}$. We may therefore fix~$\kappa>0$, independent of~$i$, such that each density with respect to~$d\sigma$ is at least~$\kappa$ throughout the interval.

In~$\Lambda_R^U$ and~$\Lambda_R^V$ the indicator kernels~$\mathcal P_U$ and~$\mathcal P_V$ have weights~$(p-1)/(2p-1)$ and~$(q-1)/(2q-1)$, respectively. Both weights are strictly positive, including for exponents below two. Let~$|\tau-\tau_i|\le1$ and let~$D$ be as in~\eqref{minorize}. Restricting the intermediate logarithmic radius to~$[\tau_i-1,\tau_i+1]$, we obtain
\begin{align*}
 L(e^\tau,\{e^\sigma:\sigma\in D\})
 &\ge \frac{(p-1)(q-1)}{\rho}
  \int_{\tau_i-1}^{\tau_i+1}\!\kappa
       \left(\int_D\kappa\,d\sigma\right)\,d\theta\\
  &=\frac{2(p-1)(q-1)\kappa^2}{\rho}|D|.
\end{align*}
This proves~\eqref{minorize} with~$\kappa_0=2(p-1)(q-1)\kappa^2/\rho$. We have used only the indicator parts of the two kernels and the nonnegativity of their Riesz parts.

\subsection{Comparison with the dilation mode}
We can now construct the comparison function. Choose two of the preceding intervals with centers~$\tau_i<\tau_j$ and put
\begin{equation*}
 A=E_U(e^{\tau_i}),\qquad B=E_U(e^{\tau_j}),\qquad
 h(R)=\frac{[(E_U(R)-A)(B-E_U(R))]_+}{B-A}\,.
\end{equation*}
For fixed~$i$ we have~$B-A\to\infty$ as~$j\to\infty$. The function~$h$ is continuous, nonzero and supported on~$[e^{\tau_i},e^{\tau_j}]\subset(0,\infty)$.

Fix~$R$ with~$h(R)>0$ and write~$x=E_U(R)$. By~\eqref{infinitefixed} and~\eqref{moment}, under~$L(R,ds)$ the variable~$E_U(s)$ has mean~$x$ and variance at most~$C_1$, uniformly in~$R$. In particular,
\begin{equation*}
 \int_{[0,\infty)} E_U(s)^2\,L(R,ds)
 = x^2+\int_{[0,\infty)}(E_U(s)-x)^2\,L(R,ds)
 \le x^2+C_1 .
\end{equation*}
Thus the quadratic polynomial below is absolutely integrable for this~$R$. To cancel the linear term in its expansion, we must integrate over the whole half-line including zero. Indeed,
\begin{equation*}
 \int_{(0,\infty)}(E_U(s)-x)\,L(R,ds)=xL(R,\{0\}).
\end{equation*}
Since~$E_U(0)=0$, the contribution of the atom at zero is precisely the opposite quantity. Dropping the positive part and expanding about~$x$, we obtain
\begin{equation}\label{parabolic}
 \begin{aligned}
 Lh(R)&\ge\frac{1}{B-A}\int (E_U(s)-A)(B-E_U(s))\,L(R,ds)\\
 &=h(R)-\frac{1}{B-A}\int(E_U(s)-x)^2\,L(R,ds)
 \ge h(R)-\frac{C_1}{B-A}\,.
 \end{aligned}
\end{equation}
We show that~$\mathcal T h>h$ on~$\{h>0\}$ once~$B-A$ is large enough. Choose
\begin{equation*}
 0<\delta<\min\{m/8,\rho\kappa_0 m/8\}.
\end{equation*}
The constants~$m,C$ in~\eqref{estrip}, $\kappa_0$ in~\eqref{minorize} and~$C_1$ above are independent of~$i,j$. Fix~$i$. Since~$\tau_j\to\infty$ and~$E_U$ is unbounded, we may choose~$j$ with~$\tau_j>\tau_i+2$ and
\begin{equation*}
 B-A>\max\left\{2C,\frac{\rho C_1}{(\rho-1)\delta}\right\}\,.
\end{equation*}

If~$h(R)\ge\delta$, then~\eqref{parabolic} gives~$\mathcal T h(R)-h(R)\ge(\rho-1)\delta-\rho C_1/(B-A)>0$.

It remains to consider the case~$0<h(R)<\delta$. The larger of~$x-A$ and~$B-x$ is at least~$(B-A)/2$, so
\begin{equation*}
 \min(x-A,B-x)\le 2h(R)<2\delta\,.
\end{equation*}
If~$x-A<2\delta$, then~$x-A<m/4$. By~\eqref{estrip}, the energy increases by at least~$m/4$ on~$[\tau_i,\tau_i+1/4]$. Thus the monotonicity of~$E_U$ gives~$\tau_i<\log R<\tau_i+1/4$. On~$[\tau_i+1/2,\tau_i+1]$ we have~$m/2\le E_U(e^\sigma)-A\le C$. Since~$B-A>2C$, this gives~$h(e^\sigma)\ge m/4$. Integrating over this interval of length~$1/2$ and using~\eqref{minorize}, we obtain~$Lh(R)\ge\kappa_0m/8$.

If~$B-x<2\delta$, we integrate~\eqref{estrip} to the left of~$\tau_j$ and obtain~$\tau_j-1/4<\log R<\tau_j$. On~$[\tau_j-1,\tau_j-1/2]$ we have~$m/2\le B-E_U(e^\sigma)\le C$, so again~$h(e^\sigma)\ge m/4$ and~$Lh(R)\ge\kappa_0m/8$. In either case~$\mathcal T h(R)=\rho Lh(R)>\delta>h(R)$.

Combining the interior estimate and the two endpoint estimates, we obtain
\begin{equation*}
 \inf_{\{R:\,h(R)>0\}}\big(\mathcal T h(R)-h(R)\big)
 \ge \min\left\{(\rho-1)\delta-\frac{\rho C_1}{B-A},\,
                   \frac{\rho\kappa_0m}{8}-\delta\right\}>0 .
\end{equation*}
We finish by comparing with the dilation mode. With these two intervals fixed, the function~$X_*$ is continuous and strictly positive on~$[e^{\tau_i},e^{\tau_j}]$. Since~$h$ vanishes at both endpoints, the quotient~$h/X_*$ attains a positive maximum~$d$ there at some interior point~$R_0$. No lower bound on~$X_*$ uniform in~$i,j$ is needed. Outside this interval~$h=0$ and~$X_*\ge0$. Thus~$h\le dX_*$ on~$[0,\infty)$, including at zero, where both functions vanish. Applying the positive operator~$\mathcal T$ to this global inequality and using~\eqref{infinitefixed} gives
\begin{equation*}
 h(R_0)<\mathcal T h(R_0)\le d\,\mathcal T X_*(R_0)
 =d X_*(R_0)=h(R_0).
\end{equation*}
This contradiction proves that~$E_U(\infty)$ and~$E_V(\infty)$ are finite. Multiplication by~$|\mathbb S^{N-1}|$ gives the two interaction integrals in~\eqref{one}.\hfill$\square$

\section{Finite energy without a symmetry assumption}\label{ae-all}

In this appendix a classical solution of~\eqref{sys} means a positive~$C^2$ pair on~$\R^N$ with both Riesz potentials finite everywhere. We prove Corollary~\ref{ae-classical} without assuming radial symmetry or a bound on either interaction integral. Throughout this appendix we assume that~$p,q>1$ satisfy~\eqref{crit}. Interchanging~$(U,q,\beta,Z,a)$ and~$(V,p,\alpha,W,b)$ if necessary, we may assume that~$a\le b$. In the two Riesz integrals we shall use the identities~$pb=N-c_\alpha$ and~$qa=N-c_\beta$, respectively.

We combine the local isolation and covering arguments of~\cite{GHPY} with the Gaussian extension of~\cite{GNTW}. On the critical hyperbola the leading terms in the localized estimate have opposite coefficients. Their difference can be estimated by transposing the Newton kernel. We retain a nonnegative term in this estimate to control the growth of the energy on balls. An averaging identity for the spatial and height derivatives then forces radial symmetry of a normalized limit.

The two compactness arguments have different hypotheses. In Proposition~\ref{ae-iso} the limit is given and has finite energy. We linearize about this solution and apply Corollary~\ref{vanish}. In Lemma~\ref{ae-normal} we construct a limit by rescaling. Here the coefficients of the two Riesz potentials may change, and each potential may acquire an additive constant. Proposition~\ref{ae-clean} excludes vanishing coefficients and nonzero additive constants, yielding compactness under the critical rescaling in Corollary~\ref{ae-truecompact}.

In both applications of local isolation we must first prove that the limit has finite energy. In Lemma~\ref{ae-gap}, vanishing of the remainder gives a radial component directly. Lemma~\ref{renergy} then gives finite energy, so that we can apply Proposition~\ref{ae-iso}. The resulting lower bound leads to the logarithmic growth estimate of Proposition~\ref{ae-log}. For the limit obtained in Corollary~\ref{ae-orbits}, this growth estimate gives a radial component by Proposition~\ref{ae-slow}. We again obtain finite energy and apply local isolation to conclude that there are only finitely many orbits.

\subsection{Local isolation}\label{ae-iso-sec}

We first give a convergence estimate for the Newton potential and the two Riesz potentials. We shall also use this estimate in Lemma~\ref{ae-normal}. Let~$J\in\{\Gamma,I_\alpha,I_\beta\}$ and let locally bounded measurable functions~$S_j$ converge locally uniformly to~$S$, with~$\sup_j(J*|S_j|)(0)<\infty$. Fatou's lemma gives~$(J*|S|)(0)<\infty$. For~$|x|\le L$ and~$|y|>T>2L$ the mean value theorem gives~$|J(x-y)-J(-y)|\le C(L/T)J(-y)$. Splitting the integral at~$|y|=T$, we obtain
\begin{align*}
 &\big|[J*(S_j-S)](x)-[J*(S_j-S)](0)\big|\\
 &\qquad\le 2\|S_j-S\|_{L^\infty(B_T)}\int_{B_{T+L}}J+C L/T\,.
\end{align*}
Letting first~$j$ and then~$T$ tend to infinity proves local uniform convergence of the potentials after subtraction of their values at zero.

For signed sources we shall need the sign of the resulting constant. If~$(J*S_j)(0)\to m$ and~$J(-y)(S_j)_-(y)$ has an integrable majorant, then
\begin{equation*}
 J*S_j\longrightarrow J*S+d,\qquad
 d=m-(J*S)(0)\ge0
 \quad\text{locally uniformly}.
\end{equation*}
Indeed, by dominated convergence the integrals of the negative parts converge. Hence the integrals of the positive parts also have a limit, and Fatou's lemma gives
\begin{equation*}
 \int_{\R^N}J(-y)S_+(y)\,dy
 \le\lim_{j\to\infty}\int_{\R^N}J(-y)(S_j)_+(y)\,dy
 =m+\int_{\R^N}J(-y)S_-(y)\,dy\,.
\end{equation*}
The bound at zero alone does not imply tightness of the weighted positive parts.

We now adapt the local isolation argument of Guo, Hu, Peng and Yuan~\cite[Theorem~2.5 and Lemmas~2.7--2.8]{GHPY}. In passing to the limit we may thus obtain four nonnegative constants, one for each potential. We eliminate them simultaneously by testing against the dilation mode of the limiting pair.

\begin{Prop}\label{ae-iso}
Assume~\eqref{crit}. Let~$(u_j,v_j)$ be classical solutions of~\eqref{sys} converging locally uniformly to a positive distributional solution~$(U,V)$ of~\eqref{sys} satisfying~\eqref{one}.
Then for all sufficiently large~$j$ there exist~$\lambda_j>0$ and~$x_j\in\R^N$ such that
\begin{equation*}
 (u_j(x),v_j(x))=
 \big(\lambda_j^a U(\lambda_j(x-x_j)),\lambda_j^b V(\lambda_j(x-x_j))\big)\,.
\end{equation*}
\end{Prop}

\begin{proof}
Suppose to the contrary that, after passage to a subsequence, none of the pairs belongs to the family in the statement. By Lemmas~\ref{reg} and~\ref{symmetry} we may take the common center of~$U,V$ as the origin. Choose a maximizer~$y_j$ of~$u_j$ on~$\overline B_1$. Strict radial decrease of~$U$ and uniform convergence on~$\overline B_1$ give~$y_j\to0$, so~$y_j\in B_1$ for large~$j$. With~$\rho_j=(U(0)/u_j(y_j))^{1/a}$, replace the pair by
\begin{equation*}
 \big(\rho_j^a u_j(y_j+\rho_j x),\,\rho_j^b v_j(y_j+\rho_j x)\big)\,.
\end{equation*}
Since~$\rho_j\to1$, the transformed pairs still converge locally uniformly to~$(U,V)$. Keeping the same notation, we have
\begin{equation*}
 u_j(0)=U(0),\qquad \nabla u_j(0)=0\,.
\end{equation*}
Since the transformations and their inverses preserve the family in the statement, the transformed pairs still lie outside this family. For the approximating pairs, the Newton representations follow from the spherical mean argument at the end of Section~\ref{energysec}, which uses only pointwise finiteness of the potentials. For the limiting pair they follow from Proposition~\ref{energy}.

\smallskip
\noindent\emph{Control of the negative parts.}
Write~$w_j=I_\alpha*v_j^p$ and~$z_j=I_\beta*u_j^q$. These functions are continuous by the equations and positivity of~$u_j,v_j$. For~$R\ge2$ to be fixed independently of~$j$, let~$\delta_j$ be the largest of the four uniform norms of~$u_j-U,v_j-V,w_j-W,z_j-Z$ on~$\overline B_R$. To estimate the negative parts on the whole space, put~$H_U=\sup_{\R^N}(U-u_j)_+/U$ and define~$H_V,H_W,H_Z$ analogously. For~$\theta>0$ and~$s,t\ge0$,
\begin{equation*}
 (1-st^\theta)_+\le (1-s)_++\max\{1,\theta\}(1-t)_+.
\end{equation*}
Indeed, truncating both variables at one can only increase the left-hand side and leaves the right-hand side unchanged. On~$[0,1]$ we use~$t^\theta\ge t$ if~$\theta\le1$ and the tangent inequality at one otherwise. For instance, taking~$s=w_j/W$ and~$t=v_j/V$ gives
\begin{equation*}
 (f_U-w_jv_j^{p-1})_+
 \le f_U\big(H_W+\max\{1,p-1\}H_V\big)\,.
\end{equation*}
Convolving with the Newton kernel and using the corresponding bounds for the other three sources, we obtain
\begin{align*}
 H_W&\le pH_V,\qquad H_Z\le qH_U,\\
 H_U&\le H_W+\max\{1,p-1\}H_V,\\
 H_V&\le C_R\delta_j+\big(H_Z+\max\{1,q-1\}H_U\big)
              \sup_x\frac{[\Gamma*(f_V\ind_{B_R^c})](x)}{V(x)}\,.
\end{align*}
In the last inequality we split the integral for~$V$ at~$\partial B_R$. On~$B_R$ the positive minima of~$U,Z$ give~$(f_V-z_ju_j^{q-1})_+\le C_R\delta_j f_V$. On the complement we use the global bounds for the negative parts of the relative differences. By~\eqref{small} with~$E=B_R^c$, the supremum in the last line tends to zero as~$R\to\infty$. Fix~$R$ so large that
\begin{equation*}
 \big(p+\max\{1,p-1\}\big)\big(q+\max\{1,q-1\}\big)
 \sup_x\frac{[\Gamma*(f_V\ind_{B_R^c})](x)}{V(x)}<\tfrac12\,.
\end{equation*}
Substituting the first three inequalities into the last gives~$H_V\le 2C_R\delta_j$ and hence
\begin{equation}\label{ae-lower}
 H_U+H_V+H_W+H_Z\le C\delta_j\,.
\end{equation}
If~$\delta_j=0$, all four profiles dominate the corresponding reference profiles. Equality of the first Newton potentials at zero and strict positivity of~$\Gamma$ then give~$w_jv_j^{p-1}=WV^{p-1}$ almost everywhere. Since~$w_j\ge W>0$ and~$v_j\ge V>0$, we obtain~$v_j=V$ by continuity and hence~$u_j=U$ by the first Newton representation, a contradiction. Thus~$0<\delta_j<\infty$. At this stage we do not know that~$\delta_j\to0$.

Set
\begin{equation*}
 (\phi_j,\psi_j,\eta_j,\zeta_j)
  =\delta_j^{-1}(u_j-U,v_j-V,w_j-W,z_j-Z)
\end{equation*}
and write the corresponding source differences as
\begin{equation*}
 (A_j,B_j,\widehat A_j,\widehat B_j)=\delta_j^{-1}
 \big(w_jv_j^{p-1}-f_U,\ z_ju_j^{q-1}-f_V,\ v_j^p-V^p,\ u_j^q-U^q\big)\,.
\end{equation*}
Thus
\begin{equation}\label{ae-diff}
 (\phi_j,\psi_j,\eta_j,\zeta_j)
 =(\Gamma*A_j,\Gamma*B_j,I_\alpha*\widehat A_j,I_\beta*\widehat B_j)\,.
\end{equation}
By~\eqref{ae-lower} and the power inequality above, the negative parts of the four sources are bounded by fixed multiples of~$f_U,f_V,V^p,U^q$, respectively. For each convolution~$J*S_j$ in~\eqref{ae-diff}, the normalization gives~$|(J*S_j)(0)|\le1$. Thus~$(J*|S_j|)(0)\le1+2(J*(S_j)_-)(0)$, and the four majorants are integrable against their respective kernels at zero. Summing gives
\begin{equation}\label{ae-tail}
 \int_{\R^N}\big(\Gamma(x)(|A_j|+|B_j|)+I_\alpha(x)|\widehat A_j|+I_\beta(x)|\widehat B_j|\big)\,dx\le C\,.
\end{equation}

\smallskip
\noindent\emph{The limiting equations.}
Estimate~\eqref{ae-tail} gives uniform local~$L^1$ bounds for the four sources, since each kernel has a positive lower bound on bounded sets. It also gives uniform local~$L^1$ bounds for their potentials. Indeed, on~$B_L$ the integral over~$B_{2L}^c$ is uniformly bounded by comparison with the kernel at zero. For the integral over~$B_{2L}$, local integrability of the kernel and the local~$L^1$ bound on the source give
\begin{equation*}
 \int_{B_L}\!\int_{B_{2L}}J(x-y)|S_j(y)|\,dy\,dx
 \le \left(\int_{B_{3L}}J\right)\int_{B_{2L}}|S_j|\le C_L\,.
\end{equation*}

For~$m>0$ we have
\begin{equation*}
 \frac{v_j^m-V^m}{\delta_j}
 =m\psi_j\int_0^1\big((1-t)V+tv_j\big)^{m-1}\,dt\,.
\end{equation*}
The coefficient of~$\psi_j$ converges locally uniformly to~$mV^{m-1}$. Indeed, on each compact set~$V,v_j$ stay in a fixed compact subinterval of~$(0,\infty)$ for large~$j$. This applies to~$m=p,p-1$, even when~$p<2$, and to~$m=q,q-1$ for~$U,u_j$. Writing
\begin{equation*}
 A_j=v_j^{p-1}\eta_j+W\frac{v_j^{p-1}-V^{p-1}}{\delta_j},\qquad
 B_j=u_j^{q-1}\zeta_j+Z\frac{u_j^{q-1}-U^{q-1}}{\delta_j},
\end{equation*}
we see that on every compact set~$K$ the sum of the absolute values of the four sources is bounded by~$C_K(|\phi_j|+|\psi_j|+|\eta_j|+|\zeta_j|)$. The choice of the above expansions is useful here. Only the fixed potentials~$W,Z$ occur as coefficients, so local uniform convergence of the pair suffices for this estimate.

Choose an integer~$k>N/\min\{2,\alpha,\beta\}$. Since~$N-2$, $N-\alpha$ and~$N-\beta$ are all strictly less than~$N(1-1/k)$, all three kernels belong locally to~$L^{k/(k-1)}$. The preceding pointwise estimate gives the same local integrability exponent for the sources as for the normalized differences. Thus Young's inequality for the integral over~$B_{2L}$ improves a common~$L^r(B_{2L})$ bound for the four normalized differences to an~$L^{kr/(k-r)}(B_L)$ bound when~$1\le r<k$ and to an~$L^\infty(B_L)$ bound when~$r=k$. At each step the exterior integral remains bounded by~\eqref{ae-tail}. Starting on~$B_{2^kL}$ with exponent one, we obtain after~$i$ steps a bound on~$B_{2^{k-i}L}$ with reciprocal exponent~$1-i/k$. Thus all four normalized differences and their sources are uniformly bounded on every fixed ball.

For~$J\in\{\Gamma,I_\alpha,I_\beta\}$, the change in the integral over~$B_{2L}$ between~$x,x+h\in B_L$ is now bounded by
\begin{equation*}
 C_L\int_{B_{3L}} |J(z+h)-J(z)|\,dz\longrightarrow0
 \qquad(h\to0).
\end{equation*}
Here we use continuity of translations in~$L^1$ after restricting~$J$ to~$B_{4L}$ for~$|h|<L$. On~$|y|>2L$ we have~$|\nabla J(x-y)|\le C|y|^{-1}J(-y)$, so~\eqref{ae-tail} gives a uniform Lipschitz bound for the exterior integral. This proves equicontinuity without differentiating either Riesz kernel near the origin.

By the Arzel\`a--Ascoli theorem and a diagonal argument, a subsequence converges locally uniformly to~$(\phi,\psi,\eta,\zeta)$. For fixed~$r>N$, the interior~$W^{2,r}$ estimate for~$-\Delta\phi_j=A_j$ bounds~$\phi_j$ in~$W^{2,r}(B_L)$ in terms of the uniform bounds on~$B_{2L}$. Compact embedding gives~$\phi_j\to\phi$ in~$C^1_{\rm loc}$ after a further extraction. Uniform convergence on the fixed ball~$\overline B_R$ preserves the maximum of the four norms, which equals one by construction. Hence
\begin{equation}\label{ae-norm}
 \phi(0)=0,\qquad\nabla\phi(0)=0,\qquad
 \max_{h\in\{\phi,\psi,\eta,\zeta\}}\|h\|_{L^\infty(B_R)}=1\,.
\end{equation}
The preceding product expansions and convergence of the power coefficients give local uniform convergence of the four sources to
\begin{align*}
 A&=(p-1)WV^{p-2}\psi+V^{p-1}\eta,& \widehat A&=pV^{p-1}\psi,\\
 B&=(q-1)ZU^{q-2}\phi+U^{q-1}\zeta,& \widehat B&=qU^{q-1}\phi\,.
\end{align*}
Passing to the limit against test functions in~$-\Delta\phi_j=A_j$ and~$-\Delta\psi_j=B_j$ gives
\begin{equation*}
 -\Delta\phi=A,\qquad -\Delta\psi=B\qquad\text{in }\mathcal D'(\R^N).
\end{equation*}
We can now show that along this subsequence~$\delta_j\to0$. Otherwise we could pass to a further subsequence with~$\delta_j$ bounded away from zero. Local convergence of the original pair would give~$\phi=\psi=0$, and then~$A=B=0$. Since~$A=V^{p-1}\eta$ and~$B=U^{q-1}\zeta$ in this case, all four limits would vanish, contrary to~\eqref{ae-norm}.

Thus we have linearized the equations without assuming a local upper bound for~$w_j,z_j$ uniform in~$j$. It is the normalization on a fixed ball that allows us to estimate the divided differences before proving that~$\delta_j\to0$.

Local convergence still allows mass in the normalized sources to escape to infinity. We claim that there are constants~$d_U,d_V,d_W,d_Z\ge0$ such that
\begin{equation}\label{ae-limit}
 \begin{aligned}
 \phi&=\Gamma*A+d_U,&\qquad \psi&=\Gamma*B+d_V,\\
 \eta&=I_\alpha*\widehat A+d_W,& \zeta&=I_\beta*\widehat B+d_Z\,.
 \end{aligned}
\end{equation}
Indeed, subtract the values at zero in the four equations of~\eqref{ae-diff}. In view of~\eqref{ae-tail}, the convergence estimate at the beginning of this subsection applies to each difference. We thus obtain~\eqref{ae-limit}, with the constants determined by evaluation at zero. For example,
\begin{equation*}
 d_U=\phi(0)-(\Gamma*A)(0)
    =\lim_j\int_{\R^N}\Gamma(y)(A_j)_+(y)\,dy
        -\int_{\R^N}\Gamma(y)A_+(y)\,dy\ge0\,.
\end{equation*}
Indeed, $\Gamma(y)(A_j)_-(y)\le C\Gamma(y)f_U(y)$ and the majorant has integral~$CU(0)$. Dominated convergence for the negative parts and Fatou's lemma for the positive parts give the assertion. For the other three equations the corresponding majorants have integrals bounded by~$CV(0),CW(0),CZ(0)$, respectively.

\smallskip
\noindent\emph{Elimination of the constants.}
To test the limiting equations against the dilation mode, we first prove
\begin{equation}\label{ae-int}
 \int_{\R^N}\big(f_V|\phi|+f_U|\psi|+V^p|\eta|+U^q|\zeta|
      +V|A|+U|B|+W|\widehat A|+Z|\widehat B|\big)\,dx<\infty\,.
\end{equation}
Since~$a\le b$, Lemma~\ref{mass} gives~$f_V\in L^1$. Thus~$M_V$ in~\eqref{newt} is bounded, and integration gives~$V(x)\le C\Gamma(x)$ for~$x\ne0$. By Fatou's lemma the bound in~\eqref{ae-tail} passes to the limit and yields~$\int V|A|<\infty$. By~\eqref{ae-lower}, the negative parts of~$\phi,\psi,\eta,\zeta$ are bounded by fixed multiples of~$U,V,W,Z$, respectively. From
\begin{equation*}
 VA=(p-1)f_U\psi+V^p\eta,\qquad UB=(q-1)f_V\phi+U^q\zeta
\end{equation*}
and~$|s|+|t|\le |s+t|+2(s_-+t_-)$ for real~$s,t$, we obtain
\begin{align*}
 (p-1)f_U|\psi|+V^p|\eta|&\le V|A|+CWV^p,\\
 (q-1)f_V|\phi|+U^q|\zeta|&\le U|B|+CZU^q.
\end{align*}
Both~$WV^p$ and~$ZU^q$ are integrable by Proposition~\ref{energy}. Since~$p>1$, the first inequality gives~$\int (f_U|\psi|+V^p|\eta|)<\infty$. To apply the second inequality we still have to bound the integral of the first term on its right. For this we use~$B_-\le Cf_V$ and~$d_V\ge0$ to write
\begin{equation*}
 \Gamma*|B|=\psi-d_V+2\Gamma*B_-\le|\psi|+CV.
\end{equation*}
By Tonelli's theorem,
\begin{equation*}
 \int U|B|=\int f_U(\Gamma*|B|)
 \le\int f_U|\psi|+C\int WV^p<\infty.
\end{equation*}
The second inequality then gives~$\int(f_V|\phi|+U^q|\zeta|)<\infty$ since~$q>1$. Finally, $W|\widehat A|=p f_U|\psi|$ and~$Z|\widehat B|=q f_V|\phi|$, which proves~\eqref{ae-int}.

Let~$(\Phi,\Psi,\eta_*,\zeta_*)$ be the derivatives of the four limiting profiles under dilation, as in~\eqref{modes} and~\eqref{potdil}. Write~$A_*,B_*,\widehat A_*,\widehat B_*$ for the corresponding variations of~$f_U,f_V,V^p,U^q$. By Lemma~\ref{signed} and its proof, the dilation mode satisfies~\eqref{ae-limit} with zero constants. The absolute value of each variation is bounded by a fixed multiple of the corresponding profile or source. Expanding both sides gives the pointwise identity
\begin{align*}
 B_*\phi+A_*\psi+\frac1p\widehat A_*\eta+\frac1q\widehat B_*\zeta
 =B\Phi+A\Psi+\frac1p\widehat A\eta_*+\frac1q\widehat B\zeta_*\,.
\end{align*}
Every term is integrable by~\eqref{ae-int}. To separate the contributions of the constants, combine~\eqref{ae-limit} with the bounds on the negative parts of the sources to obtain
\begin{align*}
 0\le d_U&\le|\phi|+\Gamma*A_-\le|\phi|+CU,
 &0\le d_V&\le|\psi|+CV,\\
 0\le d_W&\le|\eta|+CW,
 &0\le d_Z&\le|\zeta|+CZ.
\end{align*}
Multiplication by~$f_V,f_U,V^p,U^q$, respectively, shows that
\begin{equation*}
 d_U f_V,\quad d_V f_U,\quad d_W V^p,\quad d_Z U^q\in L^1(\R^N).
\end{equation*}
Indeed, the terms on the right are integrable with these weights by~\eqref{ae-int} and finiteness of the interaction energies. In particular, the estimate for~$d_V f_U$ requires no integrability assumption on~$f_U$ alone.

Substitute~\eqref{ae-limit} on the left of the pointwise identity and integrate. We may transpose all four kernels since, for example,
\begin{equation*}
 \int |B_*|(\Gamma*|A|)\le C\int V|A|,\qquad
 \int |\widehat A_*|(I_\alpha*|\widehat A|)\le C\int W|\widehat A|,
\end{equation*}
and the other two integrals are bounded by~$C\int U|B|$ and~$C\int Z|\widehat B|$. For example, the first convolution term becomes~$\int A(\Gamma*B_*)=\int A\Psi$. In this way the equations for the dilation mode cancel all four convolution terms against the right-hand side. We are left with
\begin{equation}\label{ae-test}
 \int_{\R^N}\left(d_U B_*+d_V A_*+
         \frac{d_W}{p}\widehat A_*+\frac{d_Z}{q}\widehat B_*\right)dx=0.
\end{equation}

Consider the first term, for which~$B_*=(b+2)f_V+x\cdot\nabla f_V$. Take a smooth cutoff~$0\le\xi_L\le1$ equal to one on~$B_L$, supported in~$B_{2L}$ and satisfying~$|\nabla\xi_L|\le C/L$. Since~$b+2-N=-a$, integration by parts gives
\begin{equation*}
 \int \xi_L d_U B_*=-a\int \xi_L d_U f_V-\int d_U f_V\,x\cdot\nabla\xi_L.
\end{equation*}
The last integral tends to zero since~$d_U f_V\in L^1$ and~$x\cdot\nabla\xi_L$ is uniformly bounded and supported in~$B_{2L}\setminus B_L$. On the left we use~$|B_*|\le Cf_V$. For~$f_U,V^p,U^q$ the scaling exponents are~$a+2,N-c_\alpha,N-c_\beta$, respectively. Thus the same integration by parts gives the factors~$-b,-c_\alpha,-c_\beta$. In particular, for the two Riesz terms we have
\begin{align*}
 \int d_W\widehat A_*&=(pb-N)\int d_W V^p=-c_\alpha\int d_W V^p,\\
 \int d_Z\widehat B_*&=(qa-N)\int d_Z U^q=-c_\beta\int d_Z U^q\,.
\end{align*}
Keeping each constant inside its integral, we obtain from~\eqref{ae-test}
\begin{equation*}
 \int_{\R^N}\left(a d_U f_V+b d_V f_U+
       \frac{c_\alpha}{p}d_W V^p+\frac{c_\beta}{q}d_Z U^q\right)dx=0\,.
\end{equation*}
All four weights are strictly positive and the constants are nonnegative. Thus all four constants vanish.

\smallskip
\noindent\emph{Identification of the limiting perturbation.}
With the constants removed, \eqref{ae-limit} gives~$A=P\psi$, $B=Q\phi$ and~\eqref{inverse}. For~$T>2L$ the local terms of the truncated equations already agree with the full ones on~$B_L$, so
\begin{align*}
 &\|A-P(\ind_{B_T}\psi)\|_{L^\infty(B_L)}
 +\|B-Q(\ind_{B_T}\phi)\|_{L^\infty(B_L)}\\
 &\qquad\le C_L\int_{|y|>T}\big(I_\alpha(y)|\widehat A(y)|+I_\beta(y)|\widehat B(y)|\big)\,dy\longrightarrow0
\end{align*}
by~\eqref{ae-tail} and Fatou's lemma. This proves the weak formulation in Section~\ref{intro}.

By~\eqref{ae-tail} and Fatou's lemma, $\int (1+|y|)^{2-N}(|A|+|B|)(y)\,dy<\infty$. Since~$d_U=d_V=0$, the Newton representations and~\eqref{weakmeans} yield
\begin{equation*}
 \frac{1}{|B_T|}\int_{B_T}(|\phi|+|\psi|)
 \le C\int_{\R^N}(T+|y|)^{2-N}(|A|+|B|)(y)\,dy\longrightarrow0.
\end{equation*}
Here we used dominated convergence for~$T\ge1$. This proves~\eqref{absmean}.

The limiting solution satisfies~\eqref{one} by hypothesis. We can therefore apply Corollary~\ref{vanish} without using Corollary~\ref{ae-classical}. It follows that~$(\phi,\psi)$ is a linear combination of the modes in~\eqref{modes}. The equality holds everywhere by continuity. Since~$\Phi(0)=aU(0)>0$ and~$\nabla U(0)=0$, the condition~$\phi(0)=0$ eliminates the dilation. Radial symmetry and the equation give~$D^2U(0)=-(f_U(0)/N)\mathrm{Id}$, which is invertible. Hence~$\nabla\phi(0)=0$ eliminates the translations. Thus~$\phi=\psi=0$, and~\eqref{ae-limit} gives~$\eta=\zeta=0$, contrary to~\eqref{ae-norm}.
\end{proof}

\subsection{Normalized limits}\label{ae-compact}
We adapt the normalization of Guo, Niu, Tang and Wang~\cite[Proposition~2.1]{GNTW} to the critical hyperbola. We divide each component by its value at the point of rescaling. The two Riesz potentials then have different coefficients in general. Moreover, the integral outside a large ball may contribute a constant to the local limit of either potential. Since we shall have to normalize once more, we consider the system
\begin{equation}\label{ae-general}
 \begin{aligned}
 -\Delta U&=f_U=WV^{p-1},& W&=\sigma_p+d_p I_\alpha*V^p,\\
 -\Delta V&=f_V=ZU^{q-1},& Z&=\sigma_q+d_q I_\beta*U^q\,.
 \end{aligned}
\end{equation}
The subscripts~$p,q$ distinguish the equations even when the two powers coincide. In particular,~$(d_p,\sigma_p)$ and~$(d_q,\sigma_q)$ are independent pairs of coefficients. The coefficients are nonnegative constants with~$d_i+\sigma_i>0$ for~$i=p,q$. If~$d_i=0$, we omit the corresponding convolution and impose no finiteness condition on that integral. We assume that~$U,V$ are positive~$C^2$ functions on~$\R^N$ and that~$W,Z$ are finite everywhere. Define
\begin{equation*}
 M=\sqrt{f_U/U}+\sqrt{f_V/V}\,.
\end{equation*}
The notation~$M_{u,v}$ refers to this function for the pair~$(u,v)$.

We first show that every such solution satisfies~$U=\Gamma*f_U$ and~$V=\Gamma*f_V$. Indeed, Green's formula on expanding balls centered at~$x$ and monotone convergence give~$\Gamma*f_U\le U$. The potential is continuous by local boundedness of~$f_U$ and comparison of the integrand for large radii with~$|y|^{2-N}f_U(y)$. For each test function~$\varphi$, we have~$\int(\Gamma*f_U)|\Delta\varphi|\le\int U|\Delta\varphi|<\infty$. Fubini's theorem and the fundamental solution identity thus give~$-\Delta(\Gamma*f_U)=f_U$ in distributions. Hence~$U-\Gamma*f_U$ is nonnegative and harmonic, and hence constant by Liouville's theorem.

A positive constant would imply~$\inf U>0$. If~$d_q>0$, the integral defining~$Z$ would then diverge at infinity. If~$d_q=0$, the additive constant in the second potential is strictly positive. Thus we would have~$-\Delta V\ge\sigma_q(\inf U)^{q-1}>0$. The spherical mean of~$V$ at radius~$r$ would be at most~$V(0)-\sigma_q(\inf U)^{q-1}r^2/(2N)$, contradicting positivity for large~$r$. Interchanging the equations gives the representation of~$V$.

\ifdim\dimexpr\pagegoal-\pagetotal\relax<19\baselineskip\newpage\fi
\begin{lemma}\label{ae-normal}
Assume~\eqref{crit}. Let~$(u_j,v_j)$ solve~\eqref{ae-general} with~$d_p=d_q=1$ and arbitrary nonnegative constants~$\sigma_{p,j},\sigma_{q,j}$. Let~$x_j\in\R^N$, set~$\ell_j=1/M_{u_j,v_j}(x_j)$ and suppose that
\begin{equation}\label{ae-doubling}
 M_{u_j,v_j}\le 2/\ell_j\quad\text{on } B_{L_j\ell_j}(x_j),
 \qquad L_j\longrightarrow\infty\,.
\end{equation}
After passage to a subsequence,
\begin{equation}\label{ae-rescale}
 U_j(x)=\frac{u_j(x_j+\ell_j x)}{u_j(x_j)}\longrightarrow U(x),
 \qquad V_j(x)=\frac{v_j(x_j+\ell_j x)}{v_j(x_j)}\longrightarrow V(x)
 \quad\text{in } C^2_{\rm loc}\,.
\end{equation}
The limit solves~\eqref{ae-general} for some coefficients as above and satisfies~$U(0)=V(0)=M(0)=1$ and~$M\le2$. The potentials in the equations for~$(U_j,V_j)$ converge locally uniformly to~$W,Z$, with
\begin{equation}\label{ae-dlimit}
 d_p=\lim_j\ell_j^{2+\alpha}\frac{v_j(x_j)^{2p-1}}{u_j(x_j)},
 \qquad d_q=\lim_j\ell_j^{2+\beta}\frac{u_j(x_j)^{2q-1}}{v_j(x_j)}\,.
\end{equation}
Moreover, for every solution of~\eqref{ae-general} with bounded~$M$, the functions~$U,V,f_U,f_V$ are bounded and, for all~$t>0$ and~$z\in\R^N$,
\begin{align}
 t^a\inf_{B_t(z)} U+t^b\inf_{B_t(z)} V&\le C,\qquad
 t^{-b}\int_{B_t(z)} f_U+t^{-a}\int_{B_t(z)} f_V\le C,\label{ae-ball}\\
 t^{a-N}\int_{B_t(z)} U+t^{b-N}\int_{B_t(z)} V&\le C\,.\label{ae-mean}
\end{align}
The constant may depend on the coefficients of~\eqref{ae-general} and on~$\|M\|_\infty$.
\end{lemma}

\begin{proof}
\emph{Convergence of the normalized pairs.}
By~\eqref{ae-doubling}, the coefficients~$-\Delta U_j/U_j$ and~$-\Delta V_j/V_j$ lie in~$[0,4]$ on every fixed ball once~$j$ is large enough. Since~$U_j(0)=V_j(0)=1$, Harnack's inequality on a larger ball gives uniform upper and positive lower bounds on the smaller ball. Interior~$W^{2,r}$ estimates with~$r>N$ yield a subsequence converging in~$C^1_{\rm loc}$ to a strictly positive pair.

Denote the expressions inside the limits in~\eqref{ae-dlimit} by~$d_{p,j},d_{q,j}$. In the first Riesz integral the change of variables contributes a factor~$\ell_j^\alpha$, whereas in the second it contributes~$\ell_j^\beta$. Thus we have~$-\Delta U_j=W_j V_j^{p-1}$ with
\begin{equation*}
 W_j=\ell_j^2\frac{v_j(x_j)^{p-1}}{u_j(x_j)}\sigma_{p,j}
      +d_{p,j} I_\alpha*V_j^p\,,
\end{equation*}
and~$-\Delta V_j=Z_j U_j^{q-1}$, where~$Z_j$ is obtained by interchanging~$(u_j,q,\beta)$ and~$(v_j,p,\alpha)$ in the first formula. More precisely,
\begin{equation*}
 Z_j=\ell_j^2\frac{u_j(x_j)^{q-1}}{v_j(x_j)}\sigma_{q,j}
      +d_{q,j} I_\beta*U_j^q\,.
\end{equation*}
By the choice of the scale,~$\sqrt{W_j(0)}+\sqrt{Z_j(0)}=1$. Restricting the convolutions at zero to~$B_1$ and using the positive lower bounds for~$U_j,V_j$, we obtain uniform upper bounds for~$d_{p,j},d_{q,j}$. Passing to a further subsequence, we may assume that the coefficients converge as in~\eqref{ae-dlimit}, and both~$W_j(0)$ and~$Z_j(0)$ converge.

We apply the estimate at the beginning of Section~\ref{ae-iso-sec} with~$J=I_\alpha$ and~$S_j=d_{p,j}V_j^p$. These sources converge locally uniformly to~$d_pV^p$ and~$(J*S_j)(0)\le W_j(0)\le1$. Subtracting the value at zero eliminates the additive constant and gives the local uniform convergence
\begin{equation*}
 W_j(x)-W_j(0)\longrightarrow
 [I_\alpha*(d_pV^p)](x)-[I_\alpha*(d_pV^p)](0)\,.
\end{equation*}
Since the values at zero converge,~$W_j\to W$ locally uniformly, where
\begin{equation*}
 W=\sigma_p+I_\alpha*(d_pV^p),\qquad
 \sigma_p=\lim_j W_j(0)-[I_\alpha*(d_pV^p)](0)\ge0
\end{equation*}
by Fatou's lemma. Here we have kept~$d_p$ inside the convolution. If~$d_p=0$, the limiting source vanishes even when~$I_\alpha*V^p$ is infinite. Taking~$J=I_\beta$ and~$S_j=d_{q,j}U_j^q$ yields~$Z_j\to Z$ and~$\sigma_q\ge0$.

To see how the constant in the limit arises, write~$\sigma'_{p,j}=\ell_j^2 v_j(x_j)^{p-1}\sigma_{p,j}/u_j(x_j)$.
For every fixed~$T>0$, uniform convergence of the sources on~$B_T$ and local integrability of~$I_\alpha$ give
\begin{equation*}
 \lim_{j\to\infty}\int_{B_T}I_\alpha(y)d_{p,j}V_j(y)^p\,dy
 =\int_{B_T}I_\alpha(y)d_pV(y)^p\,dy\,.
\end{equation*}
Subtracting this integral from the potential at zero and then letting~$T$ tend to infinity gives
\begin{equation*}
 \sigma_p=\lim_{T\to\infty}\lim_{j\to\infty}
 \left(\sigma'_{p,j}+
 \int_{|y|>T} I_\alpha(y)d_{p,j} V_j(y)^p\,dy\right).
\end{equation*}
The inner limit exists for the sum, since it is obtained by subtraction from~$W_j(0)$. Thus at this stage we cannot identify~$\sigma_p$ with the limit of the rescaled additive constants alone. The formula for~$\sigma_q$ uses~$\ell_j^2 u_j(x_j)^{q-1}\sigma_{q,j}/v_j(x_j)$ and~$I_\beta d_{q,j}U_j^q$.

We next prove that both sequences of potentials are locally uniformly Lipschitz. To see this, take a smooth compactly supported cutoff~$0\le\chi\le1$ equal to one on~$B_{2L}$. In the local part we differentiate the source, obtaining
\begin{equation*}
 \nabla[I_\alpha*(\chi V_j^p)]
   =I_\alpha*\nabla(\chi V_j^p),\qquad
 \sup_j\|\nabla(\chi V_j^p)\|_\infty<\infty.
\end{equation*}
Since~$I_\alpha\in L^1_{\rm loc}$, the right-hand side of the convolution identity is uniformly bounded on~$B_L$, even for~$0<\alpha\le1$. For the part with~$1-\chi$ we use
\begin{equation*}
 d_{p,j}\!\int_{|y|>2L}\!|\nabla I_\alpha(x-y)|V_j(y)^p\,dy
 \le \frac C L\,d_{p,j}\!\int_{\R^N}\! I_\alpha(y)V_j(y)^p\,dy
 \le \frac C L W_j(0)\qquad(|x|\le L)\,.
\end{equation*}
Since we have retained the coefficient on both sides, the estimate is uniform even if~$d_{p,j}\to0$. The corresponding bound for~$Z_j$ uses~$I_\beta$, $d_{q,j}$ and~$U_j^q$. The positive local lower bounds on the profiles now give uniform local Lipschitz bounds for both right-hand sides, also when either power is below two. Interior Schauder estimates give uniform local~$C^{2,\theta}$ bounds for each~$0<\theta<1$, hence~\eqref{ae-rescale} and the limiting equations.

It remains to check that neither limiting potential vanishes. If~$W$ vanishes at one point, positivity of~$V$ forces~$d_p=\sigma_p=0$. Then~$U$ is positive and harmonic, so~$U\equiv1$. The Riesz integral of a positive constant is infinite, so finiteness of~$Z$ forces~$d_q=0$ and the normalization gives~$Z\equiv1$. But~$-\Delta V=1$ contradicts positivity by the spherical mean estimate above. Interchanging the components proves that~$Z$ is also strictly positive. Thus~$d_i+\sigma_i>0$ for both equations. Passing to the limit in the normalization and~\eqref{ae-doubling} gives~$M(0)=1$ and~$M\le2$.

\smallskip
\noindent\emph{Bounds for the profiles and the sources.}
We turn to an arbitrary solution of~\eqref{ae-general} with bounded~$M$. To treat both possibilities for the coefficient of each Riesz potential, set
\begin{equation*}
 r_i=\begin{cases}2i-1,&d_i>0,\\ i-1,&d_i=0,\end{cases}
 \qquad i=p,q\,.
\end{equation*}
The two quotients in the definition of~$M$ are uniformly bounded. Thus Harnack's inequality on every unit ball bounds the infima of~$U,V$ from below by fixed multiples of their values at the center. If~$d_p>0$, restricting the Riesz integral at~$x$ to~$B_1(x)$ therefore gives~$W(x)\ge C^{-1}V(x)^p$. If~$d_p=0$, then~$W=\sigma_p>0$. Applying the corresponding estimates to~$Z$ and using boundedness of~$M$, we obtain
\begin{equation*}
 V^{r_p}\le C f_U\le C' U,\qquad U^{r_q}\le C f_V\le C' V\,.
\end{equation*}
Combining the lower bound on~$f_U$ with~$V\ge C^{-1}U^{r_q}$ gives~$-\Delta U\ge c_0 U^{r_pr_q}$ and hence~$U^{r_pr_q}\le CU$. If~$r_pr_q<1$, the latter inequality bounds~$U$ away from zero, and so~$-\Delta U$ is bounded away from zero as well. This contradicts positivity by the spherical mean estimate. If~$r_pr_q=1$, testing~$-\Delta U\ge c_0 U$ against a positive first Dirichlet eigenfunction~$\varphi$ on~$B_R$ gives
\begin{equation*}
 c_0\int_{B_R}U\varphi\le\lambda_1(B_R)\int_{B_R}U\varphi+
 \int_{\partial B_R}U\partial_\nu\varphi\,dS
 \le\lambda_1(B_R)\int_{B_R}U\varphi\,.
\end{equation*}
Here~$\partial_\nu\varphi\le0$ on~$\partial B_R$. We would obtain~$c_0\le\lambda_1(B_R)=R^{-2}\lambda_1(B_1)$ for every~$R$, a contradiction. Thus~$r_pr_q>1$, and~$U^{r_pr_q}\le CU$ bounds~$U$ from above. The preceding pointwise inequalities now bound~$V,f_U,f_V$ as well.

\smallskip
\noindent\emph{Estimates on balls.}
Let~$t\ge1$. Restricting the Newton integrals to~$B_t(z)$ gives
\begin{align*}
 \inf_{B_t(z)} U&\ge C^{-1}t^{2-N}\int_{B_t(z)} f_U\ge C^{-1}t^2\inf_{B_t(z)} f_U,\\
 \inf_{B_t(z)} V&\ge C^{-1}t^{2-N}\int_{B_t(z)} f_V\ge C^{-1}t^2\inf_{B_t(z)} f_V\,.
\end{align*}
If~$d_p>0$, restricting the first Riesz integral to the same ball gives~$\inf_{B_t(z)}W\ge C^{-1}t^\alpha(\inf_{B_t(z)}V)^p$. If~$d_p=0$, we have~$t^{c_\alpha}W=t^{c_\alpha}\sigma_p\ge\sigma_p>0$.
For the second equation we similarly have~$\inf_{B_t(z)} Z\ge C^{-1}t^\beta(\inf_{B_t(z)} U)^q$ when~$d_q>0$, whereas~$t^{c_\beta}Z\ge \sigma_q>0$ when~$d_q=0$. We use the scaling identities
\begin{align*}
 (2p-1)b&=a+2+\alpha,& (p-1)b&=a+2-c_\alpha,\\
 (2q-1)a&=b+2+\beta,& (q-1)a&=b+2-c_\beta\,.
\end{align*}
In each row we use the first identity when the corresponding Riesz term is present, and the second when only the additive constant remains. In either case the preceding bounds give
\begin{equation*}
 t^a\inf_{B_t(z)} U\ge C^{-1}(t^b\inf_{B_t(z)} V)^{r_p},\qquad
 t^b\inf_{B_t(z)} V\ge C^{-1}(t^a\inf_{B_t(z)} U)^{r_q}\,.
\end{equation*}
Substituting each inequality into the other and using~$r_pr_q>1$, we obtain an upper bound for both scaled infima. The Newton lower bounds then give the two source estimates in~\eqref{ae-ball}, since~$N-2-a=b$ and~$N-2-b=a$. For~$0<t<1$ all four bounds follow from boundedness of the profiles and sources.

Finally, integrate~$U=\Gamma*f_U$ over~$B_t(z)$. For~$y\in B_{2t}(z)$ we use~$\int_{B_t(z)}\Gamma(x-y)\,dx\le Ct^2$. On each annulus~$2^kt\le|y-z|<2^{k+1}t$ with~$k\ge1$, the distance from the ball is at least~$2^{k-1}t$. Applying~\eqref{ae-ball} and summing, we obtain
\begin{equation*}
 \int_{B_t(z)} U\le C t^2(2t)^b
       +C t^N\sum_{k\ge1}(2^kt)^{2-N}(2^{k+1}t)^b
 \le C t^{N-a}\,.
\end{equation*}
The series has ratio~$2^{-a}$. For~$V=\Gamma*f_V$ the source mass grows at most as~$t^a$, so the ratio is~$2^{-b}$ and the bound is~$Ct^{N-b}$. This proves~\eqref{ae-mean}.
\end{proof}

\subsection{Gaussian averages and an extension in one variable}\label{ae-height}

We represent each of the three kernels as an integral of Gaussians. To each Gaussian we associate an average in the additional variable~$h$ at the same scale. We write~$L(x)=C_L|x|^{\gamma-N}$, where~$\gamma$ is the order of the kernel. For~$L=\Gamma,I_\alpha,I_\beta$ we have~$\gamma=2,\alpha,\beta$, respectively, with~$C_\Gamma=1/((N-2)|\mathbb S^{N-1}|)$ and~$C_{I_\alpha}=C_{I_\beta}=1$. For~$x\ne y$ we have
\begin{equation}\label{ae-gauss}
 \begin{aligned}
 L(x-y)&=\int_0^\infty k_\kappa(x,y)\,d\lambda_L(\kappa),\qquad
 k_\kappa(x,y)=e^{-\kappa|x-y|^2/2},\\
 d\lambda_L(\kappa)&=
 \frac{C_L\,\kappa^{(N-\gamma)/2-1}}{2^{(N-\gamma)/2}\Gamma((N-\gamma)/2)}\,d\kappa\,.
 \end{aligned}
\end{equation}
Here~$\Gamma(\cdot)$ in the denominator denotes the gamma function. The change of variable~$s=\kappa|x-y|^2/2$ transforms the probability measure~$k_\kappa\,d\lambda_L/L(x-y)$ into the gamma law of shape~$(N-\gamma)/2$ and rate one. Since its mean is~$(N-\gamma)/2$, we obtain
\begin{equation}\label{ae-gamma}
 \int_0^\infty \kappa|x-y|^2 k_\kappa\,d\lambda_L=(N-\gamma)L(x-y).
\end{equation}

For the height variable we use the average of Guo, Niu, Tang and Wang~\cite[Section~3.2]{GNTW}. Given~$t>0$ and~$h\ge0$, let~$S$ be the sum of a Poisson number of independent exponential random variables of mean~$t$. The count has mean~$h/t$ and is independent of the summands. The empty sum is zero, so~$\mathbb P(S=0)=e^{-h/t}$. For a bounded or nonnegative Borel function~$H$ on~$[0,\infty)$ set~$(B_tH)(h)=\mathbb E[H(S)]$ and~$B_0H=H$. Then~$(B_tH)(0)=H(0)$, and conditioning on the count gives
\begin{equation*}
 B_t(e^{-\lambda\,\cdot})(h)=e^{-\lambda h/(1+t\lambda)}
 \qquad(\lambda\ge0).
\end{equation*}
At~$t=1/\kappa$ the Poisson probabilities determine the kernel
\begin{equation}\label{ae-T}
 \pi_j(h)=e^{-\kappa h}\frac{(\kappa h)^j}{j!},\qquad
 T_\kappa(h,l)=\kappa\sum_{j\ge0}\pi_j(h)\pi_j(l).
\end{equation}
Conditional on a count of~$j\ge1$, the density of~$S$ is~$\kappa\pi_{j-1}(l)$. Thus
\begin{equation*}
 (B_{1/\kappa}H)(h)=\pi_0(h)H(0)
 +\kappa\sum_{j=1}^\infty\pi_j(h)\int_0^\infty \pi_{j-1}(l)H(l)\,dl .
\end{equation*}
The first term accounts for the atom at zero in the height average. It is in the derivative of this average that the kernel~$T_\kappa$ occurs. Since~$\sum_j\pi_j(h)=1$ and~$\int_0^\infty\pi_j(l)\,dl=1/\kappa$, this kernel is symmetric, satisfies~$0<T_\kappa\le\kappa$ and has integral one in either variable. For bounded nonincreasing~$H$, differentiation of the Poisson series gives
\begin{equation}\label{ae-Bprime}
 0\le -\partial_h B_{1/\kappa}H(h)
 =\kappa\,\mathbb E[H(S)-H(S+Y)]
 \le\kappa H(0)\quad\text{if } H\ge0 ,
\end{equation}
where~$Y$ is an independent exponential variable of mean~$1/\kappa$. Indeed, $\pi_j'=\kappa(\pi_{j-1}-\pi_j)$ with~$\pi_{-1}=0$, and the differentiated series converges locally uniformly up to~$h=0$. To identify the kernel in the derivative, observe that conditional on a count of~$j\ge0$, the sum~$S+Y$ has density~$\kappa\pi_j(l)$. Averaging over the count gives the density~$T_\kappa(h,l)$, also when~$h=0$. If~$H$ is also locally absolutely continuous, then
\begin{equation}\label{ae-BT}
 -\partial_h B_{1/\kappa}H(h)=
 \int_0^\infty T_\kappa(h,l)(-H'(l))\,dl.
\end{equation}
In fact, conditioning on~$S$ and using the exponential tail gives
\begin{equation*}
 \kappa\,\mathbb E[H(S)-H(S+Y)\mid S]
 =\int_0^\infty \kappa e^{-\kappa t}[-H'(S+t)]\,dt
 =\mathbb E[-H'(S+Y)\mid S]\,.
\end{equation*}
Since the integrands are nonnegative, Tonelli's theorem applies. Taking expectations and using the density just computed gives~\eqref{ae-BT}.

For~$t>0$ let~$Y_t$ be a centered Gaussian of variance~$t$, independent of the count and the summands defining~$S$. As in~\cite[Eq.~(3.3)]{GNTW}, for bounded Borel functions~$F$ on~$\R\times[0,\infty)$ we set
\begin{equation*}
 (P_tF)(s,h)=\mathbb E[F(s+Y_t,S)]
 =\int_{\R}\frac{e^{-y^2/(2t)}}{\sqrt{2\pi t}}\,
        \big(B_t[F(s+y,\cdot)]\big)(h)\,dy ,
 \qquad P_0F=F .
\end{equation*}

\begin{lemma}[{\cite[Lemma~3.1]{GNTW}}]\label{ae-convconv}
Let~$F$ be positive, bounded and continuous on~$\R\times[0,\infty)$, and nonincreasing in~$h$. Assume that
\begin{equation*}
 (s,\zeta)\longmapsto\log F(s,\zeta-s^2/2)
 \quad\text{is convex on }\ \{(s,\zeta)\in\R^2:\zeta\ge s^2/2\}.
\end{equation*}
Then for every~$t>0$, $P_tF$ is positive, bounded and continuous on~$\R\times[0,\infty)$, and nonincreasing in~$h$. Moreover,
\begin{equation*}
 (s,\zeta)\longmapsto\log (P_tF)(s,\zeta-s^2/2)
 \quad\text{is convex on }\ \{(s,\zeta)\in\R^2:\zeta\ge s^2/2\}.
\end{equation*}
\end{lemma}

\begin{proof}
We give the proof of~\cite[Lemma~3.1]{GNTW}, considering the minimum of a weighted second directional derivative. Positivity and the supremum bound follow from the definition as an expectation. Coupling the counts at two heights by adding an independent Poisson increment proves monotonicity, and conditioning on the count gives continuity by locally uniform convergence of the series.

\smallskip
\noindent\emph{Regularization and evolution.}
It suffices to work with smooth data whose derivatives, including the function itself, are bounded by~$C_{ij}e^{-c(h+s^2/2)}$ for some~$c>0$. To see this, average~$F(s+y,h+z)$ against a nonnegative smooth kernel of integral one supported compactly in~$(-\varepsilon,\varepsilon)\times(0,\varepsilon)$, and multiply by~$e^{-\varepsilon(h+s^2/2)}$. The translation in the tilted coordinates is
$(s,\zeta)\mapsto(s+y,\zeta+sy+y^2/2+z)$, which is affine and preserves the domain. H\"older's inequality for the average and the affine logarithm of the multiplier preserve convexity of the logarithm. The approximations are also nonincreasing in height. Moving derivatives onto the kernel gives the asserted bounds with~$c=\varepsilon/2$. These approximations converge pointwise everywhere, including at height zero, and are bounded by~$\|F\|_\infty$. We may therefore pass to the limit in the convexity inequality by bounded convergence at each of the three arguments.

For such data set~$u=P_tF$. Let~$S_j$ be~$S$ augmented by~$j$ independent exponentials of mean~$t$, independent also of~$Y_t$. For~$t>0$ one has
\begin{equation*}
 \partial_s^i\partial_h^j u(t,s,h)=
 \mathbb E[(\partial_s^i\partial_h^j F)(s+Y_t,S_j)].
\end{equation*}
Indeed, differentiation of the Poisson probabilities in~$h$ gives the difference between the expectations with and without one additional summand, divided by~$t$. For an exponential~$X$ of mean~$t$, integration by parts gives
$\mathbb E[H(z+X)-H(z)]/t=\mathbb E H'(z+X)$ for bounded smooth~$H$ with bounded derivative. Iteration gives the formula up to~$h=0$ with right derivatives there. These derivatives are continuous in~$t>0$ by conditioning and rescaling the random variables. They converge locally uniformly to the initial derivatives as~$t\downarrow0$, since~$\mathbb E(S-h)^2=2ht$ and both the Gaussian increment and the extra summands converge to zero in mean square.

The Laplace formula for~$B_t$ gives the semigroup law by uniqueness of Laplace transforms, since the maps~$\lambda\mapsto\lambda/(1+t\lambda)$ compose by adding their times. Independence and Gaussian addition give the same law for~$P_t$. For a small time~$\delta>0$, the centered height increment has mean zero, variance~$2h\delta$ and fourth moment~$12h^2\delta^2+24h\delta^3$, by expansion of~$\exp(h\lambda^2\delta/(1+\lambda\delta))$ at~$\lambda=0$. The spatial increment is independent with variance~$\delta$ and fourth moment~$3\delta^2$. By H\"older's inequality the third absolute moments are bounded by the three-quarter powers of the corresponding fourth moments. Thus Taylor's formula with bounded third derivatives has expected remainder~$O(\delta^{3/2})$ on bounded height intervals. Applying it to~$P_\delta u(t)$ and~$P_\delta u(t-\delta)$, respectively, gives the right and left time derivatives. The first-order terms and the mixed second-order term have zero expectation. We obtain
\begin{equation*}
 u_t=\tfrac12 u_{ss}+h u_{hh}\qquad(h\ge0).
\end{equation*}
The derivative bounds proved above allow us to integrate this identity in time and differentiate the result in space and height up to the boundary.

\smallskip
\noindent\emph{Convexity at interior and boundary minima.}
For~$d>0$ write~$r(t,s,\zeta)=\log(d+u(t,s,\zeta-s^2/2))$. Its initial data are convex by H\"older's inequality. With derivatives now taken in~$(s,\zeta)$, put
\begin{equation*}
 A=\begin{pmatrix}1/2&s/2\\s/2&\zeta\end{pmatrix},\qquad
 \mathcal L=\tfrac12\partial_{ss}+s\partial_{s\zeta}
                   +\zeta\partial_{\zeta\zeta}+\tfrac12\partial_\zeta .
\end{equation*}
Since~$\det A=(\zeta-s^2/2)/2$, we have~$A\ge0$. The equation for the logarithm becomes~$r_t=\mathcal Lr+\nabla r^T A\nabla r$. For a constant unit vector~$e=(e_1,e_2)$ write~$H=r_{ee}$. Since~$\partial_e A=(e\otimes e_\zeta+e_\zeta\otimes e)/2$ with~$e_\zeta=(0,1)$, differentiation twice gives
\begin{align*}
 H_t={}&\mathcal L H+2H_\zeta+2(A\nabla r)\cdot\nabla H
    +2(\nabla r_e)^T A\nabla r_e
    +2H r_\zeta+2r_e r_{e\zeta}.
\end{align*}
The term~$2H_\zeta$ comes from differentiating the affine second-order coefficients in~$\mathcal L$. Indeed, the terms in which a derivative falls on a second-order coefficient sum to
\begin{equation*}
 2\sum_{i,j=1}^2(\partial_e A_{ij})\partial_{ij}r_e
 =2\partial_\zeta r_{ee}\,.
\end{equation*}

Fix~$T>0$. For~$0\le t\le T$ the derivative formula, $S_j\ge S$ and the two exponential averages bound each derivative of~$u$ in~$(s,h)$ by~$C_{ij}e^{-c\zeta/(1+cT)}$. Indeed, the Gaussian average of~$e^{-c(s+Y_t)^2/2}$ is~$(1+ct)^{-1/2}e^{-cs^2/(2(1+ct))}$. Since~$s^2\le2\zeta$ and~$d+u\ge d$, the first two derivatives of~$r$ in the tilted coordinates vanish uniformly as~$\zeta\to\infty$.

Choose~$C>4\sup|\nabla r|$ on this time interval. If~$e^{-Ct}H$ ever takes a negative value, the uniform decay just proved shows that it attains a negative minimum over time, space and unit directions. By convexity of the initial data this occurs at a time~$t>0$. There~$H_t\le CH$ (using the left derivative at~$T$), and the minimizing direction is an eigenvector of the Hessian, so that~$\nabla r_e=He$. In the interior, $\nabla H=0$ and~$\mathcal LH\ge0$. On~$\zeta=s^2/2$ the restriction to the boundary has zero first and nonnegative second derivative. Hence
\begin{equation*}
 (\partial_s+s\partial_\zeta)H=0,\qquad
 \mathcal LH=\tfrac12(\partial_s+s\partial_\zeta)^2H\ge0,\qquad H_\zeta\ge0,
\end{equation*}
the last sign following by moving vertically into the domain. On the boundary the range of~$A$ is spanned by the tangent vector~$(1,s)$, so~$(A\nabla r)\cdot\nabla H=0$ there as well. The differential identity implies
\begin{equation*}
 CH\ge H_t\ge 2H(r_\zeta+e_2r_e)>CH,
\end{equation*}
where the strict inequality follows from~$H<0$ and the choice of~$C$. Thus the Hessian is nonnegative. Convexity extends from the interior by continuity. Letting~$d\downarrow0$ and then removing the regularization proves the lemma.
\end{proof}

We now extend a solution of~\eqref{ae-general} with bounded~$M$ to positive heights. For~$L\in\{\Gamma,I_\alpha,I_\beta\}$ and a nonnegative Borel source~$F$ on~$\R^N\times[0,\infty)$, define
\begin{equation*}
 (\mathcal A_L F)(x,h)
 =\int_{\R^N}\int_0^\infty k_\kappa(x,y)
 (B_{1/\kappa}F_y)(h)\,d\lambda_L(\kappa)\,dy,
 \qquad F_y(l)=F(y,l).
\end{equation*}
In~\cite[Eqs.~(4.3)--(4.4) and Lemma~4.1]{GNTW} the four sources carry a factor~$e^{-\ell h}$ with~$\ell>0$. We omit this factor in the iteration and deduce decay in~$h$ from~\eqref{ae-mean}. The two orders enter through the measures~$d\lambda_{I_\alpha}$ and~$d\lambda_{I_\beta}$, with the same height average for a given~$\kappa$. As in~\eqref{ae-general}, a term with zero coefficient is omitted. The extension equations are
\begin{equation}\label{ae-extension}
 \begin{aligned}
 U&=\mathcal A_\Gamma f_U, & W&=\sigma_p+d_p\mathcal A_{I_\alpha}(V^p), & f_U&=WV^{p-1},\\
 V&=\mathcal A_\Gamma f_V, & Z&=\sigma_q+d_q\mathcal A_{I_\beta}(U^q), & f_V&=ZU^{q-1}.
 \end{aligned}
\end{equation}
We write~$F(x)=F(x,0)$ for boundary values and denote the interaction energy of the boundary solution in~$B_R$ by
\begin{equation*}
 E(R)=\int_{B_R}(ZU^q+WV^p)\,dx .
\end{equation*}

\begin{lemma}\label{ae-ext}
Let~$(U,V)$ solve~\eqref{ae-general} with bounded~$M$. Then~\eqref{ae-extension} admits a positive continuous solution with the prescribed boundary values~$U,V,W,Z$. Each~$F\in\{U,V,W,Z,f_U,f_V,V^p,U^q\}$ is nonincreasing in~$h$ and satisfies
\begin{equation}\label{ae-tilted}
 (x,\zeta)\longmapsto \log F(x,\zeta-|x|^2/2)
 \quad\text{is convex on }\{\zeta\ge |x|^2/2\}.
\end{equation}
Moreover, uniformly in $x$ for $h>0$,
\begin{equation}\label{ae-decay}
 U(x,h)\le C h^{-a/2},\qquad V(x,h)\le C h^{-b/2}.
\end{equation}
For $R,H>0$ we have
\begin{equation}\label{ae-high}
 \int_{B_{2R}}\big((ZU^q)(x,H)+(WV^p)(x,H)\big)\,dx
 \le C\big((R/\sqrt H)^a+(R/\sqrt H)^b\big).
\end{equation}
\end{lemma}

\begin{proof}
\emph{Construction and boundary values.}
For~$F=U,V,W,Z$ set~$F^{[0]}(x,h)=F(x)\ind_{\{h=0\}}$. At step~$j\ge0$ form the four sources
\begin{equation*}
 W^{[j]}(V^{[j]})^{p-1},\qquad Z^{[j]}(U^{[j]})^{q-1},\qquad
 (V^{[j]})^p,\qquad (U^{[j]})^q
\end{equation*}
and use them in~\eqref{ae-extension} to obtain the four profiles at step~$j+1$. The Poisson series and Tonelli's theorem give joint measurability at each step. Since~$(B_{1/\kappa}H)(0)=H(0)$, the Newton representations and~\eqref{ae-gauss} preserve the prescribed boundary values. Coupling the Poisson counts by independent increments shows that~$B_{1/\kappa}$ preserves monotonicity in~$h$. All powers are positive and all coefficients are nonnegative, so every iterate is nonincreasing in~$h$. At height zero the first iterate agrees with the initial data and at positive heights it dominates them. Since the iteration preserves order, we have
\begin{equation*}
 0\le F^{[j]}(x,h)\le F^{[j+1]}(x,h)\le F(x).
\end{equation*}
Monotone convergence in the height average and in the two remaining integrals shows that the pointwise limits solve~\eqref{ae-extension}.

\smallskip
\noindent\emph{The first iterate.}
Since the initial sources vanish for~$h>0$, we cannot yet apply Lemma~\ref{ae-convconv}. We first use the atom~$\mathbb P(S=0)=e^{-\kappa h}$ at~$t=1/\kappa$. For example,
\begin{equation*}
 U^{[1]}(x,h)=\int_{\R^N}\int_0^\infty
 k_\kappa(x,y)e^{-\kappa h}f_U(y)\,d\lambda_\Gamma(\kappa)\,dy .
\end{equation*}
The other three formulas have the same form, with the appropriate coefficients and additive constants. Thus all four first iterates are strictly positive, since~$d_i+\sigma_i>0$ for~$i=p,q$. The boundary data are continuous. In particular,
\begin{equation*}
 W=\frac{-\Delta U}{V^{p-1}},\qquad Z=\frac{-\Delta V}{U^{q-1}}
 \quad\text{at }h=0 .
\end{equation*}
For each of the four profiles, Fatou's lemma gives
\begin{equation*}
 F(x_0)=F^{[1]}(x_0,0)\le
 \liminf_{(x,h)\to(x_0,0)}F^{[1]}(x,h).
\end{equation*}
Since~$F^{[1]}(x,h)\le F^{[j]}(x,h)\le F(x)$ for~$j\ge1$, joint continuity at the boundary follows for every such iterate and for the limit.

Writing~$\zeta=h+|x|^2/2$, we have
\begin{equation*}
 \log\big(k_\kappa(x,y)e^{-\kappa h}\big)
 =-\kappa\zeta+\kappa x\cdot y-\kappa|y|^2/2 .
\end{equation*}
This expression is affine in~$(x,\zeta)$. H\"older's inequality preserves log-convexity under positive integration whenever the resulting function is finite. By including a constant as one more summand, we see that the addition of a nonnegative constant also preserves log-convexity. Thus all four first iterates satisfy~\eqref{ae-tilted}. Their logarithms are finite convex functions in the indicated coordinates, which gives continuity in the interior.

\smallskip
\noindent\emph{Application of Lemma~\ref{ae-convconv}.}
Assume that the four profiles at step~$j\ge1$ satisfy~\eqref{ae-tilted}. Each source~$G$ at this step is strictly positive, continuous up to~$h=0$ and nonincreasing in~$h$. Its logarithm in the coordinates of~\eqref{ae-tilted} is a positive linear combination of the corresponding logarithms. This uses only~$p-1,q-1>0$. In the order displayed above, the four sources are bounded by
\begin{equation*}
 f_U(x),\qquad f_V(x),\qquad V(x)^p,\qquad U(x)^q ,
\end{equation*}
respectively. By Lemma~\ref{ae-normal} all four majorants are bounded on~$\R^N$. Thus we have a uniform bound for the sources in~$x,h,j$ without any global bound on~$W$ or~$Z$.

Fix a unit vector~$e$ and write~$x=z+se$, $y=z'+s'e$ with~$z,z'\in e^\perp$. For fixed~$z'$ set~$F(s',l)=G(z'+s'e,l)$. The affine map
\begin{equation*}
 (s',\xi)\longmapsto (z'+s'e,\xi+|z'|^2/2)
\end{equation*}
takes~$\xi\ge(s')^2/2$ into the domain of~\eqref{ae-tilted} and preserves the height~$l=\xi-(s')^2/2$. Thus~$F$ satisfies all the hypotheses of Lemma~\ref{ae-convconv}, including convexity on the closed domain. For each~$\kappa>0$, separation of the Gaussian gives
\begin{equation*}
 \int_{\R} k_\kappa(x,y)(B_{1/\kappa}G_y)(h)\,ds'
 =\sqrt{2\pi/\kappa}\,e^{-\kappa|z-z'|^2/2}(P_{1/\kappa}F)(s,h).
\end{equation*}
The Gaussian variance and the time in the height average are both~$1/\kappa$. The factor multiplying the average is independent of~$(s,h)$. Hence the integral is log-convex in~$(s,h+s^2/2)$ by Lemma~\ref{ae-convconv}.

For each convolution that occurs with a positive coefficient, Tonelli's theorem and monotonicity in~$h$ give
\begin{equation*}
 0<(\mathcal A_L G)(x,h)\le(\mathcal A_L G)(x,0)
 =\int_{\R^N}L(x-y)G(y,0)\,dy<\infty .
\end{equation*}
Finiteness follows from the corresponding boundary equation. We may therefore integrate in~$z'$ and~$\kappa$ and apply H\"older's inequality to retain log-convexity. Adding the nonnegative constants preserves this property as above. On the line through the point of evaluation,~$\zeta=h+s^2/2+|z|^2/2$ differs from the one-dimensional coordinate by a constant. The spatial projection of every segment in~\eqref{ae-tilted} lies in such a line, including when the projection is a single point. This proves~\eqref{ae-tilted} at step~$j+1$. Passing to the finite, strictly positive limit in the convexity inequality gives~\eqref{ae-tilted} for the limiting profiles and hence for their four sources. Finiteness of the convex logarithms again gives interior continuity.

\smallskip
\noindent\emph{Decay in the height variable.}
The midpoint of the two boundary points over~$x+y$ and~$x-y$ corresponds to height~$|y|^2/2$ over~$x$. By monotonicity and~\eqref{ae-tilted},
\begin{equation*}
 U(x,h)\le U(x,|y|^2/2)
 \le \sqrt{U(x+y)U(x-y)}\le \tfrac12(U(x+y)+U(x-y))
 \qquad(|y|\le\sqrt{2h}).
\end{equation*}
Averaging over~$B_{\sqrt{2h}}$ in~$y$, we obtain
\begin{equation*}
 U(x,h)\le\frac1{|B_{\sqrt{2h}}|}\int_{B_{\sqrt{2h}}(x)}U\,.
\end{equation*}
Applying~\eqref{ae-mean} gives~$U(x,h)\le Ch^{-a/2}$. The same argument gives~$V(x,h)\le Ch^{-b/2}$. Since~$ZU^q=Uf_V$ and~$WV^p=Vf_U$ at every height, monotonicity of the sources and~\eqref{ae-ball} yield
\begin{align*}
 \int_{B_{2R}}\big((ZU^q)(x,H)+(WV^p)(x,H)\big)\,dx
 &\le C H^{-a/2}\int_{B_{2R}}f_V+C H^{-b/2}\int_{B_{2R}}f_U\\
 &\le C\big((R/\sqrt H)^a+(R/\sqrt H)^b\big).\qedhere
\end{align*}
\end{proof}

We next derive an integral identity for the height derivatives. Write~$\dot F=-\partial_h F$. For each fixed~$x$ the extended functions are locally absolutely continuous in~$h$ up to zero. Indeed, for each potential term in~\eqref{ae-extension} with nonzero coefficient, integrate~\eqref{ae-Bprime} from zero to~$H$ and apply Tonelli's theorem to obtain
\begin{align*}
 &(\mathcal A_L G)(x)-(\mathcal A_L G)(x,H)\\
 &\quad=\int_0^H\!\int_{\R^N}\!\int_0^\infty
 k_\kappa(x,y)[-\partial_h B_{1/\kappa}G_y(h)]\,d\lambda_L(\kappa)\,dy\,dh
 \le(\mathcal A_L G)(x)\,.
\end{align*}
The boundary potential is finite, and the additive constants cancel. Thus the drop in each profile is the integral of a locally integrable function of height. Since each profile has a positive minimum on every compact height interval, the chain rule gives local absolute continuity of the products and powers as well. For nonnegative bounded nonincreasing height profiles~$F_x,G_y$ define
\begin{equation}\label{ae-J}
 J_\kappa(F_x,G_y)=\int_0^\infty F(x,h)
       [-\partial_h B_{1/\kappa}G_y(h)]\,dh
 \le F(x)G(y)\,.
\end{equation}
The bound follows from monotonicity and~$B_{1/\kappa}G_y(0)=G(y)$. For the sources in~\eqref{ae-extension}, whenever~$(\mathcal A_L G)(x,0)<\infty$, the preceding integral formula identifies the height derivative almost everywhere. Tonelli's theorem then gives
\begin{equation}\label{ae-Jrep}
 \int_0^\infty F(x,h)[-\partial_h(\mathcal A_L G)(x,h)]\,dh
 =\int_{\R^N}\int_0^\infty k_\kappa(x,y)J_\kappa(F_x,G_y)\,d\lambda_L(\kappa)\,dy .
\end{equation}
For each fixed~$x$, the bounds~$Z(x,h)\le Z(x)$ and~$W(x,h)\le W(x)$ together with~\eqref{ae-decay} imply that~$ZU^q$ and~$WV^p$ tend to zero as~$h\to\infty$. By the chain rule, the negative height derivatives of~$ZU^q/q$ and~$WV^p/p$ are
\begin{equation*}
 f_V\dot U+\frac1q U^q\dot Z,\qquad
 f_U\dot V+\frac1p V^p\dot W\,,
\end{equation*}
respectively. Adding and integrating over all positive heights, we obtain
\begin{equation}\label{ae-budget}
 \frac{(ZU^q)(x)}q+\frac{(WV^p)(x)}p
 =\int_0^\infty
 \left(f_V\dot U+f_U\dot V+\frac1q U^q\dot Z+\frac1p V^p\dot W\right)(x,h)\,dh .
\end{equation}
Integration over~$[H,\infty)$ gives the same identity with the densities on the left evaluated at height~$H$ and the lower limit on the right replaced by~$H$.

\subsection{A nonnegative remainder in the two-point estimate}

In the trace argument of~\cite[Lemma~3.2]{GNTW} we retain a nonnegative term whose vanishing will imply radial symmetry in Lemma~\ref{ae-gap}. Throughout this subsection we assume that~$F,G$ are positive, bounded and continuous on~$\R^N\times[0,\infty)$, are nonincreasing in height and satisfy~\eqref{ae-tilted}. Spatial gradients are taken at fixed height. For~$h,l>0$ set
\begin{equation*}
 \mathcal Q(F,G)=
 \frac{\big|\dot G\nabla F-\dot F\nabla G+(x-y)\dot F\dot G\big|^2}{FG},
 \qquad F=F(x,h),\quad G=G(y,l).
\end{equation*}
By~\eqref{ae-tilted} the logarithms in the new coordinates are finite and convex. Hence the profiles are locally Lipschitz in the interior. We set~$\mathcal Q=0$ where a derivative fails to exist. At differentiability points with~$\dot F,\dot G>0$ we have
\begin{equation*}
 c_F(x,h)=x+\frac{\nabla F(x,h)}{\dot F(x,h)},\qquad
 \mathcal Q(F,G)=\frac{\dot F^2\dot G^2}{FG}
       |c_F(x,h)-c_G(y,l)|^2\,,
\end{equation*}
where~$c_G$ is defined in the same way. We use the original expression for~$\mathcal Q$ when a height derivative vanishes.

We record the following consequence, which we shall use to prove radial symmetry in Lemma~\ref{ae-gap} and Proposition~\ref{ae-slow}. Suppose~$\dot F>0$ and~$c_F=x_0$ almost everywhere. In the variables~$(x,t)$ with~$t=h+|x-x_0|^2/2$, the function~$F(x,t-|x-x_0|^2/2)$ has spatial gradient
\begin{equation*}
 \nabla F(x,h)+(x-x_0)\dot F(x,h)=0
 \quad\text{almost everywhere}\,.
\end{equation*}
The change of variables has Jacobian one. For almost every~$t>0$, Fubini's theorem gives zero spatial gradient almost everywhere on~$B_{\sqrt{2t}}(x_0)$. The restriction to this ball is locally Lipschitz and hence has zero weak gradient. Since the ball is connected, the restriction is constant. For any~$x$ and~$h\ge0$, choose such levels~$t_n\downarrow h+|x-x_0|^2/2$. Both~$x$ and~$x_0$ lie in the open ball at each of these levels. Equating the values at these two points and passing to the limit by continuity up to height zero, we obtain
\begin{equation*}
 F(x,h)=F(x_0,h+|x-x_0|^2/2)\qquad(h\ge0)\,.
\end{equation*}

In particular, at height zero the value depends only on the distance to~$x_0$.

To measure the remainder, define
\begin{equation*}
 (\mathcal I_\kappa H)(h,l)=
 \frac1\kappa\int_0^\infty\int_0^\infty
 T_\kappa(u,v)H(h+u,l+v)\,du\,dv\,.
\end{equation*}
For fixed~$x,y$ we apply this operator twice in the height variables to obtain
\begin{equation*}
 D_\kappa[F,G](x,y)
 =\kappa\big(\mathcal I_\kappa^2[\mathcal Q(F,G)(x,\cdot,y,\cdot)]\big)(0,0).
\end{equation*}
Here we take the spatial gradients in~$\mathcal Q$ before fixing~$x,y$. Thus~$D_\kappa[F,G](x,y)$ also depends on these gradients, whereas~$J_\kappa(F_x,G_y)$ depends only on the two height profiles. Applying Tonelli's theorem twice, we see that the measure representing~$\mathcal I_\kappa^2$ at~$(0,0)$ has density
\begin{equation*}
 \int_0^h\!\int_0^l
 \frac{T_\kappa(u,v)}{\kappa}
 \frac{T_\kappa(h-u,l-v)}{\kappa}\,dv\,du .
\end{equation*}
Since~$0<T_\kappa\le\kappa$, this density is strictly positive for~$h,l>0$ and bounded above by~$hl$. We allow the integral defining~$D_\kappa$ to be infinite at this stage.

\begin{lemma}\label{ae-trace}
Let~$F,G$ satisfy the hypotheses above. For every~$\kappa>0$ and~$0\le\chi\in C_c^\infty(\R^N)$ one has
\begin{align}
 &\iint k_\kappa(x,y)\chi(x)
 \big[D_\kappa[F,G](x,y)+N J_\kappa(F_x,G_y)+N J_\kappa(G_y,F_x)\big]\,dx\,dy
 \notag\\
 &\quad\le\iint k_\kappa(x,y)F(x)G(y)
 \left[\kappa|x-y|^2\chi(x)+2|x-y|\,|\nabla\chi(x)|
           +\kappa^{-1}|\Delta\chi(x)|\right]dx\,dy .\label{ae-tp}
\end{align}
\end{lemma}

\begin{proof}
\emph{The trace inequality.}
We first assume that~$F,G$ are smooth up to height zero and that they and all their derivatives decay exponentially in~$|x|^2+h$ and~$|y|^2+l$, respectively. Write~$A=-\partial_h$ and~$B=-\partial_l$. For each~$i$ set
\begin{equation*}
 H_F=\begin{pmatrix}F_{x_ix_i}+AF&A F_{x_i}\\ A F_{x_i}&A^2F\end{pmatrix},
 \quad v_F=\binom{F_{x_i}}{AF},\qquad
 S_i=\begin{pmatrix}0&1\\-1&x_i-y_i\end{pmatrix}.
\end{equation*}
Define~$H_G,v_G$ by replacing~$F,x_i,A$ with~$G,y_i,B$. For~$h>0$ consider the variation~$(x+se_i,h-t-s^2/2)$ near~$(s,t)=(0,0)$. Its last coordinate in~\eqref{ae-tilted} is
\begin{equation*}
 h-t-s^2/2+|x+se_i|^2/2=h+|x|^2/2+x_i s-t\,.
\end{equation*}
The variation is therefore affine in the new coordinates. By convexity, the Hessian of~$\log F(x+se_i,h-t-s^2/2)$ at~$(0,0)$ is nonnegative, which gives~$H_F\ge v_Fv_F^T/F$. The same argument gives~$H_G\ge v_Gv_G^T/G$. Both~$S_i H_G S_i^T$ and~$S_i^T v_Fv_F^T S_i$ are positive semidefinite. Since the trace of a product of positive semidefinite matrices is nonnegative, we may apply the two inequalities successively to obtain
\begin{equation*}
 \operatorname{tr}(H_F S_i H_G S_i^T)
 \ge \frac{(v_F^T S_i v_G)^2}{FG}.
\end{equation*}
Summing the right-hand sides over~$i$ gives~$\mathcal Q(F,G)$, since
\begin{equation*}
 v_F^T S_i v_G=F_{x_i}\dot G-\dot F G_{y_i}+(x_i-y_i)\dot F\dot G\,.
\end{equation*}
By the derivative bounds, the sum of the traces is at most
\begin{equation*}
 C(1+|x-y|^2)e^{-\delta(|x|^2+|y|^2+h+l)}
\end{equation*}
for some~$\delta>0$. Multiplication by~$hl$ preserves integrability. In view of the bound on the height density, this controls the quotient in~$\mathcal Q$ without a uniform lower bound on~$FG$. Each term in the expansion of the trace admits the same integrable bound after the height integrations. Thus Fubini's theorem and the integrations by parts below apply at fixed~$\kappa$. The constants in this argument may depend on the smooth data.

\smallskip
\noindent\emph{Integration by parts in the spatial variables.}
Write~$Y_i=B\partial_{x_i}-A\partial_{y_i}$ and~$D=AB+\kappa(A+B)$. Expanding the trace on the left gives
\begin{equation*}
 \left[Y_i^2+2(x_i-y_i) ABY_i+(x_i-y_i)^2 A^2B^2+AB(A+B)\right](FG),
\end{equation*}
where~$Y_i$ differentiates only~$FG$. Multiplication by~$k_\kappa\chi(x)$ and integration by parts in~$x,y$ give
\begin{equation*}
 \iint k_\kappa
 \big[\chi((x_i-y_i)^2D^2-(A+B)D)-2(x_i-y_i)(\partial_i\chi)BD
                         +(\partial_{ii}\chi)B^2\big](FG)\,dx\,dy .
\end{equation*}
Indeed, the first derivatives of the Gaussian in the two variables have opposite signs,
\begin{equation*}
 \partial_{x_i}k_\kappa=-\partial_{y_i}k_\kappa
 =-\kappa(x_i-y_i)k_\kappa\,.
\end{equation*}
Thus the coefficient of~$\chi$ before collecting terms is
\begin{equation*}
 (\kappa^2(x_i-y_i)^2-\kappa)(A+B)^2
 +2(\kappa (x_i-y_i)^2-1)AB(A+B)+(x_i-y_i)^2 A^2B^2+AB(A+B).
\end{equation*}
The coefficient of~$\partial_i\chi$ is
\begin{equation*}
 -2\kappa(x_i-y_i)B(A+B)-2(x_i-y_i)AB^2=-2(x_i-y_i)BD\,.
\end{equation*}
Only~$B^2\partial_{x_ix_i}$ contributes to the coefficient of~$\partial_{ii}\chi$.

\smallskip
\noindent\emph{Integration in the height variables.}
The terms containing~$D$ can be evaluated exactly. We claim that~$\mathcal I_\kappa D$ is the identity on the smooth functions under consideration. For a smooth exponentially decaying~$\varphi$, integration by parts with the Poisson weights in~\eqref{ae-T} gives, with~$\pi_{-1}=0$,
\begin{equation*}
 \int_0^\infty \pi_j(u)(-\partial_u+\kappa)\varphi(h+u)\,du
 =\ind_{\{j=0\}}\varphi(h)
 +\kappa\int_0^\infty \pi_{j-1}(u)\varphi(h+u)\,du .
\end{equation*}
Apply this identity in both variables to a smooth~$H$ with exponentially decaying derivatives, including~$H$ itself. Sum the products of the two Poisson weights first over~$0\le j\le n$. For~$j=0$ only the two boundary evaluations remain, giving~$H(h,l)$. For the other terms both indices decrease by one, so the remaining sum runs from~$0$ to~$n-1$. Passing to the limit gives
\begin{equation*}
 \mathcal I_\kappa(A+\kappa)(B+\kappa)H=H+\kappa^2\mathcal I_\kappa H\,.
\end{equation*}
Since~$D=(A+\kappa)(B+\kappa)-\kappa^2$, this proves~$\mathcal I_\kappa D H=H$. Absolute convergence of the series of integrals follows from
\begin{equation*}
 \int_0^\infty\!\!\int_0^\infty
 \frac{T_\kappa(u,v)}{\kappa}
 \big|(A+\kappa)(B+\kappa)H(h+u,l+v)\big|\,du\,dv<\infty\,,
\end{equation*}
by~$T_\kappa\le\kappa$. Applying the same bound to derivatives of~$H$ justifies commutation with~$A,B$. In particular, $\mathcal I_\kappa^2D^2H=H$ and~$\mathcal I_\kappa^2DH=\mathcal I_\kappa H$.

Apply~$\kappa\mathcal I_\kappa^2$ to the integrated trace inequality, evaluate at~$(0,0)$ and sum over~$i$. By~\eqref{ae-BT} and the symmetry of~$T_\kappa$,
\begin{equation*}
 \kappa\mathcal I_\kappa((A+B)(FG))(0,0)
     =J_\kappa(F_x,G_y)+J_\kappa(G_y,F_x).
\end{equation*}

Indeed, the contribution of~$B$ is
$\int_0^\infty F(x,h)\int_0^\infty T_\kappa(h,l)\dot G(y,l)\,dl\,dh$.
Interchanging~$F$ and~$G$ gives the term containing~$A$. In both terms the kernel is the density of the sum with one additional exponential variable. The average~$B_{1/\kappa}$ itself includes the atom at zero.
Thus, with the height operators on the right evaluated at~$(0,0)$,
\begin{align*}
 &\iint k_\kappa\chi\big[D_\kappa[F,G](x,y)
          +N J_\kappa(F_x,G_y)+N J_\kappa(G_y,F_x)\big]\,dx\,dy\\
 &\ \le\iint k_\kappa\big[
    \kappa|x-y|^2\chi F(x)G(y)
     -2(x-y)\cdot\nabla\chi\,\kappa\mathcal I_\kappa B(FG)\\
 &\hspace{42mm}
     +(\Delta\chi)\,\kappa\mathcal I_\kappa^2 B^2(FG)\big]\,dx\,dy .
\end{align*}
The coefficient of~$\partial_{ii}\chi$ is independent of~$i$, so we first sum to obtain~$\Delta\chi$ and then take absolute values. For the terms involving derivatives of~$\chi$ we use
\begin{equation*}
 0\le\kappa\mathcal I_\kappa B(FG)\le FG,\qquad
 0\le\kappa^2\mathcal I_\kappa^2 B^2(FG)\le FG.
\end{equation*}
Indeed, $D-\kappa B=AB+\kappa A$ and
\begin{equation*}
 D^2-\kappa^2B^2=A^2B^2+2\kappa(A^2B+AB^2)+\kappa^2(A^2+2AB).
\end{equation*}
The functions~$F,G$ are nonincreasing in height. They are also convex in height by log-convexity along each vertical line. Hence each monomial on the right is nonnegative on~$FG$, as are~$B(FG)$ and~$B^2(FG)$. Applying~$\mathcal I_\kappa$ and~$\mathcal I_\kappa^2$ to the respective differences gives the two bounds and proves~\eqref{ae-tp} for smooth data.

\smallskip
\noindent\emph{Passage to the limit.}
For general~$F,G$ we use the regularization of~\cite[Eq.~(3.5)]{GNTW} in~$N$ spatial dimensions,
\begin{equation}\label{ae-tiltsmooth}
 F_\varepsilon(x,h)=e^{-\varepsilon(h+|x|^2/2)}
 \iint F(x+y,h+z)\varphi_\varepsilon(y,z)\,dy\,dz\,,
\end{equation}
and likewise for~$G$. Take~$0\le\varphi_\varepsilon\in C_c^\infty(B_\varepsilon\times(0,\varepsilon))$ of integral one. In the variables of~\eqref{ae-tilted} each translation is the affine map
\begin{equation*}
 (x,\zeta)\mapsto(x+y,\zeta+x\cdot y+|y|^2/2+z)\,.
\end{equation*}
Thus H\"older's inequality and the factor~$e^{-\varepsilon\zeta}$ preserve~\eqref{ae-tilted}. The regularizations remain nonincreasing in height. Transferring derivatives to the mollifier gives smoothness up to~$h=0$ and, with the exponential factor, the required decay of every derivative.

The approximations are bounded by the respective suprema and converge locally uniformly up to height zero. Their logarithms in~\eqref{ae-tilted} converge locally uniformly in the interior. At a differentiability point of the limit, each partial derivative of the convex approximants lies between its backward and forward difference quotients. Letting first~$\varepsilon$ and then the increment tend to zero gives convergence of the derivatives in the new coordinates. The chain rule gives the same convergence in the original variables. The change of variables has Jacobian one, so~$\mathcal Q(F_\varepsilon,G_\varepsilon)\to\mathcal Q(F,G)$ almost everywhere at positive heights.

Fix~$\kappa>0$. Since the height measure defining~$D_\kappa$ has a density, the almost everywhere convergence just obtained holds also for the product of this measure with Lebesgue measure in the spatial variables. For~$J_\kappa$, bounded convergence in the expectation in~\eqref{ae-Bprime} gives pointwise convergence of the integrand in~\eqref{ae-J}, including the contribution of~$S=0$. Fatou's lemma applied to the three nonnegative integrands bounds the left-hand side of~\eqref{ae-tp} by the lower limit of the corresponding regularized integrals. On the right a majorant is
\begin{equation*}
 C_{\kappa,\chi}\|F\|_\infty\|G\|_\infty\,
 \ind_{\operatorname{supp}\chi}(x)(1+|x-y|^2)e^{-\kappa|x-y|^2/2},
\end{equation*}
which is integrable in~$(x,y)$. Dominated convergence on the right now proves~\eqref{ae-tp}. This argument requires neither convergence of derivatives at height zero nor a uniform estimate in~$\kappa$.
\end{proof}

We emphasize that Fatou's lemma gives only a one-sided estimate here. In general, the limit of the regularized integrals need not equal~$J_\kappa(F_x,G_y)$. For example, take~$F=G=1$. Then~$J_\kappa(F_x,G_y)=0$. On the other hand, the identity~$B_{1/\kappa}(e^{-\varepsilon\,\cdot})(h)=e^{-\kappa\varepsilon h/(\kappa+\varepsilon)}$ gives the following formula for the regularizations in~\eqref{ae-tiltsmooth}
\begin{equation*}
 J_\kappa((F_\varepsilon)_x,(G_\varepsilon)_y)
 =e^{-\varepsilon(|x|^2+|y|^2)/2}
   \frac{\kappa}{2\kappa+\varepsilon}\longrightarrow\frac12 .
\end{equation*}
Thus even for bounded data, convergence on each compact interval of heights does not suffice for convergence of the integrals over the whole half-line.

\subsection{A sublinear bound on the remainder}\label{ae-bounds}

Suppose that~\eqref{ae-general} holds and~$M$ is bounded. We apply Lemma~\ref{ae-trace} to the Newton interaction and to each of the two Riesz interactions. The critical relation reduces the terms of order~$E(2R)$ to a difference of two integrals with the same cutoff. We estimate this difference by means of the Newton kernel, keeping the remainder from the~$U^q$ interaction.

For a ball~$B$ and~$s>0$ set
\begin{equation}\label{ae-defect}
 \mathcal D(B,s)=
 \iint_{B\times B}\int_s^\infty
 k_\kappa(x,y)D_\kappa[U^q,U^q](x,y)\,d\lambda_{I_\beta}(\kappa)\,dx\,dy .
\end{equation}
If~$d_i=0$, we omit the corresponding interaction before integrating. In particular, when~$d_q=0$ no term involving~$\mathcal D$ is included in~\eqref{ae-sub} or in its proof.

\begin{lemma}\label{ae-quant}
Let~$(U,V)$ solve~\eqref{ae-general} with bounded~$M$, and use the extension of Lemma~\ref{ae-ext}. For~$R,\Lambda\ge1$ we have, omitting the first term when~$d_q=0$,
\begin{align}
 &\frac{d_q}{2q}\mathcal D(B_R,\Lambda/R^2)
 +\int_{B_R}\left(\frac{c_\beta\sigma_q}{q}U^q+\frac{c_\alpha\sigma_p}{p}V^p\right)\notag\\
 &\hspace{34mm}\le C\big(\Lambda^{-1/2} E(2R)+\Lambda^N\big)\,.\label{ae-sub}
\end{align}
In particular, taking~$\Lambda=(2+E(2R))^{1/(4N)}$ gives an upper bound of~$C(2+E(2R))^{1-1/(8N)}$.
\end{lemma}

\begin{proof}
Choose~$\chi\in C_c^\infty(B_{2R})$ by dilating a fixed cutoff so that~$0\le\chi\le1$, $\chi=1$ on~$B_R$ and~$R|\nabla\chi|+R^2|\Delta\chi|\le C$. By Lemmas~\ref{ae-normal} and~\ref{ae-ext}, the four sources~$f_V,f_U,U^q,V^p$ are bounded at height zero and hence at every height. They satisfy~\eqref{ae-tilted}, since the products involve only positive powers. We apply Lemma~\ref{ae-trace} with
\begin{equation*}
 (L,F,G,\vartheta)=(\Gamma,f_V,f_U,1),\quad
 (I_\beta,U^q,U^q,d_q/(2q)),\quad
 (I_\alpha,V^p,V^p,d_p/(2p)).
\end{equation*}
We count the three entries with multiplicity, even if the two Riesz interactions coincide. We need no global bound on the individual potentials~$W,Z$. For each triple~$(L,F,G)$ with~$\vartheta>0$ write
\begin{equation*}
 d\omega=L(x-y)F(x)G(y)\,dx\,dy\,.
\end{equation*}
The Newton representations give the marginals~$f_VU\,dx=ZU^q\,dx$ and~$f_UV\,dy=WV^p\,dy$. For the~$q$ interaction both marginals of~$d_q\omega$ have density~$(Z-\sigma_q)U^q$, and for the~$p$ interaction both marginals of~$d_p\omega$ have density~$(W-\sigma_p)V^p$. Integrating the first marginal over~$|x|\le2R$ and the second over~$|y|\le2R$, we obtain
\begin{equation}\label{ae-marg}
 \vartheta\iint_{\min(|x|,|y|)\le 2R}d\omega\le C E(2R).
\end{equation}
The right-hand side is finite by local boundedness of the marginal densities. The total masses of the measures may still be infinite. We use Tonelli's theorem for nonnegative terms and check absolute integrability before each subtraction.

We multiply~\eqref{ae-budget} by~$N\chi$ and integrate in~$x$. By~\eqref{ae-Jrep} the right-hand side is the sum over the interactions with~$\vartheta>0$ of
\begin{equation}\label{ae-pair}
 N\vartheta\iint\int_0^\infty k_\kappa
 \big[\chi(x)J_\kappa(F_x,G_y)+\chi(y)J_\kappa(G_y,F_x)\big]
 \,d\lambda_L\,dx\,dy .
\end{equation}

Indeed, $f_V\dot U$ gives the first Newton term, and~$f_U\dot V$ gives the second after interchanging~$x,y$. For~$U^q\dot Z/q$ the two integrals agree under this interchange, so each has coefficient~$d_q/(2q)$. The term~$V^p\dot W/p$ gives the coefficient~$d_p/(2p)$. All terms are nonnegative, and their sum is finite by~\eqref{ae-budget} on the support of~$\chi$.

We denote the parts of the sum in~\eqref{ae-pair} corresponding to~$0<\kappa<\Lambda/R^2$ and~$\kappa\ge\Lambda/R^2$ by~$J_{\rm lo}$ and~$J_{\rm hi}$, respectively. In particular,
\begin{equation*}
 J_{\rm lo}+J_{\rm hi}=N\int\chi\left(\frac{ZU^q}q+\frac{WV^p}p\right).
\end{equation*}
In the second term of~\eqref{ae-pair} the cutoff is still evaluated at~$y$. We shall replace it by~$\chi(x)$ only in the estimate of~$J_{\rm hi}$.

\smallskip
\noindent\emph{Low frequencies.}
For~$\kappa<\Lambda/R^2$ split the height integral in each~$J_\kappa$ at~$H=R^2/\Lambda^2$. Since~$H\kappa\le1/\Lambda$, monotonicity in height and~\eqref{ae-Bprime} give
\begin{equation*}
 \int_0^H F(x,h)[-\partial_h B_{1/\kappa}G_y(h)]\,dh
 \le H\kappa F(x)G(y)\le\Lambda^{-1}F(x)G(y).
\end{equation*}
On~$h\ge H$ we extend the frequency integral to all~$\kappa>0$, which can only increase it by nonnegativity. By~\eqref{ae-Jrep} with height restricted to~$[H,\infty)$, the enlarged sum equals the integral of~\eqref{ae-budget} at height~$H$ against~$N\chi$. Thus, by~\eqref{ae-marg}, the contribution~$J_{\rm lo}$ from~$\kappa<\Lambda/R^2$ is at most
\begin{equation*}
 C\Lambda^{-1}E(2R)+
 N\int\chi(x)\left(\frac{(ZU^q)(x,H)}q+\frac{(WV^p)(x,H)}p\right)dx .
\end{equation*}

\smallskip
\noindent\emph{High frequencies.}
First restrict the frequency integral to~$\Lambda/R^2\le\kappa\le T$ with~$T>\Lambda/R^2$. Replace~$\chi(y)$ by~$\chi(x)$ in the second term of~\eqref{ae-pair} and apply Lemma~\ref{ae-trace} at fixed~$\kappa$. The error in the replacement and the terms containing derivatives of~$\chi$ in~\eqref{ae-tp} contribute at most~$C\Lambda^{-1/2}E(2R)$. Indeed, $|\chi(y)-\chi(x)|\le C|x-y|/R$, and all these terms vanish unless~$\min(|x|,|y|)\le2R$. After we factor out~$k_\kappa F(x)G(y)$, the bound~\eqref{ae-J} and the cutoff estimates leave at most a constant times
\begin{equation*}
 \frac{|x-y|}{R}+\frac{1}{\kappa R^2}
 \le \Lambda^{-1/2}\sqrt{\kappa|x-y|^2}+\Lambda^{-1}.
\end{equation*}
For~$x\ne y$, Cauchy--Schwarz and~\eqref{ae-gamma} give
\begin{equation*}
 \int_{\Lambda/R^2}^{\infty}
 \left(\frac{|x-y|}{R}+\frac1{\kappa R^2}\right)k_\kappa\,d\lambda_L
 \le \big(\sqrt{(N-\gamma)/\Lambda}+\Lambda^{-1}\big)L(x-y).
\end{equation*}
Multiplying by~$\vartheta F(x)G(y)$ and using~\eqref{ae-marg} proves the error estimate uniformly in~$T$. We have integrated~$\kappa^{-1}$ only above the positive cutoff. The diagonal~$x=y$ is a null set. More explicitly, for fixed~$R$ and~$0<\delta\le1$,
\begin{equation*}
 \vartheta\iint_{\substack{\min(|x|,|y|)\le2R\\ |x-y|<\delta}}
 L(x-y)F(x)G(y)\,dx\,dy
 \le C_R\int_{|z|<\delta}|z|^{\gamma-N}\,dz
 \le C_R\delta^\gamma.
\end{equation*}
The exponent~$\gamma$ equals~$2$, $\alpha$ or~$\beta$ for~$\Gamma$, $I_\alpha$ or~$I_\beta$, respectively. In all three cases this contribution tends to zero for fixed~$R$ as~$\delta\downarrow0$. The estimate in terms of~$E(2R)$, with a constant independent of~$R$, follows from~\eqref{ae-marg}.

We can now let~$T\to\infty$. On the left of~\eqref{ae-tp} monotone convergence applies to each nonnegative term. The change from~$\chi(y)$ to~$\chi(x)$ gives an absolutely convergent signed integral, since the integral of its absolute value is at most~$C\Lambda^{-1/2} E(2R)$ by the same bound.

The leading term on the right is nonnegative and its integral over all frequencies is finite by~\eqref{ae-gamma} and~\eqref{ae-marg}. In particular the retained remainder is finite whenever~$d_q>0$. We keep it on~$B_R\times B_R$, where~$\chi(x)=1$, and discard the other nonnegative remainders. Extending only the leading term on the right to all frequencies, we obtain as its upper bound
\begin{equation*}
 (N-2)\int\chi ZU^q+
 \frac{c_\beta}{q}\int\chi(Z-\sigma_q)U^q+
 \frac{c_\alpha}{p}\int\chi(W-\sigma_p)V^p\,.
\end{equation*}
Here the factor~$N-2$ comes from the first Newton marginal, while the exponents~$2c_\beta=N-\beta$ and~$2c_\alpha=N-\alpha$ multiply the weights~$d_q/(2q)$ and~$d_p/(2p)$, respectively. Thus~$J_{\rm hi}+d_q\mathcal D(B_R,\Lambda/R^2)/(2q)$ is bounded by this display plus the cutoff error, with the remainder omitted when~$d_q=0$. If a Riesz coefficient vanishes, its entire contribution above is zero since the corresponding potential is constant.

\smallskip
\noindent\emph{The critical relation.}
We add the bound on~$J_{\rm lo}$ and substitute the identity for~$J_{\rm lo}+J_{\rm hi}$. By~\eqref{scale} we have
\begin{equation*}
 N-2-\frac{N-c_\beta}{q}=N-2-a=b,\qquad -\frac{N-c_\alpha}{p}=-b\,.
\end{equation*}
The two coefficients thus have the same absolute value and opposite signs for all~$\alpha,\beta$. It follows that
\begin{align}
 &\frac{d_q}{2q}\mathcal D(B_R,\Lambda/R^2)
   +\int\chi\left(\frac{c_\beta\sigma_q}{q}U^q+\frac{c_\alpha\sigma_p}{p}V^p\right)
   \notag\\
 &\quad\le b\int\chi(ZU^q-WV^p)+C\Lambda^{-1/2}E(2R)
   +N\int\chi(x)\left(\frac{(ZU^q)(x,H)}q+\frac{(WV^p)(x,H)}p\right)dx .
 \label{ae-prelimit}
\end{align}
Since~$R/\sqrt H=\Lambda$, by~\eqref{ae-high}, the last integral is at most~$C(\Lambda^a+\Lambda^b)$. We retain its integral form in~\eqref{ae-prelimit} for the finite-energy case below.

It remains to compare the two Newton marginals. With~$d\omega=\Gamma(x-y)f_V(x)f_U(y)\,dx\,dy$ we have
\begin{equation*}
 \int\chi(ZU^q-WV^p)=\iint(\chi(x)-\chi(y))\,d\omega\,.
\end{equation*}
On~$|x-y|\le R/\sqrt\Lambda$ the gradient bound on~$\chi$ and~\eqref{ae-marg} give an absolute bound of~$C\Lambda^{-1/2}E(2R)$.

To estimate the integral over the complement, apply~\eqref{ae-ball} on balls centered at~$x$. The source bounds in~\eqref{ae-ball} hold also for radii below one. Thus for every~$t>0$, the annulus~$2^jt<|x-y|\le2^{j+1}t$ contributes at most~$C(2^jt)^{2-N+b}=C(2^jt)^{-a}$ to the Newton potential of~$f_U$ and~$C(2^jt)^{-b}$ to that of~$f_V$. Since~$a,b>0$, summing over~$j\ge0$ gives
\begin{equation*}
 \int_{|x-y|>t}\Gamma(x-y)f_U(y)\,dy\le Ct^{-a},\qquad
 \int_{|x-y|>t}\Gamma(x-y)f_V(y)\,dy\le Ct^{-b}.
\end{equation*}
Taking~$t=R/\sqrt\Lambda$ and estimating~$\chi(x)$ and~$\chi(y)$ separately bounds the remaining contribution by
\begin{equation*}
 C t^{-a}\int_{B_{2R}}f_V+C t^{-b}\int_{B_{2R}}f_U
 \le C\big(\Lambda^{a/2}+\Lambda^{b/2}\big).
\end{equation*}
Since~$0<a,b<N$ and~$\chi=1$ on~$B_R$, substitution into~\eqref{ae-prelimit} gives~\eqref{ae-sub}, with constants independent of~$R,\Lambda$.
For the choice of~$\Lambda$ in the statement,
\begin{equation*}
 \Lambda^{-1/2}E(2R)\le (2+E(2R))^{1-1/(8N)},\qquad
 \Lambda^N=(2+E(2R))^{1/4}\,.
\end{equation*}
Since~$1/4<1-1/(8N)$, this also proves the last assertion.
\end{proof}

\subsection{Exclusion of constants from infinity}\label{ae-exclusion}

We now rule out a loss of either Riesz interaction under the normalization of Lemma~\ref{ae-normal}. We first show that both convolution coefficients are positive. This allows us to normalize them to one and to bound the potentials. The same local energy estimate then excludes both additive constants.

We use the whole-space case of the doubling lemma of Pol\'a\v{c}ik, Quittner and Souplet~\cite[Lemma~5.1 and its proof]{PQS}. For every continuous~$M>0$ on~$\R^N$, every~$K\ge1$ and every~$y\in\R^N$, there exists~$z$ such that
\begin{equation}\label{ae-pick}
 |z-y|\le 2K/M(y),\qquad M(z)\ge M(y),\qquad
 \sup_{B_{K/M(z)}(z)}M\le2M(z).
\end{equation}
Start at~$y$. If the last inequality fails at the current point~$w$, move to a point of~$B_{K/M(w)}(w)$ where~$M$ exceeds~$2M(w)$. The successive displacements are bounded by~$2^{-j}K/M(y)$ for~$j=0,1,\ldots$, so their sum is at most~$2K/M(y)$. An infinite sequence would converge while its values of~$M$ diverged, contradicting continuity.

\begin{Prop}\label{ae-clean}
Every solution of~\eqref{ae-general} with bounded~$M$ satisfies~$d_p,d_q>0$ and~$\sigma_p=\sigma_q=0$. Moreover, both~$W$ and~$Z$ are bounded.
\end{Prop}

\begin{proof}
\noindent\emph{Positivity of the two coefficients.}
We prove~$d_p,d_q>0$ before using any global bound on the potentials. Suppose first that~$E(\infty)<\infty$. In~\eqref{ae-prelimit} fix~$\Lambda$ and let~$R\to\infty$. The integral at height~$H=R^2/\Lambda^2$ tends to zero by~\eqref{ae-decay} and domination by the integrable boundary densities. The Newton measure is finite, so the integral of~$\chi(x)-\chi(y)$ against this measure also tends to zero. Since~$\sigma_q U^q\le ZU^q$ and~$\sigma_p V^p\le WV^p$, dominated convergence also applies on the left after we drop the nonnegative remainder. We obtain
\begin{equation*}
 \int_{\R^N}\left(\frac{c_\beta\sigma_q}{q}U^q+\frac{c_\alpha\sigma_p}{p}V^p\right)
 \le C\Lambda^{-1/2}E(\infty).
\end{equation*}
As both profiles are positive and~$c_\beta,c_\alpha>0$, letting~$\Lambda\to\infty$ yields~$\sigma_q=\sigma_p=0$ and hence~$d_p,d_q>0$ by~$d_i+\sigma_i>0$.

Suppose now that~$E(\infty)=\infty$. Since~$ZU^q=Uf_V$ and~$WV^p=Vf_U$, Lemma~\ref{ae-normal} gives~$E(R)\le CR^N$. There are arbitrarily large~$R$ with~$E(2R)\le4^{N+1}E(R/2)$. Indeed, the reverse strict inequality for all large radii would give~$E(4^j r)>4^{j(N+1)}E(r)$ for every sufficiently large fixed~$r$ and~$j\ge1$, in contradiction with the preceding bound. Along a sequence of such radii tending to infinity, take~$\Lambda=(2+E(2R))^{1/(4N)}$ in Lemma~\ref{ae-quant}. Since~$E(2R)\le4^{N+1}E(R)$, the upper bound~$C(2+E(2R))^{1-1/(8N)}$ is~$o(E(R))$. Thus
\begin{equation}\label{ae-beta}
 \sigma_q\int_{B_R}U^q+\sigma_p\int_{B_R}V^p=o(E(R)).
\end{equation}
By the Newton tail estimate above and~\eqref{ae-ball}, the set~$\{|x|\le R/2,\ |y|>R\}$ has Newton measure at most~$CR^{-a}\int_{B_{R/2}} f_V\le C$. For~$\{|y|\le R/2,\ |x|>R\}$ the corresponding bound is~$CR^{-b}\int_{B_{R/2}} f_U\le C$. Hence each marginal on~$B_{R/2}$ is bounded by the other marginal on~$B_R$ plus~$C$. To bound the sum of the marginals on~$B_{R/2}$, we apply the comparison to one marginal and use monotonicity for the other. The two choices give
\begin{equation*}
 E(R/2)\le 2\int_{B_R}ZU^q+C,\qquad
 E(R/2)\le 2\int_{B_R}WV^p+C\,.
\end{equation*}
Consequently,
\begin{equation*}
 2\min\left\{\int_{B_R}ZU^q,\int_{B_R}WV^p\right\}
 \ge E(R/2)-C\ge4^{-N-1}E(R)-C .
\end{equation*}
If~$d_q=0$, then~$ZU^q=\sigma_q U^q$, contradicting~\eqref{ae-beta}. If~$d_p=0$, the same contradiction follows from~$WV^p=\sigma_p V^p$. This proves positivity of both coefficients in either energy regime.

The positivity just proved holds for every solution of~\eqref{ae-general} with bounded~$M$. The constants in its proof may depend on that solution. In the compactness argument below we apply the conclusion once to an extracted limit. We need no uniform lower bound on the original sequence of coefficients.

\smallskip
\noindent\emph{Bounds at the selected points.}
To bound the potentials we first normalize the two coefficients. Replacing~$(U,V)$ by~$(AU,BV)$ with~$B^{2p-1}=A d_p$ and~$A^{2q-1}=B d_q$ gives~$d_p=d_q=1$ in the new system. Such~$A,B>0$ exist since~$(2p-1)(2q-1)>1$. The potentials are multiplied by~$AB^{1-p}$ and~$BA^{1-q}$, respectively, and~$M$ is unchanged. We work in this normalization.

We claim that there exist~$K,C\ge1$ depending only on~$N,\alpha,\beta,p,q$ such that, for every solution of~\eqref{ae-general} with~$d_p=d_q=1$ and every point~$z$ satisfying the last inequality in~\eqref{ae-pick} for this~$K$, we have
\begin{equation}\label{ae-good}
 C^{-1}\le \frac{U(z)}{M(z)^a},\ \frac{V(z)}{M(z)^b}\le C,\qquad
 W(z)\le C M(z)^{c_\alpha},\qquad Z(z)\le C M(z)^{c_\beta}\,.
\end{equation}
The constants are uniform in~$\sigma_p,\sigma_q$. If the claim fails, take~$K=C=j$ and choose a solution~$(u_j,v_j)$ and a point~$x_j$ violating~\eqref{ae-good} but satisfying the local bound on~$M$.

Apply Lemma~\ref{ae-normal} at these points with~$L_j=j$. Set~$s_j=\ell_j^a u_j(x_j)$ and~$t_j=\ell_j^b v_j(x_j)$. By~\eqref{scale}, the two coefficients in~\eqref{ae-dlimit} are~$d_{p,j}=t_j^{2p-1}/s_j$ and~$d_{q,j}=s_j^{2q-1}/t_j$. The limit satisfies~$M\le2$. The positivity argument just proved therefore gives~$d_p,d_q>0$ for the limit, without any global bound on its two potentials. Now
\begin{equation*}
 \begin{pmatrix}-1&2p-1\\2q-1&-1\end{pmatrix}
 \binom{\log s_j}{\log t_j}=\binom{\log d_{p,j}}{\log d_{q,j}}.
\end{equation*}
The determinant~$1-(2p-1)(2q-1)$ is negative. Hence~$s_j,t_j$ converge to finite positive limits. Since~$\ell_j=1/M_{u_j,v_j}(x_j)$, we have~$\ell_j^2(-\Delta u_j)(x_j)/u_j(x_j)\le1$ and~$\ell_j^2(-\Delta v_j)(x_j)/v_j(x_j)\le1$. Using~$a+2-(p-1)b=c_\alpha$ and~$b+2-(q-1)a=c_\beta$, we can write these bounds in terms of the original potentials as
\begin{align*}
 \ell_j^{c_\alpha}\big(\sigma_{p,j}+(I_\alpha*v_j^p)(x_j)\big)&\le s_j/t_j^{p-1}\,,\\
 \ell_j^{c_\beta}\big(\sigma_{q,j}+(I_\beta*u_j^q)(x_j)\big)&\le t_j/s_j^{q-1}\,.
\end{align*}
Thus~$s_j,t_j$ and their reciprocals are bounded, as are both rescaled potentials at the selected points. This contradicts the choice of the sequence.

\smallskip
\noindent\emph{Global bounds on the potentials.}
Fix~$x$. The function~$r\mapsto r\max_{\overline B_r(x)}M$ is continuous, vanishes at zero and is at least~$rM(x)$. We can thus choose~$r>0$ with~$r\max_{\overline B_r(x)}M=8K$. In particular, $r\ge8K/\|M\|_\infty$. Apply~\eqref{ae-pick} at a maximizer~$y$. The selected point~$z$ satisfies~$|z-y|\le r/4$ and hence lies in~$B_{2r}(x)$. By~\eqref{ae-good}, $W(z)+Z(z)\le C(\|M\|_\infty^{c_\alpha}+\|M\|_\infty^{c_\beta})$.

To estimate the local contributions, we claim that if~$A>0$ and~$M\le A$ on~$B_{1/A}(w)$, then
\begin{equation}\label{ae-local}
 U(w)\le C A^a,\qquad V(w)\le C A^b,\qquad
 (WV^p)(w)+(ZU^q)(w)\le C A^N .
\end{equation}
Indeed, after scaling this ball to the unit ball, the coefficients~$f_U/U$ and~$f_V/V$ in the two linear equations are divided by~$A^2$ and hence bounded by one. Harnack's inequality on the concentric ball of half the radius and restriction of both Riesz integrals to~$B_{1/(2A)}(w)$ give
\begin{equation*}
 A^2 U(w)\ge f_U(w)\ge C^{-1}A^{-\alpha}V(w)^{2p-1},\qquad
 A^2 V(w)\ge f_V(w)\ge C^{-1}A^{-\beta}U(w)^{2q-1}.
\end{equation*}
Write~$u=A^{-a}U(w)$ and~$v=A^{-b}V(w)$. By~\eqref{scale} these inequalities imply~$v^{2p-1}\le Cu$ and~$u^{2q-1}\le Cv$. Substitution bounds both~$u$ and~$v$ since~$(2p-1)(2q-1)>1$. The density bound follows from~$WV^p+ZU^q\le2A^2UV$ and~$a+b+2=N$.

For~$w\in B_{r/2}(x)$ take~$A=8K/r$. Then~$B_{1/A}(w)\subset B_r(x)$ and~$M\le A$ there. By~\eqref{ae-local}, the contribution of~$B_{r/2}(x)$ to~$W(x)$ is at most~$C_Kr^{\alpha-pb}=C_Kr^{-c_\alpha}$. Outside this ball, $|w-z|\le |w-x|+2r$ and hence~$|w-z|\le5|w-x|$. The remaining contribution, including the additive constant, is therefore at most~$5^{N-\alpha}W(z)$. The lower bound on~$r$ gives boundedness of~$W$. For~$Z$ the inner integral is at most~$C_Kr^{\beta-qa}=C_Kr^{-c_\beta}$ and the outer contribution is at most~$5^{N-\beta}Z(z)$, so~$Z$ is bounded as well.

\smallskip
\noindent\emph{Vanishing of the constants.}
It remains to treat~$E(\infty)=\infty$. In the normalization above,
\begin{equation*}
 \widetilde\sigma_q\widetilde U^q=AB\sigma_qU^q,\qquad
 \widetilde\sigma_p\widetilde V^p=AB\sigma_pV^p,\qquad
 \widetilde E(R)=AB E(R).
\end{equation*}
Both energy densities scale by the same factor. Thus~\eqref{ae-beta} and the lower bound for the smaller marginal hold along the same radii. We drop the tildes. If~$\sigma_q>0$, then~$\sigma_q U^q\ge(\sigma_q/\|Z\|_\infty)ZU^q$, in contradiction with these two estimates. The inequality~$\sigma_p V^p\ge(\sigma_p/\|W\|_\infty)WV^p$ likewise excludes~$\sigma_p>0$.
\end{proof}

\ifdim\dimexpr\pagegoal-\pagetotal\relax<13\baselineskip\newpage\fi
The bounds on both components at the selected points allow us to replace the normalization in~\eqref{ae-rescale} by the common dilation in~\eqref{scale}.

\begin{cor}\label{ae-truecompact}
Under the hypotheses of Lemma~\ref{ae-normal}, the rescaled pairs
\begin{equation}\label{ae-natural}
 \big(\ell_j^a u_j(x_j+\ell_j x),\ \ell_j^b v_j(x_j+\ell_j x)\big)
\end{equation}
have a subsequence converging in~$C^2_{\rm loc}$ to a classical solution of~\eqref{sys} with~$M(0)=1$ and~$M\le2$. Along this subsequence the rescaled potentials
\begin{equation*}
 \ell_j^{c_\alpha}\big[\sigma_{p,j}+(I_\alpha*v_j^p)(x_j+\ell_j x)\big],
 \qquad
 \ell_j^{c_\beta}\big[\sigma_{q,j}+(I_\beta*u_j^q)(x_j+\ell_j x)\big]
\end{equation*}
converge locally uniformly to the corresponding Riesz potentials of the limiting pair.
\end{cor}
\begin{proof}
Take the subsequence given by Lemma~\ref{ae-normal} and apply Proposition~\ref{ae-clean} to the limit. We obtain~$d_p,d_q>0$ and~$\sigma_p=\sigma_q=0$. As in the proof of~\eqref{ae-good}, the logarithmic system gives~$s_j\to s_*>0$ and~$t_j\to t_*>0$. By~\eqref{ae-rescale} the pairs in~\eqref{ae-natural} converge to~$(s_*U,t_*V)$. The rescaled potentials are~$s_jt_j^{1-p}W_j$ and~$t_js_j^{1-q}Z_j$, with~$W_j,Z_j$ as in Lemma~\ref{ae-normal}.

Since~$d_p=t_*^{2p-1}/s_*$ and~$d_q=s_*^{2q-1}/t_*$, we obtain
\begin{equation*}
 \begin{aligned}
 s_*t_*^{1-p}W&=s_*t_*^{1-p}d_p(I_\alpha*V^p)=I_\alpha*(t_*V)^p,\\
 t_*s_*^{1-q}Z&=t_*s_*^{1-q}d_q(I_\beta*U^q)=I_\beta*(s_*U)^q\,.
 \end{aligned}
\end{equation*}
These are the two limiting potentials. Thus the limiting pair solves~\eqref{sys}. Multiplication of the two components by positive constants preserves the quotients~$-\Delta U/U$ and~$-\Delta V/V$. Hence the limit retains~$M(0)=1$ and~$M\le2$.

The rescaled additive constants themselves tend to zero. Indeed, for each fixed~$R$,
\begin{equation*}
 0\le \ell_j^{c_\alpha}\sigma_{p,j}
 \le s_j t_j^{1-p}\left(W_j(0)-d_{p,j}
          \int_{B_R}I_\alpha(y)V_j(y)^p\,dy\right).
\end{equation*}
First take the upper limit as~$j\to\infty$, using local uniform convergence on~$\overline B_R$. Then let~$R\to\infty$. The resulting upper bound is zero since~$W(0)=d_p(I_\alpha*V^p)(0)$. For the second potential we likewise have
\begin{equation*}
 0\le \ell_j^{c_\beta}\sigma_{q,j}
 \le t_js_j^{1-q}\left(Z_j(0)-d_{q,j}
           \int_{B_R}I_\beta(y)U_j(y)^q\,dy\right).
\end{equation*}
The same two limits, in this order, give~$\ell_j^{c_\beta}\sigma_{q,j}\to0$.
\end{proof}

\subsection{Concentration of the remainder and growth of the energy}\label{ae-growth}

Let~$(U,V)$ be a classical solution of~\eqref{sys} with bounded~$M$. To compare the remainders on balls of different radii, we use the extension obtained by monotone iteration in Lemma~\ref{ae-ext}. For~$z\in\R^N$ and~$\rho>0$ the extension of the translated and dilated solution is given by
\begin{equation}\label{ae-hscale}
 \widetilde F(x,h)=\rho^k F(z+\rho x,\rho^2h),
\end{equation}
where~$k=a,b,c_\alpha,c_\beta$ for~$U,V,W,Z$, respectively, and~$k=N-c_\beta,N-c_\alpha$ for~$U^q,V^p$, respectively. The last two exponents follow from~$qa=N-c_\beta$ and~$pb=N-c_\alpha$. 
Indeed, in each equation~$Y=\mathcal A_L G$ of~\eqref{ae-extension} the source has exponent~$k+\gamma$ if~$Y$ has exponent~$k$ and~$L$ has order~$\gamma$. For the two Newton potentials this follows from~\eqref{scale}, and for the two Riesz potentials we use~$pb=c_\alpha+\alpha$ and~$qa=c_\beta+\beta$. Suppose at a given step that
\begin{equation*}
 \widetilde G(y,l)=\rho^{k+\gamma}G(z+\rho y,\rho^2l).
\end{equation*}
Multiplying the random sum for~$B_{1/(\rho^2\kappa)}$ at height~$h$ by~$\rho^2$ gives the law of the sum for~$B_{1/\kappa}$ at height~$\rho^2h$. Thus
\begin{equation*}
 (B_{1/(\rho^2\kappa)}\widetilde G_y)(h)
 =\rho^{k+\gamma}(B_{1/\kappa}G_{z+\rho y})(\rho^2h).
\end{equation*}
In the integral defining~$\mathcal A_L\widetilde G$, write the frequency as~$\rho^2\kappa$ and change variables from~$y$ to~$z+\rho y$. The frequency measure contributes~$\rho^{N-\gamma}$ by~\eqref{ae-gauss}, and the spatial integral contributes~$\rho^{-N}$. The total factor is~$\rho^k$. Since~\eqref{ae-hscale} holds at step zero, it follows by induction and monotone convergence for the chosen extension.

For the remainder we obtain
\begin{equation}\label{ae-Dscale}
 \widetilde{\mathcal D}(B_L,s)=\mathcal D(B_{\rho L}(z),s/\rho^2).
\end{equation}
To see this, take~$F=G=U^q$. The vector in the numerator of~$\mathcal Q$ acquires a factor~$\rho^{N+\beta+3}$, so~$\mathcal Q$ scales by~$\rho^{N+\beta+6}$. By~\eqref{ae-T},
\begin{equation*}
 T_{\rho^2\kappa}(h,l)=\rho^2 T_\kappa(\rho^2h,\rho^2l)\,.
\end{equation*}
The factor~$\rho^2$ cancels the change in the prefactor~$1/\kappa$ of the height integral. Thus each application of~$\mathcal I_{\rho^2\kappa}$ contributes~$\rho^{-4}$ through the two height variables. The prefactor~$\rho^2\kappa$ in~$D_{\rho^2\kappa}$ leaves a factor~$\rho^{N+\beta}$. In other words, for~$F=U^q$,
\begin{equation*}
 D_{\rho^2\kappa}[\widetilde F,\widetilde F](x,y)
 =\rho^{N+\beta}D_\kappa[F,F](z+\rho x,z+\rho y).
\end{equation*}
The factor from the change of frequency is~$\rho^{N-\beta}$ by the formula for~$d\lambda_{I_\beta}$ and the two spatial integrations contribute~$\rho^{-2N}$. Their product with the preceding factor is
\begin{equation*}
 \rho^{N+\beta}\rho^{N-\beta}\rho^{-2N}=1\,.
\end{equation*}
The lower frequency bound in the original variables is~$s/\rho^2$.

We claim that at the scale selected by~\eqref{ae-pick}, the remainder of an infinite-energy solution has a uniform positive lower bound. The proof uses the radial criterion of Appendix~\ref{autoenergy} and local isolation. In particular, we can obtain this lower bound before improving the growth estimate for~$E(R)$.

\begin{lemma}\label{ae-gap}
There exist~$K_0\ge1$ and~$\delta>0$ depending only on~$N,\alpha,\beta,p,q$ such that every classical solution with bounded~$M$ and infinite energy for which
\begin{equation*}
 M(0)=1,\qquad \sup_{B_{K_0}}M\le2
\end{equation*}
satisfies~$\mathcal D(B_{K_0},1)\ge\delta$.
\end{lemma}

\begin{proof}
If the assertion failed, we could take~$K_0=j$ and~$\delta=1/j$ and choose a sequence of infinite-energy solutions~$(U_j,V_j)$ with
\begin{equation*}
 M_j(0)=1,\qquad \sup_{B_j}M_j\le2,\qquad
 \mathcal D_j(B_j,1)<1/j\,,
\end{equation*}
where~$M_j$ and~$\mathcal D_j$ refer to the~$j$th solution. The bound on~$M_j$ on~$\R^N$ may depend on~$j$. Corollary~\ref{ae-truecompact} with~$x_j=0$, $\ell_j=1$ and~$L_j=j$ gives convergence of all four boundary profiles locally uniformly along a subsequence to those of a classical solution~$(U,V)$ with~$M\le2$.

At positive heights it suffices to pass to the limit in the extensions of~$U_j$. On each compact cylinder they are bounded above by~$U_j(x,0)$ and bounded away from zero uniformly for large~$j$. For the latter bound restrict the first iterate in Lemma~\ref{ae-ext} to~$y\in B_1$ and~$1\le\kappa\le2$, using the uniform positive lower bound for~$W_j V_j^{p-1}$ on~$\overline B_1$ at height zero. On any bounded height interval the mass~$e^{-\kappa h}$ at zero has a uniform positive lower bound for these frequencies.

The convex logarithms in~\eqref{ae-tilted} are therefore uniformly bounded on compact sets. Their oscillation on slightly larger compact sets controls their interior Lipschitz constants. By diagonal extraction the extended powers~$U_j^q$ converge locally uniformly in the interior to a positive function~$F$. The difference quotient argument in Lemma~\ref{ae-trace} gives convergence of their first derivatives almost everywhere there.

For completeness, the almost everywhere convergence here and in Lemma~\ref{ae-trace} follows along the chosen countable sequence. Discard the union of the sets where any of the convex logarithms or their limit is not differentiable. At every remaining interior point the two difference quotients in each coordinate squeeze the derivatives of the sequence to the derivative of the limit. Returning to ordinary coordinates preserves null sets. No convergence theorem for the solutions of the extension equations is needed.

For~$h>0$, Fatou's lemma applied to the first iterates and monotonicity in height give
\begin{equation*}
 \int_{\R^N}\!\int_0^\infty k_\kappa(x,y)e^{-\kappa h} f_U(y,0)
       \,d\lambda_\Gamma(\kappa)\,dy
 \le F(x,h)^{1/q}\le U(x,0)\,.
\end{equation*}
As~$(x,h)\to(x',0)$, a second application of Fatou's lemma bounds the lower limit from below by~$(\Gamma*f_U(\cdot,0))(x')=U(x',0)$. The upper bound tends to the same value by continuity of~$U$. Hence~$F$ extends continuously with trace~$U(\cdot,0)^q$. This argument does not require uniqueness of the extension. Passing to the limit gives monotonicity,~\eqref{ae-tilted} and the midpoint bound
\begin{equation*}
 F(x,h)^{1/q}\le\tfrac12\big(U(x+y,0)+U(x-y,0)\big)
 \quad (|y|\le\sqrt{2h})\,.
\end{equation*}
Averaging and applying~\eqref{ae-mean} to the limiting boundary solution gives~$F(x,h)^{1/q}\le Ch^{-a/2}$. By~\eqref{ae-tilted}, $F$ is log-convex and hence convex in height. A zero derivative of the convex nonincreasing function~$F(x,\cdot)$ at an interior point would make it constant thereafter, contrary to positivity and decay. Thus~$\dot F>0$ almost everywhere.

We next use the smallness of the remainder. Fix an integer~$L\ge1$. For~$j\ge L$ restrict~$\mathcal D_j(B_j,1)$ to~$B_L\times B_L$ and~$1<\kappa<2$. The height density of~$\mathcal I_\kappa^2$ given before Lemma~\ref{ae-trace} is independent of~$j$ and strictly positive for~$h,l>0$. By Tonelli's theorem the exceptional sets for convergence of the derivatives are null for this product integral. Fatou's lemma gives
\begin{equation*}
 0\le\iint_{B_L\times B_L}\!\int_1^2 k_\kappa(x,y)
 D_\kappa[F,F](x,y)\,d\lambda_{I_\beta}(\kappa)\,dx\,dy
 \le\liminf_j\mathcal D_j(B_j,1)=0\,.
\end{equation*}
Since all the densities in this integral are strictly positive at positive heights, $\mathcal Q(F,F)=0$ for almost every pair in~$(B_L\times(0,\infty))^2$. Taking the countable union over~$L$ and using~$\dot F>0$ almost everywhere, we obtain
\begin{equation*}
 c_F(x,h)=c_F(y,l)\quad\text{for almost every pair }((x,h),(y,l))\,.
\end{equation*}
By Fubini's theorem we may fix one pair~$(y,l)$ for which this identity holds for almost every~$(x,h)$. Thus~$c_F$ is constant almost everywhere. Denote its value by~$x_0$. The change of variables preceding Lemma~\ref{ae-trace} gives
\begin{equation*}
 U(x,0)^q=F(x,0)=F(x_0,|x-x_0|^2/2)\,.
\end{equation*}
In particular, $U(\cdot,0)$ is radial about~$x_0$.

As one component of the boundary pair is radial, Lemma~\ref{renergy} gives finite energy of the limit. We may therefore apply Proposition~\ref{ae-iso} to the locally uniformly convergent boundary pairs. All sufficiently late pairs in the subsequence are translates and critical dilates of the limit. By~\eqref{interaction} they have finite energy, contrary to their choice.
\end{proof}

We use the lower bound on each of a family of disjoint balls. Lemma~\ref{ae-quant} bounds the sum of the corresponding remainders and hence the number of balls.

\begin{Prop}\label{ae-log}
For every classical solution with bounded~$M$ there exists~$C<\infty$ such that
\begin{equation*}
 E(R)\le C(\log(2+R))^C\qquad(R\ge1).
\end{equation*}
\end{Prop}
\begin{proof}
If~$E(\infty)<\infty$, the assertion follows from~$E(R)\le E(\infty)$. Suppose therefore that the energy is infinite. Following the covering argument of~\cite[Section~5]{GHPY}, we introduce a local scale that controls both energy densities. Set
\begin{equation*}
 H(x)=\left(\inf_{y\in\R^N}\big(M(y)^{-1}+|x-y|\big)\right)^{-1}.
\end{equation*}
Then~$M\le H\le\|M\|_\infty$, and~$1/H$ is~$1$-Lipschitz by the triangle inequality applied before taking the infimum. For~$|x-y|<1/(2H(x))$ this gives~$1/H(y)\ge1/(2H(x))$, whence~$M(y)\le2H(x)$. Taking~$A=2H(x)$ in~\eqref{ae-local} gives~$(WV^p)(x)+(ZU^q)(x)\le CH(x)^N$.

Fix~$R\ge1$ and put
\begin{equation*}
 \Lambda=(2+E(4R))^{1/(4N)},\qquad
 t_0=2(1+3K_0)\sqrt\Lambda/R\,.
\end{equation*}
Fix~$t\ge t_0$. For each~$x\in B_R$ with~$H(x)>t$ choose~$y$ with~$M(y)^{-1}+|x-y|<1/t$. Then~$M(y)>t$. Apply~\eqref{ae-pick} at~$y$ with~$K=K_0$. Since~$M(z)\ge M(y)$ and~$|z-y|\le2K_0/M(y)$,
\begin{equation*}
 B_{K_0/M(z)}(z)\subset B_{(1+3K_0)/t}(x)\subset B_{2R}\,.
\end{equation*}
After rescaling about~$z$ by~$\rho=1/M(z)$, the function~$\rho M(z+\rho\,\cdot)$ equals one at zero and is at most two on~$B_{K_0}$. The energy remains infinite. By~\eqref{ae-Dscale} and Lemma~\ref{ae-gap},
\begin{equation*}
 \mathcal D(B_{(1+3K_0)/t}(x),\Lambda/(2R)^2)\ge
 \mathcal D(B_{K_0/M(z)}(z),M(z)^2)\ge\delta ,
\end{equation*}
where the first inequality follows from the inclusion above and~$M(z)^2>t^2\ge\Lambda/(2R)^2$.

Choose a maximal disjoint family of the balls~$B_{(1+3K_0)/t}(x)$ with these centers. This family is finite since the balls have the same positive radius and lie in~$B_{2R}$. By maximality, doubling their common radius covers~$\{x\in B_R:H(x)>t\}$. The Cartesian squares of the original balls are disjoint subsets of~$B_{2R}\times B_{2R}$, so the sum of their remainders is at most~$\mathcal D(B_{2R},\Lambda/(2R)^2)$. Consequently
\begin{equation*}
 |\{x\in B_R:H(x)>t\}|\le C t^{-N}\mathcal D(B_{2R},\Lambda/(2R)^2)
 \qquad(t\ge t_0).
\end{equation*}
Using the distribution function to integrate~$H^N$, we obtain
\begin{equation*}
 E(R)\le C\int_{B_R}H^N\,dx
 =CN\int_0^{\|M\|_\infty}t^{N-1}|\{x\in B_R:H(x)>t\}|\,dt\,.
\end{equation*}
We use~$|B_R|$ below~$t_0$ and the preceding estimate from~$t_0$ to~$\|M\|_\infty$ if that interval is nonempty. The first part is bounded by~$C R^N t_0^N\le C\Lambda^{N/2}$. Since~$t_0\ge2/R$, the integral of~$1/t$ over the latter interval is at most~$C\log(2+R)$. Lemma~\ref{ae-quant} at radius~$2R$ then gives
\begin{align*}
 E(R)&\le C\Lambda^{N/2}+C\log(2+R)\mathcal D(B_{2R},\Lambda/(2R)^2)\\
 &\le C\log(2+R)(2+E(4R))^\theta,\qquad
 \theta=1-\frac1{8N}<1 .
\end{align*}
Here~$\Lambda^{N/2}=(2+E(4R))^{1/8}$. Increasing~$C$ allows us to replace~$E(R)$ on the left by~$2+E(R)$. Taking logarithms yields
\begin{equation*}
 \log(2+E(R))\le \log C+\log\log(2+R)+\theta\log(2+E(4R)).
\end{equation*}
We iterate this inequality at the radii~$4^iR$. Since~$E(R)\le CR^N$, the last term~$\theta^j\log(2+E(4^jR))$ tends to zero. The remaining sum is bounded by
\begin{equation*}
 \sum_{i=0}^\infty \theta^i\big(\log C+\log\log(2+R)+\log(1+2i)\big),
\end{equation*}
where we used~$\log(2+4^iR)\le(1+2i)\log(2+R)$ for~$R\ge1$. As~$0<\theta<1$, the series is at most~$C+C\log\log(2+R)$. Exponentiating proves the assertion.
\end{proof}

\subsection{A common center for solutions of slow energy growth}\label{ae-center}

The growth bound just obtained suffices to make the error from a spatial cutoff tend to zero. We use this fact to show that~$c_U$ is constant almost everywhere. For the application of Appendix~\ref{autoenergy}, radial symmetry of one boundary component suffices.

\begin{Prop}\label{ae-slow}
Let~$(U,V)$ be a classical solution of~\eqref{sys} with bounded~$M$. Suppose that
\begin{equation}\label{ae-center-growth}
 \int_{B_R}(ZU^q+WV^p)\,dx\le C(\log(2+R))^C
 \qquad (R\ge1)
\end{equation}
for some~$C<\infty$. Then~$U$ is radial about some point and both interaction energies are finite.
\end{Prop}

\begin{proof}
By Proposition~\ref{ae-clean}, $W$ and~$Z$ are bounded. We use~\eqref{ae-extension} with~$d_p=d_q=1$ and~$\sigma_p=\sigma_q=0$. In the interval comparison of~\cite[Theorem~4.4]{GHPY}, bounded functions of the interval midpoints localize the symmetry argument. Here the vectors are defined by the spatial and height derivatives of the profiles. The symmetry of~$T_\kappa$ will allow us to pair the two terms containing each kernel. We shall then obtain equality in Jensen's inequality for a strictly convex function of these vectors. This determines the center of symmetry.

\smallskip
\noindent\emph{Bounds on the derivatives.}
By~\eqref{ae-tilted}, each of the eight extended functions~$F$ in Lemma~\ref{ae-ext} is locally Lipschitz in the interior.

For fixed~$x$ all eight functions tend to zero as~$h\to\infty$. For~$U,V$ this is~\eqref{ae-decay}. Boundedness of the potentials then gives the assertion for~$f_V,f_U,U^q,V^p$. To treat~$Z,W$, observe that the random sum in~$B_{1/\kappa}$ has mean~$h$ and variance~$2h/\kappa$. For fixed~$\kappa$ it therefore tends to infinity in probability. Indeed, for~$h>0$ Chebyshev's inequality gives
\begin{equation*}
 \mathbb P(S\le h/2)\le\mathbb P(|S-h|\ge h/2)\le\frac{8}{\kappa h}\,.
\end{equation*}
The averages of the bounded sources~$U^q,V^p$ therefore tend to zero, and dominated convergence in~\eqref{ae-extension} applies with the integrable majorant at height zero.

A zero derivative of a positive, nonincreasing convex function at an interior point would force that function to be constant thereafter. The zero limit thus gives~$\dot F>0$ almost everywhere. By absolute continuity on finite height intervals and monotone convergence,
\begin{equation*}
 \int_0^\infty \dot F(x,h)\,dh=F(x)\qquad(x\in\R^N).
\end{equation*}
Here the height derivative in a one-dimensional integral is taken along the corresponding vertical line. By Fubini's theorem it agrees almost everywhere in~$(x,h)$ with the derivative given by local Lipschitz continuity.

To control the spatial gradient up to height zero, we first estimate the variation in height. For each compact set~$K\subset\R^N$ we claim that
\begin{equation}\label{ae-center-lip}
 0\le F(x)-F(x,h)\le C_K h
 \qquad (x\in K,\ h>0).
\end{equation}
Choose an integer~$m$ with~$2/m<\min\{2,\alpha,\beta\}$. We prove~\eqref{ae-center-lip} with right-hand side~$C_Kh^{j/m}$ for~$j=0,\ldots,m$, simultaneously for all eight functions and all compact~$K$. Boundedness gives the case~$j=0$.

Assume the estimate holds for~$j<m$ and apply it on the closed unit neighborhood of~$K$. Let~$S$ be the random sum defining~$B_{1/\kappa}$ at height~$h$. For any of the four sources~$G$ in~\eqref{ae-extension}, if~$x\in K$ and~$|x-y|\le1$, then
\begin{align*}
 G(y)-B_{1/\kappa}[G(y,\cdot)](h)
 &\le C_K\,\mathbb E[S^{j/m}\ind_{\{S>0\}}]\\
 &\le C_K h^{j/m}\min(1,\kappa h)^{1-j/m}
 \le C_K h^{(j+1)/m}\kappa^{1/m}.
\end{align*}
We take the integrand to be zero at~$S=0$. For~$j=0$ the expectation equals~$\mathbb P(S>0)=1-e^{-\kappa h}$. For~$j>0$ the second line follows from H\"older's inequality and~$\mathbb E S=h$. For the last inequality use~$1-j/m\ge1/m$ when~$\kappa h\le1$, and~$1\le(\kappa h)^{1/m}$ otherwise. Integrating the factor~$\kappa^{1/m}$ against~$k_\kappa\,d\lambda_L$ gives
\begin{equation*}
 \int_0^\infty k_\kappa \kappa^{1/m}\,d\lambda_L
 = 2^{1/m}\frac{\Gamma((N-\gamma)/2+1/m)}{\Gamma((N-\gamma)/2)}
      |x-y|^{-2/m}L(x-y).
\end{equation*}
Our choice of~$m$ ensures~$2/m<\min\{2,\alpha,\beta\}$ and hence~$N-\gamma+2/m<N$ for each of the three kernels. Thus this kernel is locally integrable, even when~$\min\{\alpha,\beta\}\le1$. Its integral on the unit ball gives a bound of~$C_K h^{(j+1)/m}$ for the part with~$|x-y|\le1$.

For~$|x-y|>1$ we use~$G(y)-B_{1/\kappa}G_y(h)\le\mathbb P(S>0)G(y)\le\kappa hG(y)$. By~\eqref{ae-gamma} the contribution from this region is at most
\begin{equation*}
 (N-\gamma) h\int_{|x-y|>1}\frac{L(x-y)}{|x-y|^2}G(y)\,dy
 \le(N-\gamma) h(L*G)(x)\le C_Kh .
\end{equation*}
Since~$h\le h^{(j+1)/m}$ for~$h\le1$, the two estimates prove the induction step for~$U,V,Z,W$. Products and powers inherit the estimate since the profiles have positive minima on~$K\times[0,1]$. In particular, if~$1<q<2$, then
\begin{equation*}
 0\le U(x)^{q-1}-U(x,h)^{q-1}
 \le(q-1)\big(\min_{K\times[0,1]}U\big)^{q-2}\big(U(x)-U(x,h)\big)\,.
\end{equation*}
For~$1<p<2$ use the minimum of~$V$ on the same set. When~$p$ or~$q$ is at least two, the corresponding maximum suffices. The lower bounds used for fractional powers concern only the compact cylinder~$K\times[0,1]$. For~$h\ge1$ all eight differences are bounded by their boundary values, and~$h^{(j+1)/m}\ge1$. This completes the induction and proves~\eqref{ae-center-lip}.

For almost every~$(x,h)$ with~$x\in K$ and~$h>0$, convexity in height gives
\begin{equation*}
 0<\dot F(x,h)\le\frac{F(x)-F(x,h)}h\le C_K .
\end{equation*}
Thus the height derivative is locally bounded in space uniformly for all positive heights. At a differentiability point the gradient of the convex logarithm in~\eqref{ae-tilted}, evaluated at~$(x,h+|x|^2/2)$, is
\begin{equation*}
 \frac1{F(x,h)}\big(\nabla F(x,h)+x\dot F(x,h),-\dot F(x,h)\big)\,.
\end{equation*}
We evaluate the supporting plane at~$(x+v,|x+v|^2/2)$ by continuity from the interior. Using~$F(x+v)\le\|F(\cdot,0)\|_\infty$ gives
\begin{equation*}
 F(x,h)\log\frac{e\|F(\cdot,0)\|_\infty}{F(x,h)}
 \ge v\cdot\nabla F(x,h)+\big(h-|v|^2/2\big)\dot F(x,h).
\end{equation*}
Taking~$v=\nabla F/\dot F$ and dropping the nonnegative term~$h\dot F$ yields
\begin{equation}\label{ae-center-grad}
 \frac{|\nabla F|^2}{\dot F}\le
 2F(x,h)\log\frac{e\|F(\cdot,0)\|_\infty}{F(x,h)}
 \le 2F(x)\log\frac{e\|F(\cdot,0)\|_\infty}{F(x)}\,.
\end{equation}
The second inequality follows from monotonicity of~$t\log(e\|F(\cdot,0)\|_\infty/t)$ on~$(0,\|F(\cdot,0)\|_\infty]$. Together with the bound for~$\dot F$, this proves that~$\nabla F$ is locally bounded in space uniformly in height.

\smallskip
\noindent\emph{An averaging identity.}
We use~$c_F=x+\nabla F/\dot F$ as defined before Lemma~\ref{ae-trace}, assigning it the value zero on the exceptional null set. For~$\xi=(x,h)$ and~$\zeta=(y,l)$ with~$h,l>0$ and~$x\ne y$, define
\begin{equation*}
 K_L(\xi,\zeta)=\int_0^\infty
 k_\kappa(x,y)T_\kappa(h,l)\,d\lambda_L(\kappa),
 \qquad d\zeta=dy\,dl .
\end{equation*}
The symmetry of~$k_\kappa$ and~$T_\kappa$ gives~$K_L(\xi,\zeta)=K_L(\zeta,\xi)$. For~$x\ne y$,~\eqref{ae-gamma} gives
\begin{equation*}
 0<K_L(\xi,\zeta)\le
 \int_0^\infty k_\kappa(x,y)\kappa\,d\lambda_L(\kappa)
 =(N-\gamma) |x-y|^{-2}L(x-y).
\end{equation*}
We set~$K_L=0$ on the null set~$x=y$. For~$x\ne y$ integration in one height variable gives the exact identity
\begin{equation*}
 \int_0^\infty K_L((x,h),(y,l))\,dl
 =\int_0^\infty k_\kappa(x,y)\,d\lambda_L(\kappa)=L(x-y).
\end{equation*}
It follows from Tonelli's theorem and~$\int_0^\infty T_\kappa(h,l)\,dl=1$. By symmetry the same identity holds on integrating in~$h$. These identities become upper bounds if the frequency integral is restricted to a measurable subset of~$(0,\infty)$.

For the four triples
\begin{equation*}
 (Y,L,G)=(U,\Gamma,f_U),\ (V,\Gamma,f_V),\
 (Z,I_\beta,U^q),\ (W,I_\alpha,V^p)
\end{equation*}
we claim that, almost everywhere,
\begin{equation}\label{ae-center-mean}
 \dot Y(\xi)=\int K_L(\xi,\zeta)\dot G(\zeta)\,d\zeta,\qquad
 \dot Y(\xi)c_Y(\xi)=\int K_L(\xi,\zeta)\dot G(\zeta)c_G(\zeta)\,d\zeta .
\end{equation}
To prove the first identity, fix~$x$ and integrate~\eqref{ae-BT} over~$0<h<H$. Tonelli's theorem in~\eqref{ae-extension} gives
\begin{equation*}
 Y(x)-Y(x,H)
 =\int_0^H\!\int K_L((x,h),\zeta)\dot G(\zeta)\,d\zeta\,dh
 \le Y(x).
\end{equation*}
The inner integral is therefore locally integrable in~$h$. Differentiation for almost every~$H$ proves the first identity. This argument only differentiates an indefinite integral in height.

For the second identity we use
\begin{equation}\label{ae-center-B}
 \int_0^\infty T_\kappa(h,l)
 \big(\dot G(y,l)+\kappa G(y,l)\big)\,dl
 =\kappa B_{1/\kappa}[G(y,\cdot)](h).
\end{equation}
Indeed, by~\eqref{ae-Bprime} and~\eqref{ae-BT} the integral of~$T_\kappa(h,l)\dot G(y,l)$ is~$\kappa\mathbb E[G(y,S)-G(y,S+Y')]$, where~$Y'$ is an independent exponential variable of mean~$1/\kappa$. Since~$S+Y'$ has density~$T_\kappa(h,\cdot)$, this gives~\eqref{ae-center-B}.

We first restrict the frequency integral defining~$Y$ to~$[1/j,j]$. On this interval differentiation in~$x$ is justified by the bound~$C_j(1+|x-y|)e^{-|x-y|^2/(2j)}\|G(\cdot,0)\|_\infty$, which admits an integrable majorant in~$y$ locally uniformly in~$x$. Use~$\nabla_x k_\kappa=\kappa(y-x)k_\kappa=-\nabla_y k_\kappa$ and~\eqref{ae-center-B}. Suppressing the arguments of~$k_\kappa$ and~$T_\kappa$, we obtain
\begin{align*}
 \nabla_x\int_{\R^N} k_\kappa(B_{1/\kappa}G_y)(h)\,dy
 &=\int_{\R^N}\int_0^\infty
       T_\kappa\big[(y-x)k_\kappa\dot G(y,l)-(\nabla_y k_\kappa)G(y,l)\big]\,dl\,dy\\
 &=\int_{\R^N}\int_0^\infty
       k_\kappa T_\kappa\big[(y-x)\dot G(y,l)+\nabla G(y,l)\big]\,dl\,dy .
\end{align*}
For the integration by parts in~$y$, insert a smooth cutoff supported in~$B_{2A}$, equal to one on~$B_A$ and with gradient bounded by~$C/A$. At each positive height~$G$ is locally Lipschitz in~$y$. For almost every height its weak gradient agrees with the spatial part of the full gradient almost everywhere in~$y$. On the support of the cutoff,~$\dot G$ and~$|\nabla G|$ are bounded uniformly in height by~\eqref{ae-center-lip}--\eqref{ae-center-grad}. Since~$\int T_\kappa\,dl=1$, the cutoff error is at most~$C\|G(\cdot,0)\|_\infty A^{-1}\int k_\kappa\,dy$, which tends to zero for fixed~$\kappa$.
To pass to the limit in the remaining terms for fixed~$\kappa$, use~\eqref{ae-center-grad}, $T_\kappa\le\kappa$ and Cauchy--Schwarz as below. They give, for almost every~$y$,
\begin{align*}
 &\int_0^\infty T_\kappa(h,l)
 \big(|y-x|\dot G(y,l)+|\nabla G(y,l)|\big)\,dl\\
 &\qquad\le \kappa |y-x|G(y)
 +G(y)\sqrt{2\kappa\log\frac{e\|G(\cdot,0)\|_\infty}{G(y)}}\,.
\end{align*}
The function~$t\sqrt{\log(e\|G(\cdot,0)\|_\infty/t)}$ is bounded for~$0<t\le\|G(\cdot,0)\|_\infty$. After multiplication by~$k_\kappa(x,y)$ the right-hand side is therefore integrable in~$y$, locally uniformly in~$x$ and uniformly for~$\kappa\in[1/j,j]$.

Integrating in~$\kappa$ and letting~$j\to\infty$, as justified below, we find
\begin{equation}\label{ae-center-diff}
 \nabla Y(\xi)=\int K_L(\xi,\zeta)
 \big((y-x)\dot G(\zeta)+\nabla G(\zeta)\big)\,d\zeta .
\end{equation}
Adding~$x\dot Y$ to both sides and using the first identity in~\eqref{ae-center-mean} gives
\begin{equation*}
 x\dot Y(\xi)+\nabla Y(\xi)
 =\int K_L(\xi,\zeta)\big(y\dot G(\zeta)+\nabla G(\zeta)\big)\,d\zeta\,,
\end{equation*}
which is the second identity.

\smallskip
\noindent\emph{Removal of the frequency cutoff.}
Fix a compact set~$K$ and take~$x\in K$. The majorant in~$K_L\le(N-\gamma) |x-y|^{-2}L(x-y)$ fails to be locally integrable at~$y=x$ for~$L=\Gamma$, for~$L=I_\alpha$ when~$\alpha\le2$, and for~$L=I_\beta$ when~$\beta\le2$. We therefore integrate first in~$l$ and use the exact height marginal of~$K_L$. By~\eqref{ae-center-lip}--\eqref{ae-center-grad} on the closed unit neighborhood of~$K$ and the identity~$\int T_\kappa(h,l)\,dl=1$, for~$0<\delta\le1$ we have
\begin{align*}
 &\int_{|x-y|<\delta}\int_0^\infty K_L(\xi,\zeta)
       \big(|x-y|\dot G(\zeta)+|\nabla G(\zeta)|\big)\,dl\,dy\\
 &\qquad\le C_K\int_{|z|<\delta}L(z)\,dz
 \le C_K\delta^\gamma\,.
\end{align*}
The exponent~$\gamma$ equals~$2$, $\alpha$ or~$\beta$ for~$\Gamma$, $I_\alpha$ or~$I_\beta$, respectively. This estimate is uniform in the frequency truncation and in~$h>0$.

For~$|x-y|>1$ we use
\begin{align*}
 \int_0^\infty T_\kappa(h,l)\dot G(y,l)\,dl&\le\kappa G(y)\,,\\
 \int_0^\infty T_\kappa(h,l)|\nabla G(y,l)|\,dl
 &\le G(y)\sqrt{2\kappa\log\frac{e\|G(\cdot,0)\|_\infty}{G(y)}}\,.
\end{align*}
The first estimate uses~$T_\kappa\le\kappa$ and~$\int_0^\infty\dot G(y,l)\,dl=G(y)$. The second follows from~\eqref{ae-center-grad} by Cauchy--Schwarz with respect to~$T_\kappa(h,l)\,dl$. In fact,
\begin{equation*}
 \left(\int_0^\infty T_\kappa|\nabla G|\,dl\right)^2
 \le\left(\int_0^\infty T_\kappa\dot G\,dl\right)
    \left(\int_0^\infty T_\kappa\frac{|\nabla G|^2}{\dot G}\,dl\right),
\end{equation*}
and~$\int_0^\infty T_\kappa(h,l)\,dl=1$.

Restricting the boundary potentials to~$B_1$ gives
\begin{equation*}
 \min\{U(y),V(y)\}\ge C^{-1}(1+|y|)^{2-N},\qquad
 \min\{W(y),Z(y)\}\ge C^{-1}(1+|y|)^{\min\{\alpha,\beta\}-N}\,.
\end{equation*}
Thus~$\log(e\|G(\cdot,0)\|_\infty/G(y))\le C\log(2+|y|)$ for each of the four sources. By~\eqref{ae-gamma} and Cauchy--Schwarz in~$\kappa$,
\begin{equation*}
 \int_0^\infty k_\kappa\sqrt\kappa\,d\lambda_L
 \le\left(\int_0^\infty k_\kappa\,d\lambda_L\right)^{1/2}
    \left(\int_0^\infty \kappa k_\kappa\,d\lambda_L\right)^{1/2}
 =\frac{\sqrt{N-\gamma}}{|x-y|}L(x-y)\,.
\end{equation*}
Combining the two bounds gives the majorant
\begin{equation*}
 C_K L(x-y)G(y)\frac{\sqrt{\log(2+|y|)}}{|x-y|}
 \qquad (|x-y|>1).
\end{equation*}
For~$x\in K$ the last factor is bounded. The integral in~$y$ is therefore at most~$C_K(L*G)(x)=C_KY(x)$, uniformly bounded on~$K$.

For every~$0<H<\infty$ the preceding estimates and Tonelli's theorem give
\begin{equation*}
 \int_{K\times(0,H)}\!\!\int K_L(\xi,\zeta)
 \big(|y-x|\dot G(\zeta)+|\nabla G(\zeta)|\big)\,d\zeta\,d\xi
 \le C_K H .
\end{equation*}
The kernels restricted to~$[1/j,j]$ increase to~$K_L$ off the diagonal. The integrand in the last display dominates the absolute values of the truncated vector integrands. Thus the truncated gradients converge in~$L^1(K\times(0,H))$ by dominated convergence. The truncated potentials converge in the same space by domination by~$Y(x)$.

Testing against compactly supported smooth functions identifies the limit of the gradients with the distributional spatial gradient of~$Y$, which agrees almost everywhere with its classical gradient in the interior. This proves~\eqref{ae-center-diff}.

\smallskip
\noindent\emph{Convexity and the boundary term.}
The function~$\Theta(z)=(1+|z|^2)^{1/2}$ on~$\R^N$ is strictly convex and~$1$-Lipschitz. For each triple in~\eqref{ae-center-mean} put
\begin{equation*}
 D_Y(\xi)=\int K_L(\xi,\zeta)\dot G(\zeta)\Theta(c_G(\zeta))\,d\zeta
            -\dot Y(\xi)\Theta(c_Y(\xi))\ge0 .
\end{equation*}
Indeed, for almost every~$\xi$ with~$\dot Y(\xi)>0$, the first identity in~\eqref{ae-center-mean} makes
\begin{equation*}
 \frac{K_L(\xi,\zeta)\dot G(\zeta)}{\dot Y(\xi)}\,d\zeta
\end{equation*}
a probability measure. The second identifies the mean of~$c_G$ with~$c_Y(\xi)$. To check the first absolute moment, observe that
\begin{equation*}
 \dot G(\zeta)|c_G(\zeta)|
 \le |x|\dot G(\zeta)+|y-x|\dot G(\zeta)+|\nabla G(\zeta)|.
\end{equation*}
After multiplication by~$K_L(\xi,\zeta)$ the first term is integrable in~$\zeta$ by the first identity in~\eqref{ae-center-mean}, and the other two by the absolute estimates for~\eqref{ae-center-diff}. Jensen's inequality therefore gives~$D_Y\ge0$.

The chain and product rules yield~$c_{U^q}=c_U$ and
\begin{equation*}
 \dot f_V c_{f_V}=(q-1)ZU^{q-2}\dot U c_U+U^{q-1}\dot Z c_Z .
\end{equation*}
The scalar coefficients on the right are nonnegative and sum to~$\dot f_V$. Likewise, $c_{V^p}=c_V$ and
\begin{equation*}
 \dot f_U c_{f_U}=(p-1)WV^{p-2}\dot V c_V+V^{p-1}\dot W c_W\,.
\end{equation*}
In particular,
\begin{equation*}
 0\le(q-1)ZU^{q-2}\dot U\le\dot f_V,\qquad
 0\le(p-1)WV^{p-2}\dot V\le\dot f_U.
\end{equation*}
These inequalities hold almost everywhere at positive heights. When~$q<2$, for instance, the product satisfies
\begin{equation*}
 \int_0^\infty (q-1)ZU^{q-2}\dot U\,dh
 \le\int_0^\infty\dot f_V\,dh=f_V(x).
\end{equation*}
The same estimate for~$(p-1)WV^{p-2}\dot V$ has right-hand side~$f_U(x)$. Neither bound requires a positive lower bound on~$U$ or~$V$ as~$h\to\infty$.

Applying convexity to the formula for~$c_{f_V}$ and multiplying by~$\dot f_V\dot U$ gives
\begin{equation}\label{ae-center-product}
 \dot f_V\dot U\Theta(c_{f_V})+U^{q-1}\dot U\dot Z\Theta(c_U)
 \le \dot f_V\dot U\Theta(c_U)+U^{q-1}\dot U\dot Z\Theta(c_Z).
\end{equation}
Here~$U^{q-1}\dot U=-\partial_h(U^q)/q$. Replacing~$(U,Z,q,f_V)$ by~$(V,W,p,f_U)$ gives the corresponding inequality for~$c_{f_U}$,
\begin{equation*}
 \dot f_U\dot V\Theta(c_{f_U})+V^{p-1}\dot V\dot W\Theta(c_V)
 \le \dot f_U\dot V\Theta(c_V)+V^{p-1}\dot V\dot W\Theta(c_W)\,.
\end{equation*}

\smallskip
\noindent\emph{Integrability of the differences.}
For the three quadruples
\begin{equation*}
 (L,F,G,\vartheta)=(\Gamma,f_V,f_U,1),\
 (I_\beta,U^q,U^q,1/(2q)),\
 (I_\alpha,V^p,V^p,1/(2p))
\end{equation*}
write
\begin{equation*}
 d\pi_{L,F,G}=K_L(\xi,\zeta)\dot F(\xi)\dot G(\zeta)\,d\xi\,d\zeta,\qquad
 d\omega_{L,F,G}=L(x-y)F(x)G(y)\,dx\,dy .
\end{equation*}
As in Lemma~\ref{ae-quant}, we count the three entries with multiplicity in~\eqref{ae-center-flux}. Choose~$\eta_R\in C_c^\infty(B_{2R})$ by dilating a fixed cutoff so that~$0\le\eta_R\le1$, $\eta_R=1$ on~$B_R$ and~$|\nabla\eta_R|\le C/R$.

We need to interchange the variables in integrals of differences of values of~$\Theta$. We prove absolute integrability of the differences before making this interchange. Suppress the subscripts of~$\pi,\omega$ and set~$A_R=\{(x,y):\min(|x|,|y|)\le2R\}$. For every measurable set~$A$ of spatial pairs we have
\begin{align}
 \int_A |x-y|^2\,d\pi &\le(N-\gamma)\int_A d\omega,\notag\\
 \int_A |c_F(\xi)-x|^2\,d\pi
 &\le 2\int_A\log\frac{e\|F(\cdot,0)\|_\infty}{F(x)}\,d\omega\,.
 \label{ae-center-mom}
\end{align}
On the left both heights range over~$(0,\infty)$. For the first estimate use~$T_\kappa\le\kappa$, $\int_0^\infty\dot F(x,h)\,dh=F(x)$, the corresponding identity for~$G$ and~\eqref{ae-gamma}.

For the second estimate, apply~\eqref{ae-center-grad} to~$\dot F|c_F-x|^2=|\nabla F|^2/\dot F$, then integrate~$T_\kappa$ in~$h$ and~$\dot G$ in~$l$. Interchanging the variables gives the analogous bound for~$c_G(\zeta)-y$.

Write~$r=|x-y|$ and take~$R\ge1$. The marginals of~$\omega$ have densities~$ZU^q$ or~$WV^p$, so~$\omega(A_R)\le2E(2R)$. On~$A_R$ both~$|x|$ and~$|y|$ are at most~$2R+r$. The polynomial lower bounds used above give
\begin{equation*}
 \frac{\log(e\|F(\cdot,0)\|_\infty/F(x))}{(R+r)^2}
 \le C\frac{\log(2+R+r)}{(R+r)^2}
 \le C\frac{\log(2+R)}{R^2}\,.
\end{equation*}
Since~\eqref{ae-center-mom} holds on every spatial set, it also holds with nonnegative spatial weights by approximation with simple functions. We use the second estimate with weight~$\ind_{A_R}/(R+r)^2$ for both profiles. For the remaining term use~$r^2/(R+r)^2\le r^2/R^2$ and the first estimate on~$A_R$. Since~$\Theta$ is~$1$-Lipschitz,
\begin{equation*}
 |\Theta(c_G(\zeta))-\Theta(c_F(\xi))|^2
 \le3\big(|c_G(\zeta)-y|^2+r^2+|c_F(\xi)-x|^2\big)\,.
\end{equation*}
Consequently
\begin{equation*}
 \int_{A_R}\frac{|\Theta(c_G(\zeta))-\Theta(c_F(\xi))|^2}{(R+r)^2}\,d\pi
 \le C\frac{\log(2+R)}{R^2}\,\omega(A_R)\,.
\end{equation*}
For each fixed~$R$ we also have~$\pi(A_R)<\infty$. Indeed, on~$|x|\le2R$ use~$\dot F\le C_R$, integrate~$K_L$ in~$h$ and then~$\dot G$ in~$l$. This gives
\begin{equation*}
 \int_{|x|\le2R}d\pi\le C_R\int_{B_{2R}}(L*G)(x)\,dx<\infty
\end{equation*}
by the boundary equations. Interchanging the profiles treats~$|y|\le2R$. By~\eqref{ae-center-mom},
\begin{equation*}
 \int_{A_R}(R+r)^2\,d\pi
 \le 2R^2\pi(A_R)+2(N-\gamma)\omega(A_R)<\infty\,.
\end{equation*}
For this step, finiteness at each fixed~$R$ suffices.

We now apply Cauchy--Schwarz to~$\Theta(c_G)-\Theta(c_F)$ on~$A_R$. For fixed~$R$ and~$\Delta_\Theta=\Theta(c_G(\zeta))-\Theta(c_F(\xi))$, we have
\begin{equation*}
 \int_{A_R}|\Delta_\Theta|\,d\pi
 \le \left(\int_{A_R}(R+r)^2\,d\pi\right)^{1/2}
      \left(\int_{A_R}\frac{|\Delta_\Theta|^2}{(R+r)^2}\,d\pi\right)^{1/2}.
\end{equation*}
Both factors are finite. The difference is therefore absolutely integrable and we may interchange the variables. For a bound uniform in~$R$ we shall use only the second factor. The difference of the cutoffs will allow us to replace the first by the square root of the second moment of~$r$.

\smallskip
\noindent\emph{Cancellation and equality.}
At almost every~$\xi$ all four Jensen differences are finite. In~$\dot f_V D_U+U^{q-1}\dot U D_Z$, the sum of the two terms being subtracted is
\begin{equation*}
 \dot f_V\dot U\Theta(c_U)+U^{q-1}\dot U\dot Z\Theta(c_Z)\,.
\end{equation*}
We bound this sum from below by the left-hand side of~\eqref{ae-center-product}. Applying the first identity in~\eqref{ae-center-mean} to~$\dot U$ and~$\dot Z$ in the resulting lower bound gives
\begin{align*}
 \dot f_V D_U+U^{q-1}\dot U D_Z
 &\le \dot f_V(\xi)\int K_\Gamma(\xi,\zeta)\dot f_U(\zeta)
       \big[\Theta(c_{f_U}(\zeta))-\Theta(c_{f_V}(\xi))\big]\,d\zeta\\
 &\quad+U(\xi)^{q-1}\dot U(\xi)\int K_{I_\beta}(\xi,\zeta)qU(\zeta)^{q-1}\dot U(\zeta)
       \big[\Theta(c_U(\zeta))-\Theta(c_U(\xi))\big]\,d\zeta .
\end{align*}
Add the inequality obtained by replacing~$(U,Z,q,f_V,f_U,I_\beta)$ by~$(V,W,p,f_U,f_V,I_\alpha)$ and multiply by~$\eta_R(x)$. The differences on the right are absolutely integrable by the preceding estimates. Their sum bounds the nonnegative left-hand side, which is therefore integrable as well. After integration and interchange of the variables we obtain
\begin{align}
 0&\le\int\eta_R(x)
 \left(\dot f_V D_U+\dot f_U D_V+U^{q-1}\dot U D_Z
                              +V^{p-1}\dot V D_W\right)d\xi
 \notag\\
 &\le\sum_{L,F,G,\vartheta}\vartheta
 \int(\eta_R(x)-\eta_R(y))
 \big(\Theta(c_G(\zeta))-\Theta(c_F(\xi))\big)\,d\pi_{L,F,G}.
 \label{ae-center-flux}
\end{align}
Interchanging~$\xi,\zeta$ in the term for~$V$ combines the two Newton terms. In the Riesz terms, $U^{q-1}\dot U=-\partial_h(U^q)/q$ and~$V^{p-1}\dot V=-\partial_h(V^p)/p$ give the factors~$1/q$ and~$1/p$. Averaging the two orientations gives the additional factor~$1/2$.

For instance, before averaging, the~$Z$ term is
\begin{equation*}
 \frac1q\int\eta_R(x)
 \big[\Theta(c_{U^q}(\zeta))-\Theta(c_{U^q}(\xi))\big]\,d\pi_{I_\beta,U^q,U^q}.
\end{equation*}
Its transpose has the opposite difference and cutoff~$\eta_R(y)$. Their average is therefore
\begin{equation*}
 \frac1{2q}\int\big(\eta_R(x)-\eta_R(y)\big)
 \big[\Theta(c_{U^q}(\zeta))-\Theta(c_{U^q}(\xi))\big]\,d\pi_{I_\beta,U^q,U^q}\,.
\end{equation*}
The term for~$W$ gives the factor~$1/(2p)$ in exactly the same way. Keeping the difference of the values of~$\Theta$ under the integral avoids subtracting two possibly infinite integrals.

Since~$|\eta_R(x)-\eta_R(y)|\le C\min\{1,r/R\}\le 2Cr/(R+r)$, Cauchy--Schwarz bounds the absolute value of each integral on the right of~\eqref{ae-center-flux} by
\begin{align*}
 &C\left(\int_{A_R} r^2\,d\pi\right)^{1/2}
 \left(\int_{A_R}\frac{|\Theta(c_G(\zeta))-\Theta(c_F(\xi))|^2}{(R+r)^2}\,d\pi\right)^{1/2}\\
 &\qquad\le C\frac{\sqrt{\log(2+R)}}R E(2R)\longrightarrow0
\end{align*}
by~\eqref{ae-center-mom} and~\eqref{ae-center-growth}. All four terms on the left of~\eqref{ae-center-flux} are nonnegative. Keeping the term containing~$D_Z$ and using~$\eta_R\to1$ pointwise, we obtain by Fatou's lemma
\begin{equation*}
 0\le\int U^{q-1}\dot U D_Z\,d\xi
 \le\liminf_{R\to\infty}\int\eta_R U^{q-1}\dot U D_Z\,d\xi=0\,.
\end{equation*}
Hence~$D_Z=0$ almost everywhere since~$U^{q-1}\dot U>0$ almost everywhere.

Fix~$\xi$ where~$D_Z=0$, $0<\dot Z<\infty$ and both identities in~\eqref{ae-center-mean} hold for~$Z$, with finite first absolute moment. Under the probability measure
\begin{equation*}
 \frac{K_{I_\beta}(\xi,\zeta)\,q U(\zeta)^{q-1}\dot U(\zeta)}{\dot Z(\xi)}\,d\zeta
\end{equation*}
the mean of~$c_{U^q}$ is~$c_Z(\xi)$. Since~$D_Z(\xi)=0$, equality holds in Jensen's inequality for~$\Theta$. Strict convexity gives~$c_{U^q}(\zeta)=c_Z(\xi)$ almost surely. The density is positive for almost every~$\zeta$, since the spatial diagonal is null and~$\dot U>0$ almost everywhere. Thus~$c_U=c_{U^q}$ equals a single constant vector almost everywhere with respect to Lebesgue measure. Denote this vector by~$x_0$. By~\eqref{ae-center-mean} we have~$c_Z=x_0$ almost everywhere. The product rule for~$f_V$ then gives~$c_{f_V}=x_0$. Applying~\eqref{ae-center-mean} first to~$V$ and then to~$W$, and using~$c_{V^p}=c_V$, we obtain~$c_V=c_W=x_0$ almost everywhere. The product rule for~$f_U$ gives the same conclusion for~$c_{f_U}$.

In particular, the change of variables preceding Lemma~\ref{ae-trace} gives
\begin{equation*}
 U(x,0)=U(x_0,|x-x_0|^2/2)\qquad(x\in\R^N)\,.
\end{equation*}
Thus~$U(\cdot,0)$ is radial about~$x_0$. Lemma~\ref{renergy} now gives finiteness of both interaction integrals.
\end{proof}

\ifdim\dimexpr\pagegoal-\pagetotal\relax<12\baselineskip\newpage\fi
\subsection{Finiteness of the set of orbits}

We have proved finite energy under a global bound on~$M$. To remove this last assumption we apply the result to a limit of rescaled solutions and use local isolation at that limit.

\begin{cor}\label{ae-orbits}
Fix~$N\ge3$, $0<\alpha,\beta<N$ and~$p,q>1$ satisfying~\eqref{crit}. Every sequence of positive classical solutions of~\eqref{sys} with pointwise finite potentials has a subsequence contained in the orbit of a single finite-energy solution under translations and critical dilations. In particular, there are at most finitely many such orbits.
\end{cor}
\begin{proof}
Given a sequence~$(u_j,v_j)$, apply~\eqref{ae-pick} to~$M_j=M_{u_j,v_j}$ with~$y=0$ and~$K=j$. For the selected point~$x_j$ and~$\ell_j=1/M_j(x_j)$ we have
\begin{equation*}
 \ell_j M_j(x_j)=1,\qquad
 \sup_{|x|<j}\ell_j M_j(x_j+\ell_j x)\le2\,.
\end{equation*}
These are the hypotheses of Corollary~\ref{ae-truecompact} with~$L_j=j$ and zero additive constants. Along a subsequence the pairs~\eqref{ae-natural} converge locally uniformly to a positive classical solution~$(U,V)$ of~\eqref{sys} with~$M(0)=1$ and~$M\le2$. The bound on~$M$ allows us to apply Proposition~\ref{ae-log} to this limit. Its energy satisfies~\eqref{ae-center-growth} and hence is finite by Proposition~\ref{ae-slow}. Neither step requires a uniform bound on the energies of the sequence or on~$\|M_j\|_\infty$.

Proposition~\ref{ae-iso} therefore applies to the rescaled pairs. After discarding finitely many terms of the subsequence, there are~$\lambda_j>0$ and~$y_j\in\R^N$ such that
\begin{equation*}
 \ell_j^a u_j(x_j+\ell_j x)=\lambda_j^a U(\lambda_j(x-y_j)),\qquad
 \ell_j^b v_j(x_j+\ell_j x)=\lambda_j^b V(\lambda_j(x-y_j))\,.
\end{equation*}
Changing variables back by~$x=(z-x_j)/\ell_j$, we see that the original pairs belong to the same orbit, with dilation parameter~$\lambda_j/\ell_j$ and translation parameter~$x_j+\ell_j y_j$.

For fixed~$N,\alpha,\beta,p,q$, an infinite family of distinct orbits would give a sequence of representatives in pairwise distinct orbits, contradicting the subsequence property.
\end{proof}

\begin{proof}[Proof of Corollary~\ref{ae-classical}]
Apply Corollary~\ref{ae-orbits} to the constant sequence with value~$(U,V)$. It follows that~$(U,V)$ is a translate and a critical dilate of a finite-energy solution. By~\eqref{interaction}, the two interaction integrals are invariant under these transformations, since~$2qa=N+\beta$ and~$2pb=N+\alpha$. Both are therefore finite. Proposition~\ref{energy} gives equality of the two integrals and membership in~$L^t\times L^s$. Theorem~\ref{main} gives the symmetry and kernel assertions.
\end{proof}

\section*{Statements and Declarations}

\textbf{Data availability.} No datasets were generated or analysed in this study.

\textbf{Competing interests.} The authors declare no competing interests relevant to this article.

\textbf{Author contributions.} The authors contributed equally to this work.

\textbf{Funding.} Minbo Yang was partially supported by the National Natural Science Foundation of China (12471114) and the Natural Science Foundation of Zhejiang Province (LZ26A010002).

\textbf{AI declaration.} The authors used OpenAI models to explore proof strategies, check calculations, and revise the exposition. The authors take responsibility for the final manuscript.

\bibliographystyle{plain}

\end{document}